\documentclass[centertags,oneside,12pt]{amsart}
\usepackage[dvipsnames]{xcolor}
\usepackage{amsmath,amstext,amsthm,amscd,typearea}
\usepackage{amssymb}
\usepackage{fancyhdr}
\usepackage[mathscr]{eucal}
\usepackage{mathrsfs}
\usepackage{charter} 
\usepackage{dsfont}  
\usepackage{pdfsync}
\usepackage{enumitem}
\usepackage[T1]{fontenc} 
\usepackage{mathtools}
\usepackage{tikz-cd}

\setlist{labelindent=0pt,leftmargin=0pt,labelwidth=1.5em,
  labelsep=0.5em,itemindent=2em,listparindent=0pt,align=left,
  topsep=3pt,itemsep=0pt,partopsep=0pt}

\makeatletter
\newcommand{\manualitem}[1]{%
  \if@inlabel\leavevmode\par\fi
  \noindent#1\enspace\ignorespaces}
\makeatother

\usepackage[a4paper,width=17.2cm,top=2cm,bottom=2cm]{geometry}
\usepackage[%
colorlinks=true,linkcolor=MidnightBlue,
citecolor=MidnightBlue,
urlcolor=black]{hyperref}

\numberwithin{equation}{section}

\theoremstyle{plain}
\newtheorem*{morseconjecture}{Conjecture}
\newtheorem*{hypothesisNV}{Hypothesis (NV)}

\newtheorem{theorem}{Theorem}[section]
\newtheorem{proposition}[theorem]{Proposition}
\newtheorem{lemma}[theorem]{Lemma}
\newtheorem{corollary}[theorem]{Corollary}
\theoremstyle{definition}
\newtheorem{definition}[theorem]{Definition}
\newtheorem{assumption}[theorem]{Assumption}

\theoremstyle{remark}
\newtheorem{remark}[theorem]{Remark}

\newcommand{\C}{\mathbb C}
\newcommand{\R}{\mathbb R}
\newcommand{\Q}{\mathbb Q}
\newcommand{\Z}{\mathbb Z}
\newcommand{\OO}{\mathcal O}
\newcommand{\PP}{\mathbb P}
\newcommand{\dd}{\mathrm d}
\newcommand{\db}{\overline{\partial}}
\newcommand{\ddc}{\mathrm d\mathrm d^c}
\newcommand{\Vol}{\operatorname{Vol}}
\newcommand{\im}{\operatorname{Range}}

\newcommand{\BC}{\mathrm{BC}}
\newcommand{\ac}{\mathrm{ac}}
\newcommand{\eps}{\varepsilon}
\newcommand{\norm}[1]{\left\lVert#1\right\rVert}
\DeclareMathOperator{\Supp}{Supp}

\newcommand{\ddbar}{\overline\partial}

\def\cC{\mathscr{C}}
\newcommand{\ov}{\overline}
 
 \newcommand{\boldsym}[1]{\boldsymbol{#1}}

\newcommand\bF{\boldsym{F}}

\newcommand\bH{\boldsym{H}}

 \def\cC{\mathscr{C}}

\def\cL{\mathscr{L}}

\def\cA{\mathscr{A}}

\def\mR{\mathcal{R}}

\newcommand{\comment}[1]{}

\begin{document}
\pagestyle{fancy}
\lhead{} 
\chead{}  
\rhead{\thepage} 
\lfoot{}  
\cfoot{}  
\rfoot{}
\renewcommand{\headrulewidth}{0pt}
\renewcommand{\footrulewidth}{0pt} 
\fancypagestyle{firstpage}{%
  \fancyhf{}
  \fancyhead[R]{\thepage\global\topskip\normaltopskip}
  \renewcommand{\headrulewidth}{0pt}
  \renewcommand{\footrulewidth}{0pt}
}


\title{Strong transcendental holomorphic Morse inequality on compact 
K\"ahler manifolds}
\author[B. Liu]{Bingxiao Liu}
\address{School of Sciences, Great Bay University,
Dongguan 523000, P. R. China}
\email{liubx@gbu.edu.cn}
\author[X. Ma]{Xiaonan Ma}
\address{Chern Institute of Mathematics and LPMC,
 Nankai University,
Tianjin 300071, P. R. China}
\email{xiaonan.ma@nankai.edu.cn}
\author[G. Marinescu]{George Marinescu}
\address{ Department Mathematik/Informatik,
 Universit\"at zu K\"oln,
Weyertal 86-90, 50931 K\"oln, Germany\newline
\mbox{\quad}\,Institute of Mathematics ``Simion Stoilow'', 
Romanian Academy,
Bucharest, Romania}
\email{gmarines@math.uni-koeln.de}
\author[X. Qin]{Xiangsen Qin}
\address{ Chern Institute of Mathematics and LPMC,
 Nankai University,
Tianjin 300071, P. R. China}
\email{qinxiangsen@nankai.edu.cn}

\date{\today}

\begin{abstract}
We study the strong version of Demailly's conjecture
on the transcendental Morse inequality for compact K\"{a}hler manifolds,
that is, the volume of a real $(1,1)$-Bott--Chern class is bounded
from below by the index-at-most-one Morse integral of each
of its
smooth representatives.
We first establish this conjecture for all projective manifolds, for
all compact K\"{a}hler manifolds of dimension at most three and, more
generally, under conditions on the base of the maximal rationally
connected quotient. Then,
assuming a canonical nonvanishing hypothesis
which follows from results announced in OpenAI's recent preprints
on the logarithmic Iitaka subadditivity
and the log abundance, we extend the result to arbitrary
compact K\"{a}hler manifolds and, by modification invariance,
to compact manifolds of Fujiki class $\mathcal{C}$.
\end{abstract}

\maketitle
\raggedbottom

\setcounter{tocdepth}{1}
\tableofcontents

\setcounter{section}{-1}
\section{Introduction}\label{sec:introduction}

Demailly's holomorphic Morse inequalities \cite{Demailly1985} bound
alternating sums of cohomology dimensions of high tensor powers of a
holomorphic Hermitian line bundle by integrals of its curvature.
Demailly's original proof uses the semiclassical distribution of the
eigenvalues of the Kodaira Laplacian. Bismut subsequently gave a heat
equation proof using
probabilistic methods \cite{Bismut1987}. Ma and Marinescu developed a
proof based on heat kernel asymptotics, inspired by the analytic
localization techniques of Bismut--Lebeau \cite{MR1188532}; see
\cite[\S 1.6--1.7]{MaMarinescu2007}.

To recall Demailly's result, let $L$ be a holomorphic line bundle
on a compact complex manifold $X$ of dimension $n$, equipped with a
smooth Hermitian metric $h$, and write
$u=c_1(L,h)=\frac{\sqrt{-1}}{2\pi}R^L$, where $R^L$ is the curvature
of the Chern connection. For a smooth real $(1,1)$-form $\theta$,
we denote by $X(\theta,j)$ the open set where $\theta$ is nondegenerate
and has exactly $j$ negative eigenvalues, and put
$X(\theta,\leq q)=\bigcup_{j=0}^q X(\theta,j)$.
These sets are independent of
the auxiliary Hermitian metric used to compute the eigenvalues.
Demailly's strong holomorphic Morse inequalities
\cite[Theorem 0.1(b)]{Demailly1985}
assert that, for $0\leq q\leq n$, as $p\longrightarrow +\infty$,
\begin{equation}
\label{eq:0.1westlake}
  \sum_{j=0}^q(-1)^{q-j}\dim H^j(X,L^{\otimes p})
  \leq \frac{p^n}{n!}\int_{X(u,\leq q)}(-1)^q u^n+o(p^n).
\end{equation}
For $q=1$ we obtain a lower bound for the volume of $L$:
\begin{equation}\label{eq:0.2westlake}
  \Vol(L):=\limsup_{p\to\infty}\frac{n!}{p^n}\dim H^0(X,L^{\otimes p})
  \geq\int_{X(u,\leq1)}u^n.
\end{equation}

Thus $L$ is big whenever $\int_{X(u,\leq1)}u^n>0$.
The extension of this lower bound to every smooth representative of
an arbitrary real $(1,1)$-class on a compact complex manifold was
proposed in 2004 in \cite[Conjecture 10.1(i)]{BDPP}. The precise
statement is recalled below.

Our results are the following.
Under Hypothesis (NV) stated below, which concerns the canonical
bundle of non-uniruled compact K\"ahler manifolds, we prove this
conjectured inequality on every compact K\"ahler manifold
(Theorem \ref{thm:universal}) and on every compact complex manifold of
Fujiki class $\mathcal C$ (Theorem \ref{thm:fujiki}).
Without any hypothesis, we prove it on all compact K\"ahler manifolds
of dimension at most three and, more generally, under conditions on
the base of the maximal rationally connected quotient
(Theorem \ref{thm:geometric}), and on all projective and all Moishezon
manifolds (Theorem \ref{thm:projective-intro}).
To our knowledge, the inequality for every smooth representative of an
arbitrary real $(1,1)$-class is new even on projective manifolds.

The analytic part of the proof, given by
Theorem \ref{thm:support-comparison} in
Section \ref{sec:comparison}, follows the heat kernel approach of Ma and
Marinescu \cite{MaMarinescu2007} (see also \cite{CLMM23, LMMW2026a}),
applied here to Hermitian line bundles which are only approximately
holomorphic. The curvature of their connections has a small
$(0,2)$-component. The geometric input comes from hard
Lefschetz theorems and from the theory of the maximal rationally
connected quotient (cf. \cite{Campana, GHS03, HoringMRC};
see Theorem \ref{thm:MRC-manifold}). In arbitrary dimension it is
combined with Hypothesis (NV); the proofs of
Theorems \ref{thm:geometric} and \ref{thm:projective-intro} do not use
this hypothesis.

Let $X$ be a compact complex manifold. We write
\begin{equation}\label{eq:0.3westlake}
  H^{1,1}_{\BC}(X,\R)=
  \frac{\{u\in\Omega^{1,1}(X,\R):\dd u=0\}}
       {\{\ddc f:f\in \mathscr{C}^\infty(X,\R)\}},
  \qquad \ddc=\frac{\sqrt{-1}}{2\pi}\partial\bar\partial.
\end{equation}
Note that if we also assume $X$ to be K\"{a}hler, then
the $\partial\bar\partial$-Lemma gives a natural identification
\begin{equation}
  H^{1,1}_{\BC}(X,\R) \mathrel{\simeq}
H^{1,1}_{\mathrm{dR}}(X,\C)\cap H^2_{\mathrm{dR}}(X,\R),
\end{equation}
where $H^{1,1}_{\mathrm{dR}}(X,\C)\subset H^2_{\mathrm{dR}}(X,\C)$
denotes the space of de Rham classes which are represented by closed
$(1,1)$-forms; see \eqref{eq:real-BC-dR}.
A class is called \emph{pseudo-effective} if it contains a closed
positive current, and \emph{big} if it contains a K\"ahler
current, that is, a closed real $(1,1)$-current which dominates a
positive multiple of a Hermitian form on $X$.
For a big class $\alpha$, its volume is
\begin{equation}\label{eq:volume}
  \Vol_X(\alpha)=\sup_{T\in\alpha}\int_{\widetilde X}\beta^n,
  \qquad \mu^\ast T=[E]+\beta.
\end{equation}
Here $T$ ranges over K\"ahler currents with logarithmic poles,
$\mu:\widetilde X\to X$ is a modification for which the pullback
$\mu^\ast T$ has the decomposition in \eqref{eq:volume}, $E$ is
an effective $\mathbb{R}$-divisor, and $\beta$ is a smooth closed
semipositive $(1,1)$ form,
see \cite[Definition 3.2]{BDPP}. We set the volume equal to zero on
non-big classes. On compact K\"ahler manifolds this agrees with
Boucksom's definition using the absolutely continuous parts of positive
currents, cf.\ \cite{Boucksom} and
Section \ref{sec:preliminaries}.

With these notions, the conjecture can be stated as follows.
\begin{morseconjecture}[{\cite[Conjecture 10.1(i)]{BDPP}}]
Let $X$ be a compact complex manifold of dimension $n$, and let $u$ be
a smooth closed real $(1,1)$-form on $X$ such that
$\int_{X(u,\leq1)}u^n>0$. Then the class
$\alpha\in H^{1,1}_{\BC}(X,\R)$ of $u$ is big and
\begin{equation*}
  \int_{X(u,\leq1)}u^n\leq\Vol_X(\alpha).
\end{equation*}
\end{morseconjecture}

This is the strong version of the conjecture; the weak version, for
differences of nef classes, is recalled in \eqref{eq:weakT} below.
A compact complex manifold which carries a K\"ahler current is
of \emph{Fujiki class $\mathcal C$}, that is, it admits a modification
from a compact K\"ahler manifold \cite[Theorem 0.7]{DP04}; see
Definition \ref{def:Fijiki}. We therefore work on compact K\"ahler
manifolds and, more generally, on manifolds of class $\mathcal C$.

Recall that a compact K\"ahler manifold is \emph{uniruled} if a
general point lies on a rational curve; see Section \ref{ss1.2}.
For a compact complex manifold $B$ we denote by
$K_B:=\Lambda^{\dim B}(T^{\ast(1,0)}B)$ its canonical bundle, and
for an effective $\mathbb{R}$-divisor $G$ on $B$ we denote by
$\{G\}_{\BC}\in H^{1,1}_{\BC}(B,\R)$ the class of its current of
integration.

\begin{hypothesisNV}
For every non-uniruled compact K\"ahler manifold $B$, there is an
effective $\mathbb{R}$-divisor $G$ on $B$ such that
$c_1(K_B)=\{G\}_{\BC}$ in $H^{1,1}_{\BC}(B,\R)$.
\end{hypothesisNV}

Hypothesis (NV) is equivalent to the compact K\"ahler case of
\cite[Conjecture 0.1]{BDPP}, which asserts that a compact K\"ahler
manifold is uniruled if and only if its Kodaira dimension is
$-\infty$. The equivalence uses results of Campana,
Koziarz and P\u{a}un \cite{CKP12} and Wang \cite{WangJ21}, see
Remark \ref{rem:NV-BDPP}.
Hypothesis (NV) follows from results announced in
the preprints \cite{Sep26,Oct6}, which were written by an AI model
of OpenAI; see Section \ref{sec:nonvanishing}.
We have not formalized their results, and for this reason
Theorems \ref{thm:universal} and \ref{thm:fujiki} are stated under
this hypothesis.

\begin{theorem}\label{thm:universal}
Assume Hypothesis (NV).
Let $X$ be a compact K\"ahler manifold of dimension $n$.
Then for every $\alpha\in H^{1,1}_{\BC}(X,\R)$ and every two smooth
closed real $(1,1)$-forms $u,v$ representing $\alpha$,
\begin{equation}\label{eq:universal-pair}
  \int_{X(u,\leq1)}u^n\leq\int_{X(v,0)}v^n.
\end{equation}
Moreover, every smooth representative $u\in\alpha$ satisfies
\begin{equation}\label{eq:universal-volume}
  \int_{X(u,\leq1)}u^n\leq\Vol_X(\alpha).
\end{equation}
If $\int_{X(u,\leq1)}u^n>0$, then $\alpha$ is big.
\end{theorem}

Taking the infimum over $v$ in \eqref{eq:universal-pair} and
applying Proposition \ref{input:zero} gives
\eqref{eq:universal-volume}.
Conversely, \eqref{eq:universal-volume} implies
\eqref{eq:universal-pair} by Demailly's inequality
\eqref{eq:zero-sup-intro} below. The two inequalities are thus
equivalent, and \eqref{eq:universal-pair}, which involves only smooth
forms, is the one that we prove.

The two integrals in
\eqref{eq:universal-pair} do not change under pullback by a
modification, and neither does the volume of the class; see
Lemmas~\ref{lm:s2fujiki} and~\ref{lem:finite-descent}.
This gives the following extension, whose proof is given in 
Section \ref{ss:7.3invariance}.

\begin{theorem}\label{thm:fujiki}
Assume Hypothesis (NV).
Let $X$ be a compact complex manifold of Fujiki class $\mathcal C$,
of dimension $n$. For every $\alpha\in H^{1,1}_{\BC}(X,\R)$
and every two smooth closed real $(1,1)$-forms $u,v$ representing
$\alpha$, the inequalities \eqref{eq:universal-pair} and
\eqref{eq:universal-volume} hold. If
$\int_{X(u,\leq1)}u^n>0$, then $\alpha$ is big.
\end{theorem}

The proof shows more: without Hypothesis (NV), the inequalities
\eqref{eq:universal-pair} and \eqref{eq:universal-volume} hold on a
manifold of Fujiki class $\mathcal C$ as soon as they hold on one of its
K\"ahler modifications. By Theorem \ref{thm:geometric} below, this is
the case in dimension at most three.

For a compact K\"ahler manifold $X$, let $B$ be a smooth compact
K\"ahler model of the base of its maximal rationally connected
quotient (see Theorems \ref{thm:mrc-quotient}
and \ref{thm:MRC-manifold}). This base is non-uniruled and may be 
a point. The proof of Theorem \ref{thm:universal} rests on
the following theorem, which gives \eqref{eq:universal-pair} and
\eqref{eq:universal-volume} under geometric conditions on $X$ or on
$B$ and does not use Hypothesis (NV).

\begin{theorem}\label{thm:geometric}
Let $X$ be a compact K\"ahler manifold of dimension $n$, and
let $B$ be a smooth compact K\"ahler model of the base of its 
maximal rationally connected quotient, of dimension
$d$. Suppose that at least one of the following conditions holds:
\begin{enumerate}
\item $X$ is projective;
\item $c_1(K_B)=\{G\}_\BC$ in real Bott--Chern cohomology for an effective
$\mathbb{R}$-divisor $G$;
\item $d\geq2$ and $H^0(B,\Omega_B^{d-1})\ne0$.
\end{enumerate}
Then \eqref{eq:universal-pair} and \eqref{eq:universal-volume} hold
for every class $\alpha\in H^{1,1}_{\BC}(X,\R)$ and every pair of
smooth representatives $u,v\in\alpha$. If
$\int_{X(u,\leq1)}u^n>0$, then $\alpha$ is big.
These conclusions hold in particular when $d\leq3$.
\end{theorem}

Conditions (2) and (3) of Theorem \ref{thm:geometric} concern 
only the
base $B$, and there is no restriction on the dimension of $X$. The
theorem applies to compact K\"ahler manifolds of dimension at most
three (see Corollary \ref{cor:small-base}) and to rationally connected
compact K\"ahler manifolds of any dimension 
(see Section \ref{ss1.2}). Condition (1) can also be read on the
base: $X$ is projective if and only if $B$ is projective. Indeed, in
the MRC configuration \eqref{eq:mrc-diagram-s2}, the fibration
$\widetilde X\to B$ is projective by Lemma \ref{lem:forms-descent} and
\cite[Theorem 1.1]{ClaudonHoring}. Thus if $B$ is projective, then
$\widetilde X$
is projective and $X$ is Moishezon; since $X$ is K\"{a}hler, it is
projective by \cite[Theorems 2.2.14, 2.2.16]{MaMarinescu2007}.
Conversely, if $X$
is projective, its meromorphic image $B$ is Moishezon, hence projective.
If $H^2(B,\OO_B)=0$, Lemma \ref{lem:forms-descent} and bimeromorphic
invariance of holomorphic two-forms give $H^2(X,\OO_X)=0$, so $X$ is
projective (see Lemma \ref{lm:kodaira}).

Condition (1) is a special case of the following theorem.

\begin{theorem}\label{thm:projective-intro}
On every complex projective manifold $X$ of dimension $n$,
\eqref{eq:universal-pair} and \eqref{eq:universal-volume} hold for every
class $\alpha\in H^{1,1}_{\BC}(X,\R)$ and all smooth
representatives $u,v\in\alpha$.
If $\int_{X(u,\leq1)}u^n>0$, then $\alpha$ is big.
The same conclusions hold on every compact complex manifold
$X$ admitting a compact K\"ahler modification $Z\to X$ and a surjective
holomorphic map $f:Z\to B$ onto a projective manifold $B$
such that $H^0(Z_b,\Omega_{Z_b}^2)=0$ for every regular value $b\in B$ of $f$,
where $Z_b=f^{-1}(b)$.
\end{theorem}

This includes every Moishezon manifold, by taking a projective
modification, and every compact K\"ahler manifold of
algebraic dimension $a(X)\geq\dim X-1$,
since every fibre of its resolved algebraic reduction over a regular value
is a point or a curve.

Proposition \ref{input:zero} shows that for any
$\alpha\in H^{1,1}_{\BC}(X,\R)$ on a compact K\"{a}hler manifold
$X$, we have
\begin{equation}\label{eq:zero-infimum-intro}
  \inf_{v\in\alpha,\ v\,\mathrm{ smooth}}
  \int_{X(v,0)}v^n\leq\Vol_X(\alpha).
\end{equation}
In \cite{DemaillyRiemann}, Demailly conjectured that the equality
holds for compact complex manifolds (see also
\cite[Conjecture 1.1]{KolodziejTosatti}). He proved this
volume equality in some special cases
\cite{DemaillyRiemann,DemaillyConverse}. Using the lower volume bounds
for the difference of two nef classes, the volume equality has been
established for projective manifolds \cite{BDPP, WN}.
  Ko\l odziej--Tosatti \cite{KolodziejTosatti} extended the equality
   for nef classes to more general geometric settings.

In \cite[(3.2)]{DemaillyRiemann}, Demailly already showed
for every compact complex manifold
(see also \cite{DemaillyConverse, DiNezzaTrapani2024}) that
\begin{equation}\label{eq:zero-sup-intro}
  \inf_{v\in\alpha,\ v\,\mathrm{ smooth}}
  \int_{X(v,0)}v^n\geq\Vol_X(\alpha).
\end{equation}
Therefore, together with \eqref{eq:zero-infimum-intro} and the
modification invariance 
{(Lemmas \ref{lm:s2fujiki}, \ref{lm:modinvariance})},
we {obtain} the volume equality for all manifolds
of Fujiki class $\mathcal{C}$, without Hypothesis (NV).
\begin{corollary}\label{cor:equalityconjecture}
If $X$ is a compact complex manifold of Fujiki class $\mathcal{C}$,
then for any $\alpha\in H^{1,1}_{\BC}(X,\R)$, we have
\begin{equation}\label{eq:zero-equal-intro}
  \Vol_X(\alpha)=\inf_{v\in\alpha,\ v\,\mathrm{ smooth}} \int_{X(v,0)}v^n.
\end{equation}
\end{corollary}

{On compact K\"ahler manifolds the equality
\eqref{eq:zero-equal-intro} is already known.
Ko\l odziej--Tosatti explained in \cite{KolodziejTosatti}} that the
orthogonality of
approximate Zariski decompositions gives the inequality
\eqref{eq:zero-infimum-intro} {and hence} \eqref{eq:zero-equal-intro}.
Tosatti’s recent preprint \cite{Tosatti} establishes exactly the
required orthogonality on every compact Kähler manifold, hence
already implies a proof of Corollary \ref{cor:equalityconjecture}
for compact K\"{a}hler manifolds.  The extension to the case of
Fujiki class $\mathcal{C}$ is straightforward
(Lemmas \ref{lm:s2fujiki}, \ref{lm:modinvariance}; 
see also \cite[\S 2]{DemaillyConverse}).
{In Proposition \ref{input:zero} we give a direct proof
of \eqref{eq:zero-infimum-intro}, which uses from \cite{Tosatti} only a
technical
lemma} \cite[Proposition 2.3]{Tosatti}.

\subsection{Related results}

Combining Demailly's holomorphic Morse inequalities with Boucksom's
volume formula \cite{Demailly1985,Boucksom} gives
\eqref{eq:universal-volume} when $\alpha$ is a real linear combination
of first Chern classes of holomorphic line bundles, that is,
$\alpha$ lies in the N\'{e}ron--Severi subspace of $X$. {This subspace}
may be a proper subspace of $H^{1,1}_{\BC}(X,\R)$, even when $X$ is
projective. Earlier cases for which \eqref{eq:universal-volume} was
established on $H^{1,1}_{\BC}(X,\R)$ include irreducible holomorphic
symplectic manifolds and limits
of projective manifolds with maximal Picard number
\cite[Theorem 10.12 and the preceding discussion]{BDPP}, as well as
compact K\"ahler manifolds with Hermitian semipositive anticanonical
bundle \cite[Proposition 3.7(ii)]{Cao}. A heat kernel approach to
the holomorphic Morse inequalities on the N\'{e}ron--Severi subspace
is explained in \cite{LMMW2026a}.

A related form of the transcendental Morse inequality{, the weak
version \cite[Conjecture 10.1(ii)]{BDPP},} concerns
differences of nef classes. For nef $\alpha,\beta$, it asserts that
\begin{equation}\label{eq:weakT}
  \Vol_X(\alpha-\beta)\geq
  \int_X\alpha^n-n\int_X\alpha^{n-1}\wedge\beta,
\end{equation}
in particular, if the right-hand side is strictly positive, then
$\alpha-\beta$ is big.

{On every compact K\"{a}hler manifold, Popovici \cite{PopoviciBigness}
proved that $\Vol_X(\alpha-\beta)>0$ when the right-hand side of
\eqref{eq:weakT} is strictly positive} (cf. also \cite{XiaoMorse}){,
and a weaker bound than \eqref{eq:weakT} was obtained in}
\cite{TosattiCurrents,PopoviciVolume}. {Witt Nystr\"om \cite{WN}
established \eqref{eq:weakT} on projective manifolds.}
  When $X$ is projective, we fix a K\"ahler metric $\omega$ on it and
choose K\"ahler forms
$a_\varepsilon,b_\varepsilon$ in the respective classes
$\alpha+\varepsilon[\omega],\beta+\varepsilon[\omega]$. Applying Theorem
\ref{thm:projective-intro}
  to $a_\varepsilon-b_\varepsilon$ and using the
pointwise eigenvalue inequality \cite[remarks following Conjecture
10.1]{BDPP}
gives $\Vol_X(\alpha-\beta)\geq\int_X(a_\varepsilon^n-
n a_\varepsilon^{n-1}\wedge b_\varepsilon)$,
hence we get \eqref{eq:weakT} as $\varepsilon\to0$.
This gives another proof of Witt Nystr\"om's {theorem. The argument is
not circular:}
Proposition \ref{input:zero} uses {from \cite{Tosatti} only
Lemma \ref{lem:gauduchon-separation}, which Tosatti proves} by
Hahn--Banach separation{,} independently of his weak Morse inequalities
\cite[Proposition 2.3]{Tosatti}. Recently Tosatti \cite{Tosatti}
established \eqref{eq:weakT} {on} arbitrary compact K\"{a}hler
manifolds. The main technique of  \cite{Tosatti} is the mass
concentration technique which first appeared in Demailly's visionary
paper \cite{MR1205448}. This strategy was first implemented in
\cite[Proof of Theorem 10.4]{BDPP} in the projective case towards
\eqref{eq:weakT}, and resulted in a sub-optimal constant. {Our
proof of Theorem \ref{thm:geometric} follows a different route: it
combines the heat kernel method with geometric arguments.}

\subsection{Strategy of proof}
The central part is to prove the comparison \eqref{eq:universal-pair}
under the {conditions} of Theorem \ref{thm:geometric}, and then we
compare the index-zero
Morse integrals with the volume function to complete the proof of
Theorem \ref{thm:geometric}. This means that we need to
establish the following two inequalities: fix a class
$\alpha\in H^{1,1}_{\BC}(X,\R)$ and a smooth representative
$u\in\alpha$,
\begin{equation}\label{eq:outline-chain}
  \int_{X(u,\leq 1)}u^n \leq \inf_{\substack{v\in\alpha \\
  v\mathrm{\,\,smooth\,}}}  \int_{X(v,0)}v^n \leq \Vol_X(\alpha).
\end{equation}

The idea behind the first inequality is seen in the case
$\alpha=c_1(L)$ for a holomorphic line bundle $L$. For smooth
representatives $u,v\in\alpha$ there are Hermitian metrics $h$ and $h'$
on $L$ with $u=c_1(L,h)$ and $v=c_1(L,h')$. Applying
\eqref{eq:0.1westlake} to $(L,h)$ with $q=1$ and to $(L,h')$ with
$q=0$, we obtain
\begin{equation}
\begin{split}
\frac{p^n}{n!}\int_{X(u,\leq1)}u^n-o(p^n)
&\leq\dim H^0(X,L^{\otimes p})-\dim H^1(X,L^{\otimes p})\\
&\leq\dim H^0(X,L^{\otimes p})
\leq\frac{p^n}{n!}\int_{X(v,0)}v^n+o(p^n),
\end{split}
\label{eq:0.13intro}
\end{equation}
because the cohomology groups do not depend on the metric. Letting
$p\to+\infty$ in \eqref{eq:0.13intro} gives \eqref{eq:universal-pair}. 
For the classes inside the N\'eron--Severi space, we can still use 
a sequence of holomorphic line bundles such that the cohomology groups' 
dimensions still approximate the signed Morse integrals 
as in \eqref{eq:0.13intro} (cf. \cite{DemaillyRiemann, LMMW2026a}). 
However, a class
outside the N\'eron--Severi space is not the Chern class of a
holomorphic line bundle or its limits. The key strategy is that 
we can carry out the same argument for Hermitian
line bundles with unitary connections which do not define holomorphic
structures, with spectral spaces of Laplacians in place of cohomology
groups.

We sketch the proof of  the comparison \eqref{eq:universal-pair} under
the {conditions} of Theorem \ref{thm:geometric} as follows:

\noindent
\textbf{(1) Heat kernel method and the analytic inequality.}
Theorem \ref{thm:support-comparison} proves
\eqref{eq:universal-pair} on a compact K\"ahler manifold $M$
{which has the support property of} Definition \ref{def:support}:
every class in $H^2(M,\OO_M)$
restricts to zero outside an effective divisor $D$. 
For {a given closed smooth real $(1,1)$-form} $u$ on $M$, in
Proposition \ref{prop:connections}, we construct a sequence of
smooth Hermitian line bundles $(L_p, h_p,\nabla^{L_p})$ with
unitary connections {and integers $A_p\to +\infty$ such that the first
Chern forms satisfy $c_1(L_p,\nabla^{L_p})-A_pu\to0$ in the smooth
topology and have} small $(0,2)$-components supported
near $D$. Then we apply the heat kernel method to this sequence of
line bundles following the work of Ma--Marinescu
\cite[\S 1.6 and \S 3.2]{MaMarinescu2007} and
Liu--Ma--Marinescu--Wang \cite{LMMW2026a} (see also \cite{CLMM23}){.
In} Theorem \ref{thm:3.27Paris} {we show that the
spectral counts of the associated} Kodaira-like Laplacians {converge,
after normalization, to} the
signed Morse integrals of $u$; {compare} 
\cite[Theorem 1.12]{DemaillyRiemann}.

Let $v$ be a smooth closed real $(1,1)$-form cohomologous to $u$.
By Lemma \ref{lem:cutoff}, we can approximate {$v$ outside $D$ by forms
$u+\ddc\psi_\delta$, where each $\psi_\delta\geq0$ is a smooth
function which vanishes near $D$}. Perturbing the Hermitian metric $h_p$
on $L_p$ by these potentials preserves two features: the perturbed
metric agrees with $h_p$ near $D$, and its curvature form has the same
small $(0,2)$-component. {Together with the sign of $\psi_\delta$,
these} properties allow us to compare the
signed Morse integrals of $u$ and $v$ as in \eqref{eq:universal-pair}
using the spectral counts for the
corresponding {Kodaira-like} Laplacians via Theorem
\ref{thm:3.27Paris}.
This finally proves Theorem \ref{thm:support-comparison} under
the support property.

\noindent
\textbf{(2) A commutative diagram to transfer the support property.}

The main geometric step in the proof of Theorem \ref{thm:geometric}
is to construct the following commutative diagram of holomorphic maps.
We use these maps to transfer either 
the support property \eqref{eq:support} or the
comparison in \eqref{eq:universal-pair} from one manifold to another.
\begin{equation}\label{eq:maindiagram}
\begin{tikzcd}
W \arrow[r, "{\widetilde f}"] \arrow[d, "{\widetilde r}"'] &
Y \arrow[d, "{r}"] \\
Z \arrow[r, "{f}"'] \arrow[d, "{\mu}"'] &
B \\
X
\end{tikzcd}
\end{equation}

In the diagram, the manifold $X$ is any given (connected) compact
K\"{a}hler manifold, and $B,Y,Z,W$ are compact K\"{a}hler manifolds
constructed from $X$. {The map $\mu$ is a modification, and $f$ is a
holomorphic model of the maximal rationally connected
quotient of $X$} (see Theorem \ref{thm:MRC-manifold}). {The map
$r:Y=\PP_B(\mathcal F)\to B$ is the projective bundle of a holomorphic
vector bundle $\mathcal F$ on $B$, and $W=Z\times_BY$ is the fibre
product, with projections $\widetilde r$ and $\widetilde f$.}
Following the arrows in
the diagram, we outline the main steps in the
proof of Theorem \ref{thm:geometric}:
\begin{itemize}
\item[(a)] In case (1), Theorem \ref{thm:support-comparison}
applies directly on $X$, as in the proof of
Theorem \ref{thm:projective-intro}: a projective manifold has the
support property \eqref{eq:support} along any very ample divisor, 
because the complement is Stein.
\item[(b)] Under {condition (2) or (3) of}
Theorem \ref{thm:geometric}, {we may assume $d\geq2$, since $X$ is
projective if $d\leq1$. Then} we show in
Proposition \ref{prop:almost-top-support} that the manifold $Y$
has the support property \eqref{eq:support} along some divisor{.}
{The proof rests on hard Lefschetz theorems, the one with multiplier
ideal sheaves \cite{DPSHardLefschetz} in case (2), and the classical
one in case (3).}
{Since the very general fibres of $f$ carry no holomorphic one-forms
or two-forms, the support property passes from $Y$ to $W$
(Lemma \ref{lem:forms-descent}), and}
Theorem \ref{thm:support-comparison} applies {on $W$}.
In Lemma \ref{lem:bundle-limit}, we show {that} the comparison
\eqref{eq:universal-pair} can be transferred along the {projective
bundle $\widetilde r$},
hence it holds on $Z${, and} then on $X$ {by
Lemma \ref{lem:finite-descent}}.
\end{itemize}

\noindent
\textbf{(3) The construction of the diagram \eqref{eq:maindiagram}.}
{The maps} in \eqref{eq:maindiagram} are constructed
  in Theorem \ref{thm:MRC-manifold}{, in}
  Proposition \ref{prop:almost-top-support} {and in the proof of
  Proposition \ref{prop:fibration-transfer}}. In particular,
  the manifold $B$ in \eqref{eq:maindiagram} is {a smooth compact
  K\"ahler model of the base of the maximal rationally connected
  quotient} of $X$, which
   is non-uniruled {by Theorem \ref{thm:mrc-quotient}}.

To complete the proof of Theorem \ref{thm:geometric}, it remains
to relate the infimum over smooth representatives to volume.
In Section \ref{sec:volume}, we {prove} Proposition \ref{input:zero}
using a scalar trace equation and Tosatti's Gauduchon separation
argument \cite[Proposition 2.3]{Tosatti}
(see Lemma \ref{lem:gauduchon-separation}). This supplies the second
inequality in \eqref{eq:outline-chain} and completes
{the proof of} Theorem \ref{thm:geometric}.

To obtain Theorem \ref{thm:universal} for arbitrary compact K\"{a}hler
{manifolds}, it remains to verify that the manifold $B$ in
the diagram \eqref{eq:maindiagram} satisfies {condition (2)} of
Theorem \ref{thm:geometric}, which is what Hypothesis (NV)
  asserts. {Hypothesis (NV) would follow from the announced results in
  the following way. Since} $B$ is non-uniruled, Ou's theorem \cite{Ou}
  (see Theorem \ref{thm:Ou-2025}) gives
pseudo-effectivity of $K_B$. The logarithmic Iitaka
subadditivity
theorem \cite[Corollary 6.2]{Sep26} and good divisorial decomposition
theorem \cite[Definition 2.1 and Theorem 2.13]{Oct6}
announced in OpenAI's preprints would then give
$c_1(K_B)=\{G\}_{\BC}$ for an effective real divisor $G$, as shown in
Proposition \ref{prop:canonical-effectivity}.
Finally, {in Section \ref{sec:nonvanishing} we prove
Theorem \ref{thm:universal} under Hypothesis (NV) and obtain}
Theorem \ref{thm:fujiki} by
modification invariance.

The paper is organized as follows.
In Section \ref{sec:preliminaries}, we fix notation and recall
the necessary definitions and related results. In Section 
\ref{sec:comparison}, we introduce the support property \eqref{eq:support}
and prove Theorem \ref{thm:support-comparison} using the heat kernel
method and {a Diophantine approximation of} any given closed smooth
real $(1,1)$-form.
In Section \ref{sec:projective-support}, we construct
{a projective bundle} over the base manifold $B$ which has
the support property, provided that $B$ satisfies
 {condition (2) or (3) of} Theorem \ref{thm:geometric}.
In Section \ref{sec:rational-quotient}, we prove
the comparison \eqref{eq:universal-pair} in Theorem \ref{thm:geometric}
using the {properties} of the MRC quotient.
In Section \ref{sec:volume}, we prove \eqref{eq:zero-infimum-intro}{,
deduce Corollary \ref{cor:equalityconjecture},}
and complete the {proofs of Theorems \ref{thm:projective-intro}
and \ref{thm:geometric}}.
In Section \ref{sec:nonvanishing}, we prove Theorem \ref{thm:universal}
and Theorem \ref{thm:fujiki} under Hypothesis (NV),
and deduce this hypothesis from results announced in
OpenAI's preprints \cite{Sep26, Oct6}.

In this paper, we will work on connected complex manifolds, 
and the word \emph{connected} will usually be omitted. 
Moreover, the dimension of a complex manifold always means its 
complex dimension.

\par\medskip

\noindent{\bf Acknowledgments}. 
B.\ Liu is partially supported by NSFC No.\ 12601091 and by the 
University Start-up Fund (No.\ YJKY260008) of Great Bay University.
X.\ Ma is partially supported by the Nankai Zhide Foundation, 
NSFC No.\ 12621005, Central Government-Guided Fund Project for 
Local Science and Technology Development in Tianjin 
(No.\ 25ZYZYJC00010),  ANR-14-CE25-0012-01, 
and received funding through the Institutional Strategy of
the University of Cologne within the German Excellence Initiative.
G.\ Marinescu is partially supported by the 
DFG-funded project SFB TRR 191 `Symplectic Structures in Geometry, 
Algebra and Dynamics' (Project-ID 281071066\,--\,TRR 191),
and by the ANR-DFG project `QuasiDy\,--\,Quantization, Singularities, 
and Holomorphic Dynamics' (Project-ID 490843120).
X.\ Qin is partially supported by the Nankai Zhide Foundation,
CPSF grants 2025M783109, 2026T190821, and GZB20260739.

\par\medskip

\noindent{\bf AI interaction.} ChatGPT drew our attention to the 
preprints \cite{Sep26, Oct6}, which were written by 
 an AI model of OpenAI, and guided us in exploring the algebraic 
 aspect of the problem.

\section{Notation and preliminaries}\label{sec:preliminaries}
In this section, we fix the conventions that will apply throughout, 
and we recall the necessary definitions and results on cohomology groups,
normal K\"{a}hler spaces, maximal rationally connected quotients and the
volume function on Bott--Chern classes.

This section is organized as follows. In Section \ref{ss1.1} we recall our
conventions for cohomology groups on complex manifolds and the
definition of a proper modification; in Section \ref{ss1.2} we recall the
definition of log resolution of a complex space, together with an
important theorem of Ou on uniruled compact K\"ahler manifolds
\cite[Theorem~1.1]{Ou}; in Section \ref{ss1.3} we recall the theory of
maximal rationally connected (MRC) quotients for compact K\"ahler
manifolds; in Section \ref{ss1.4} we discuss Bott--Chern cohomology 
and divisor classes; in Section \ref{ss:2.3singular} we recall 
singular Hermitian metrics on
holomorphic line bundles, effective divisors, and the related results
on multiplier ideal sheaves; in Section \ref{ss1.6} we recall the 
positivity of $(1,1)$-Bott--Chern classes and the volume function; finally,
in Section \ref{ss1.7} we introduce our notation for the signed 
Morse integrals of smooth real $(1,1)$-forms.

\subsection{Complex manifolds and cohomological conventions}\label{ss1.1}
Let $X$ be a complex manifold without boundary of dimension $n$,
with holomorphic tangent bundle $T_hX$ and holomorphic cotangent
bundle $T_h^\ast X=(T_hX)^\ast$. We write $TX$ for its real
tangent bundle and $T_\C X:=TX\otimes_\R\C$ for its
complexification. The complex structure gives the natural splittings
\begin{equation}\label{eq:1.1westlake}
T_\C X=T^{1,0}X\oplus T^{0,1}X,
\qquad
T_\C^\ast X=T^{\ast(1,0)}X\oplus T^{\ast(0,1)}X,
\end{equation}
where $T^{1,0}X$, equipped with its natural holomorphic structure,
is canonically isomorphic to $T_hX$. For $0\leq p,q\leq n$, the
bundle of $(p,q)$-covectors is
\begin{equation}\label{eq:1.2westlake}
\Lambda^{p,q}(T_\C^\ast X)
=\Lambda^p(T^{\ast(1,0)}X) \wedge \Lambda^q(T^{\ast(0,1)}X).
\end{equation}

For $0\leq r\leq n$, let $\Omega^r_X$ denote the sheaf of holomorphic 
$r$-forms on $X$, that is, the sheaf of holomorphic sections of
the holomorphic bundle 
$\Lambda^r(T^{\ast}_h X)\simeq \Lambda^r(T^{\ast(1,0)}X)$. 
Let $H^q(X, \Omega^r_X)$ denote the corresponding $q$-th sheaf 
cohomology group. When $r=0$, $\Omega^0_X$ is just the structure 
sheaf $\OO_X$ of $X$, that is, the sheaf of holomorphic functions on $X$. 
The canonical line bundle is
$K_X=\Lambda^n(T_h^\ast X)$, whose sheaf of holomorphic sections
is $\Omega_X^n$. In general, for a holomorphic vector bundle $E$ over $X$, 
we often use the same notation $E$ to denote the sheaf of 
the holomorphic sections of $E$ on $X$.

Let $\Omega^{r,q}(X,\C)
=\mathscr{C}^\infty(X,\Lambda^{r,q}(T^\ast_\C X))$ 
denote the space of smooth $(r,q)$-forms on $X$, and 
let $\ov{\partial}: \Omega^{r,q}(X,\C)\to \Omega^{r,q+1}(X,\C)$ 
be the Dolbeault operator, we have $\ov{\partial}^2=0$. 
Then for $0\leq r\leq n$, we have 
the Dolbeault complex $(\Omega^{r,\bullet}(X,\C), \ov{\partial})$, 
and the associated Dolbeault cohomology groups 
$H^{r,q}_{\ov{\partial}}(X,\C)$. The Dolbeault isomorphism gives 
the identification 
\begin{equation}
H^{r,q}_{\ov{\partial}}(X,\C)\simeq H^q(X, \Omega^r_X).
\label{eq:2.1sheaf}
\end{equation}
In particular, we have $H^{0,2}_{\ov{\partial}}(X,\C)
\simeq H^2(X, \OO_X)$ and $H^{1,1}_{\ov{\partial}}(X,\C)
\simeq H^1(X, \Omega^1_X)$.

Let \(H^\bullet(X,\mathbb{Z})\) (respectively, 
\(H^\bullet(X,\mathbb{R})\) and \(H^\bullet(X,\mathbb{C})\)) 
denote the sheaf cohomology groups of \(X\) with coefficients 
in \(\mathbb{Z}\) (respectively, \(\mathbb{R}\) and \(\mathbb{C}\)).
 Moreover, let \(H^\bullet_{\mathrm{dR}}(X,\C)\) denote 
 the complex de Rham cohomology groups of \(X\).
  Note that we always have a canonical isomorphism 
  $H^\bullet_{\mathrm{dR}}(X,\C)\simeq H^\bullet(X,\mathbb{C})$.

\begin{definition}
A holomorphic map $\mu:\widetilde X\to X$ between connected
complex manifolds is called a \emph{proper modification} if it is
proper, surjective and bimeromorphic. Here properness means that
$\mu^{-1}(K)$ is compact for every compact subset $K\subset X$,
and bimeromorphicity means that there exists a proper closed
analytic subset $A\subset X$ such
that $\mu$ restricts to a biholomorphism
\begin{equation}
\mu:\widetilde X\setminus \mu^{-1}(A)\xrightarrow{\;\sim\;}X\setminus A.
\end{equation}
If $A$ is the smallest analytic subset that satisfies 
the above condition, we call 
$\mathrm{Exc}(\mu):=\mu^{-1}(A)\subset\widetilde{X}$ 
the exceptional locus of $\mu$.
\end{definition}

\begin{definition}\label{def:Fijiki}
A compact complex manifold $X$ belongs to
\emph{Fujiki class $\mathcal C$} if it admits a proper modification
$\mu:\widetilde X\to X$ from a compact K\"ahler manifold
$\widetilde X$; equivalently, $X$ is bimeromorphic to a compact
K\"ahler manifold.
\end{definition}

We recall Kodaira's criterion for projectivity.
\begin{lemma}\label{lm:kodaira}
Let $X$ be a compact K\"{a}hler manifold with $H^2(X,\OO_X)=0$, 
then $X$ is projective.
\end{lemma}
\begin{proof}
By the Dolbeault isomorphism and Hodge decomposition on a compact
K\"ahler manifold $X$, 
\begin{equation}\label{eq:1.5dec26}
H^{2}(X,\mathcal{O}_X)=H^{0,2}_{\bar\partial}(X,\C)
\cong\overline{H^{0}(X,\Omega_X^{2})}.
\end{equation}
By our assumption, the spaces in \eqref{eq:1.5dec26} are zero, 
hence $H^{1,1}_{\BC}(X,\R)$ is spanned by the first Chern classes of 
holomorphic line bundles on $X$. 

Since the K\"{a}hler cone of $X$ is a nonempty open cone in 
$H^{1,1}_{\BC}(X,\R)$, it contains an integral K\"{a}hler class. 
Therefore, by the Kodaira embedding theorem 
(see \cite[Theorem 5.1.12]{MaMarinescu2007}), $X$ is projective.
\end{proof}

\subsection{Normal K\"{a}hler spaces and log resolution}\label{ss1.2}

We need to recall some properties about the (reduced) complex spaces. 
We refer to \cite{MR755331}, \cite[Appendix B.1]{MaMarinescu2007} 
and \cite[\S 2]{MR3626594} for the discussions on complex spaces 
and the related topics. Recall that a chart $(U,\tau, V)$ on
 a complex space $X$ consists of an open set $U\subset X$, 
 a closed complex space $V\subset G\subset \C^N$ in an open set $G$
  of $\C^N$ and a biholomorphic map $\tau: U\to V$. 
  The map $\tau:U\to G\subset \C^N$ is called a local embedding of $X$. 
  Let $X=X_{\mathrm{reg}}\cup X_{\mathrm{sing}}$ denote 
  the decomposition of $X$ into its subsets of regular and 
  singular points. A reduced complex space $(X,\mathcal{O}_X)$
   is called normal if for each $x\in X$, the local ring 
   $\mathcal{O}_{X,x}$ is integrally closed in its quotient field 
   $\mathscr{M}_X$. Every normal complex space is locally 
   pure-dimensional and its singular locus $X_{\mathrm{sing}}$ 
   is a closed complex subspace of $X$ with 
   $\mathrm{codim}\, X_{\mathrm{sing}} \geq 2$.

A K\"{a}hler form or metric on a complex space $X$ is a current 
$\omega$ on $X$ whose local potentials $\varphi$ 
on a local chart $U$ (that is, $\omega=\ddc \varphi$ on 
$U\cap X_{\mathrm{reg}}$) extend to smooth strictly
 plurisubharmonic functions in local embeddings of $X$ to $\C^N$.
  We call $X$ a K\"{a}hler space if it admits a K\"{a}hler form.

\begin{definition}\label{def:resolution}
A \emph{resolution of singularities} of $X$ is a proper
bimeromorphic morphism $\mu\colon\widetilde{X}\to X$ from a smooth
compact complex manifold $\widetilde{X}$ such that $\mu$ restricts
to an isomorphism over $X_{\mathrm{reg}}$. The exceptional locus
$\operatorname{Exc}(\mu)=\mu^{-1}(X_{\mathrm{sing}})$ is then a
divisor in $\widetilde{X}$; if this divisor has simple normal
crossings, we say that $\mu$ is a \emph{log resolution} (of the
pair $(X,X_{\mathrm{sing}})$).
\end{definition}

Now we recall Hironaka's theorem on the resolution of singularities;
the following version can be found in \cite[Theorems 2.1.13, 2.1.15]{MaMarinescu2007} 
and \cite[Lemma 2.2]{MR3626594} (see also \cite{MR1440306}).
\begin{theorem}\label{thm:resolution}
Let $X$ be a compact normal complex space. Then $X$ admits a log
resolution $\mu\colon\widetilde{X}\to X$, which can be chosen to be
a finite composition of blow-ups with smooth centres lying over
$X_{\mathrm{sing}}$. If $X$ is a compact
normal K\"ahler space, then $\widetilde{X}$ is a compact K\"ahler
manifold.
\end{theorem}

A property holds at a \emph{general point} of a complex space
$X$ if it holds outside a proper closed analytic subset of $X$.
It holds at a \emph{very general point} if it holds outside a 
countable union of proper closed analytic subsets. 
Note that in \cite{MR1191735, Campana}, the very general 
points here are called general points there.

\begin{definition}
Let $X$ be a compact K\"{a}hler manifold or generally a compact 
normal K\"{a}hler space. A \emph{rational curve}
in $X$ is the image of a nonconstant holomorphic map 
from $1$-dimensional complex projective space $\mathbb{CP}^1$ to $X$. 
We say that $X$ is \emph{uniruled} if a
general point of $X$ lies on a rational curve, and
\emph{rationally connected} if a general pair of points of $X$
lies on a common rational curve.
\end{definition}

For the classical theory in the projective setting, see
\cite[Chapter~4]{Deb01}. For uniruledness and rational connectedness 
of compact complex
manifolds, see \cite{Fuj81, MR1189503, MR610537, MR1151311, MR1191735,
Campana, GHS03, HoringMRC, BDPP}. In particular, a rationally 
connected compact K\"{a}hler manifold is projective 
(see \cite[\S 3]{MR610537} and \cite[\S 2]{HoringMRC}).

The seminal paper of Boucksom--Demailly--P\u{a}un--Peternell \cite{BDPP}
investigated a conjecture \cite[Conjecture 0.1]{BDPP} about 
the equivalence between the uniruledness of a compact K\"{a}hler 
manifold and its Kodaira dimension $\kappa(X)=-\infty$. 
Then they proved in \cite[Corollary 0.3]{BDPP} that, for a projective 
manifold $X$, if the canonical 
bundle $K_X$ is not pseudo-effective, then $X$ is uniruled.
Then Ou \cite{Ou} extended this result to compact K\"{a}hler manifolds :
\begin{theorem}[{\cite[Theorem~1.1]{Ou}}]\label{thm:Ou-2025}
Let $X$ be a compact K\"{a}hler manifold, then $X$ is uniruled if and 
only if $K_X$ is not pseudo-effective.
\end{theorem}

The results announced in OpenAI's recent 
preprints \cite{Sep26, Oct6}, in combination with Ou's result above, 
would confirm the full conjecture 
 \cite[Conjecture 0.1]{BDPP} for all compact K\"{a}hler manifolds. 
 A consequence of these announced results is a key step 
 in our approach to Theorem~\ref{thm:universal}, which will be given
  in Section \ref{sec:nonvanishing}.

\subsection{Maximal rationally connected (MRC) quotient}\label{ss1.3}
In this subsection, we recall the theory of maximal rationally 
connected (MRC) quotient by Campana \cite{Campana}; 
see also \cite{GHS03, HoringMRC}.

\begin{definition}
Let $X$, $Y$ be two compact normal K\"{a}hler spaces. 
A meromorphic map $q:X\dashrightarrow Y$ is an
\emph{almost holomorphic fibration} if there are dense analytic
Zariski-open subsets $X^\circ\subset X$ and $Y^\circ\subset Y$
such that
\begin{equation}
q|_{X^\circ}:X^\circ\longrightarrow Y^\circ
\end{equation}
is a proper surjective holomorphic map with connected fibres.
\end{definition}

We recall the existence and characterization of the maximal
rationally connected quotient in the compact K\"ahler setting; see 
\cite{Campana}, \cite[Ch. IV, Theorem 5.4]{MR1440180}, 
\cite[Corollary~1.4]{GHS03} and \cite[Theorem~2.10]{HoringMRC}.

\begin{theorem}
\label{thm:mrc-quotient}
Let $X$ be a compact K\"ahler manifold. There exists an almost
holomorphic fibration
\begin{equation}
q:X\dashrightarrow Q
\end{equation}
with rationally connected very general fibres and non-uniruled compact 
normal K\"ahler space $Q$. The quotient is unique up to
bimeromorphic equivalence of the base $Q$. (Note that a very general 
fibre means the fibre of a very general point).

Moreover, if $\psi:X\dashrightarrow Z$ is another almost
holomorphic fibration with rationally connected very general fibres,
then there exists an almost holomorphic fibration
$\tau:Z\dashrightarrow Q$ such that $q=\tau\circ\psi$.
\end{theorem}

For the construction and the characterization by chains of rational
curves, see \cite[Th\'eor\`eme~2.3 and Remarques~2.8]{MR1191735}.
For the compact K\"ahler statement, including the non-uniruledness
of the base, see \cite[Theorem~2.10]{HoringMRC}. We call $q$ the
\emph{maximal rationally connected fibration} of $X$ and write
$\mathrm{MRC}(X)$ for the bimeromorphic equivalence class
 of the base $Q$.

For our purposes, we replace this meromorphic quotient map by a
holomorphic fibration between compact K\"ahler manifolds. 
By Theorem \ref{thm:resolution}, we take a log resolution
\begin{equation}
\nu:B\longrightarrow Q,
\end{equation}
where $B$ is a compact K\"ahler 
manifold and $\nu$ is
a finite composition of blow-ups with smooth centres lying over
$Q_{\mathrm{sing}}$. Furthermore, $B$ is non-uniruled, 
since uniruledness is invariant under bimeromorphic modifications.

Let $\Gamma\subset X\times B$ be the graph of the meromorphic map
$h:=\nu^{-1}\circ q$, with projections $p_X:\Gamma\to X$ and
$p_B:\Gamma\to B$. The map $p_X$ is a modification. Applying
\cite[Theorem~2.1.24]{MaMarinescu2007} to the bimeromorphic map
$p_X^{-1}:X\dashrightarrow\Gamma$, we obtain a finite composition
of blow-ups with smooth centres $\mu:\widetilde X\to X$ and a
holomorphic map $s:\widetilde X\to\Gamma$ such that $p_X\circ s=\mu$.
Thus $\widetilde X$ is a compact K\"ahler manifold, and
$f:=p_B\circ s$ is a surjective holomorphic map. We obtain the diagram
\begin{equation}\label{eq:mrc-diagram-s2}
\begin{tikzcd}[row sep=large, column sep=large]
\widetilde{X} \arrow[r, "f"] \arrow[d, "\mu"'] & B \arrow[d, "\nu"] \\
X \arrow[r, dashed, "q"']                       & Q,
\end{tikzcd}
\end{equation}
where $\nu\circ f=q\circ\mu$ as meromorphic maps.

\begin{theorem}\label{thm:MRC-manifold}
Let $X$ be a compact K\"{a}hler manifold, then there exists 
a commutative diagram \eqref{eq:mrc-diagram-s2} such that
\begin{itemize}
\item $\widetilde{X}$, $B$ are compact K\"{a}hler manifolds, 
and $Q$ is a non-uniruled compact normal K\"{a}hler space;
\item $B$ is non-uniruled, and $\nu: B\to Q$ is a log resolution;
\item $\mu: \widetilde{X}\to X$ is a proper modification;
\item $q:X\dashrightarrow Q$ is an MRC quotient;
\item $f:\widetilde{X}\to B$ is a surjective holomorphic map
with rationally connected very general fibres.
\end{itemize}
We will call the diagram \eqref{eq:mrc-diagram-s2} together with 
the above properties an MRC configuration of $X$, and the K\"{a}hler 
manifold $B$ is called the smooth K\"{a}hler model of $\mathrm{MRC}(X)$.
\end{theorem}
\begin{proof}
After restricting to a suitable dense analytic Zariski-open
subset $B^\circ\subset B$, the map $\nu$ is an isomorphism
over its image and $f$ is smooth over $B^\circ$. For very general
$b\in B^\circ$, the modification $\mu$ induces a bimeromorphic
map
\begin{equation}
f^{-1}(b)\dashrightarrow q^{-1}\bigl(\nu(b)\bigr).
\end{equation}
Both fibres are smooth compact K\"ahler manifolds, and the
fibre on the right is rationally connected. By the bimeromorphic
invariance of rational connectedness, we conclude that
$f^{-1}(b)$ is rationally connected. In particular, the very general 
fibres of $f$ are connected.

Then by the Stein factorization of $f$ 
(see \cite[Theorem B.1.10]{MaMarinescu2007}), the finite morphism to 
$B$ (which is normal) in the Stein factorization of $f$
is consequently bimeromorphic and hence 
an isomorphism (see  \cite[Theorem B.1.11]{MaMarinescu2007}). 
Thus $f$ has connected fibres everywhere.
We have therefore obtained a holomorphic fibration
$f:\widetilde X\to B$ with rationally connected very general fibre
and non-uniruled base, with both $\widetilde X$ and $B$ being 
compact K\"ahler manifolds.
\end{proof}

\subsection{Bott--Chern cohomology and divisor classes}\label{ss1.4}

For a compact complex manifold $X$, our conventions are 
(cf. \eqref{eq:0.3westlake})
\begin{equation}\label{eq:normalization}
 \dd^c=\frac{\sqrt{-1}}{4\pi}(\db-\partial),\qquad \text{thus }\,
 \ddc=\frac{\sqrt{-1}}{2\pi}\partial\db.
\end{equation}
Let
$\Omega^{1,1}(X,\mathbb R):=\Omega^{1,1}(X,\C)\cap \Omega^2(X,\R)$ 
denote the space of smooth real
$(1,1)$-forms. The real Bott--Chern cohomology group in bidegree
$(1,1)$ is defined as
\begin{equation}
H_{\mathrm{BC}}^{1,1}(X,\mathbb R)
=
\frac{
\{u\in\Omega^{1,1}(X,\mathbb R): du=0\}
}{
\{\ddc\psi:\psi\in \mathscr{C}^\infty(X,\mathbb R)\}
}.
\end{equation}
A closed real $(1,1)$-current $T$ represents a class
$\alpha\in H_{\mathrm{BC}}^{1,1}(X,\mathbb R)$ if
\begin{equation}
T=u+\ddc\psi,
\end{equation}
where $u$ is a smooth representative of $\alpha$ and $\psi$ is a
global real distribution on $X$. We denote this class by $\{T\}_\BC$.
For a smooth closed form $u$, we write $[u]$ for its de Rham class 
(or Dolbeault class, depending on the context).

If $X$ is compact K\"ahler, the $\partial\bar\partial$-Lemma gives
natural identifications
\begin{equation}
H_{\mathrm{BC}}^{1,1}(X,\mathbb C)
\simeq H^{1,1}_{\mathrm{dR}}(X,\C)
\subset H^2_{\mathrm{dR}}(X,\mathbb C),
\end{equation}
and
\begin{equation}\label{eq:real-BC-dR}
H_{\mathrm{BC}}^{1,1}(X,\mathbb R)
\simeq H^{1,1}_{\mathrm{dR}}(X,\C)\cap H^2_{\mathrm{dR}}(X,\mathbb R).
\end{equation}
We use these identifications without further comment. In
particular, two cohomologous smooth closed real $(1,1)$-forms
differ by $\ddc$ of a smooth real function. 

For a smooth Hermitian line bundle $(L,h^L)$, let $\nabla^L$ be a
unitary connection and $R^L=(\nabla^L)^2$ for its curvature,
an imaginary-valued two-form. The first Chern form is
\begin{equation}
c_1(L,h^L)=\frac{\sqrt{-1}}{2\pi} R^L
\end{equation}
which is a real closed $2$-form on $X$ by the unitarity of $\nabla^L$. 
Let $[c_1(L,h^L)]\in H^2(X,\mathbb R)$ be its first Chern class in 
de Rham cohomology, which is independent of the compatible choices 
of $(h^L,\nabla^L)$.

When $L$ is holomorphic and we take $\nabla^L$ to be its Chern connection
with respect to $h^L$, then $c_1(L,h^L)$ is a real closed 
$(1,1)$-form on $X$, whose Bott--Chern class, denoted by 
$c_1(L):=\{c_1(L,h^L)\}_\BC\in H_{\mathrm{BC}}^{1,1}(X,\mathbb R)$, 
is independent of $h^L$. When $X$ is compact and K\"{a}hler, 
by the identification \eqref{eq:real-BC-dR}, we can identify 
$c_1(L)=[c_1(L,h^L)]$ in  $H^2(X,\mathbb R)$.

A (Weil) divisor on $X$ is a finite sum
\begin{equation}
D=\sum_i m_iD_i,
\qquad m_i\in\mathbb Z,
\end{equation}
where the $D_i$ are distinct irreducible analytic hypersurfaces. 
Sometimes, to emphasize the integral coefficients, we call it 
an integral divisor.
It is called effective, written $D\geq0$, if $m_i\geq0$ for every $i$.
An $\mathbb R$-divisor is defined similarly, with real
coefficients. For an $\mathbb R$-divisor $G=\sum_i g_iD_i$, we set
\begin{equation}
\lceil G\rceil=\sum_i\lceil g_i\rceil D_i.
\end{equation}
In particular, $\lceil G\rceil$ is an effective integral divisor
whenever $G$ is effective.

Note that on complex manifolds, the Weil divisors are always Cartier. 
Then an integral divisor $D$ determines a holomorphic line bundle
$\mathcal O_X(D)$ and a canonical meromorphic section $s_D$
satisfying (see \cite[\S 2.1]{MaMarinescu2007})
\begin{equation}
\operatorname{div}(s_D)=D.
\end{equation}
If $D$ is effective, then $s_D$ is holomorphic. In a local
holomorphic frame, it is represented by a local equation of $D$.
For any nonzero meromorphic section $s$, the notation
$\operatorname{div}(s)$ records its zeros and poles with their
multiplicities.

For a real divisor $G=\sum_i g_iD_i$, its integration current is
\begin{equation}
[G]=\sum_i g_i[D_i],
\end{equation}
where $[D_i]$ is the current of integration over $D_i$.
It is a closed real $(1,1)$-current, and $G$ is effective if and
only if $[G]$ is positive. We denote its Bott--Chern class by
$\{G\}_\BC\in H_{\mathrm{BC}}^{1,1}(X,\mathbb R)$. 
Moreover, by the Poincar\'e--Lelong formula, we have
\begin{equation}
c_1\bigl(\mathcal O_X(D)\bigr)=\{D\}_\BC.
\end{equation}

When comparing Bott--Chern classes by effective $\mathbb R$-divisors, 
we use the convention
\begin{equation}
\alpha\geq\beta
\quad\Longleftrightarrow\quad
\alpha-\beta=\{G\}_\BC
\quad\text{for some effective $\mathbb R$-divisor $G$.}
\end{equation}

\subsection{Singular Hermitian metrics and effective divisors}
\label{ss:2.3singular}

Let $B$ be a compact K\"ahler manifold of dimension $d$.
A singular Hermitian metric $h^L$ on a holomorphic line bundle $L$
is given in local holomorphic frames by
\begin{equation}
|e|_{h^L}^2=e^{-\varphi},
\qquad
\varphi\in L^1_{\mathrm{loc}}(B,\R).
\end{equation}
Its first Chern current has a local expression
\begin{equation}
c_1(L,h^L)=\ddc \varphi.
\end{equation}
It is a well-defined real closed $(1,1)$-current on $B$.
The line bundle $L$ is \emph{pseudo-effective} if it admits such
a metric with $c_1(L,h^L)\geq0$. In this case, the local weights
can be chosen plurisubharmonic.

For a metric with semipositive curvature, its multiplier ideal
sheaf is the coherent ideal sheaf defined by
\begin{equation}
\mathcal I(h^L)_x
=
\left\{
f\in\mathcal O_{B,x}:
|f|^2e^{-\varphi}\in L^1_{\mathrm{loc}}
\text{ near }x
\right\}.
\end{equation}
This definition is independent of the choice of local
holomorphic frame and is unchanged by multiplying the metric
by a smooth positive function.

The $\partial\bar\partial$-Lemma for currents implies that every
closed positive real $(1,1)$-current $T$ representing $c_1(L)$ 
is the curvature current of a singular Hermitian metric on $L$.
Indeed, for a smooth reference metric $h_0$, one can write
\begin{equation}
T=c_1(L,h_0)+\ddc\psi
\end{equation}
with $\psi$ being a global real distribution. By the positivity 
of $T$ and \cite[Ch. III, Proposition 1.19]{DemAG2012}, there exists 
a local plurisubharmonic function $\phi$ such that $T=\ddc\phi$ holds locally. As a consequence, $\psi$ is locally integrable, 
and the metric $h^L:=h_0e^{-\psi}$ then satisfies $c_1(L,h^L)=T$.

We apply this construction when the canonical class is represented
by an effective $\mathbb R$-divisor. Suppose that
\begin{equation}
c_1(K_B)=\{G\}_\BC,
\qquad
G=\sum_i g_iD_i\geq0.
\end{equation}
Set
\begin{equation}
A=\lceil G\rceil=\sum_i a_iD_i,
\qquad
L=\mathcal O_B(A)\otimes K_B^{-1}.
\end{equation}
Since
\begin{equation}
c_1(L)=\{A-G\}_\BC,
\qquad
A-G=\sum_i(a_i-g_i)D_i\geq0,
\end{equation}
there exists a singular Hermitian metric $h^L$ on $L$ with
\begin{equation}
c_1(L,h^L)=[A]-[G]\geq0.
\end{equation}

\begin{lemma}\label{lem:section}
Under the above setting, we have
\begin{equation}
s_A\in
H^0\bigl(
B,\,
K_B\otimes L\otimes\mathcal I(h^L)
\bigr),
\end{equation}
where $s_A$ denotes the canonical section of $\mathcal O_B(A)$.
\end{lemma}
\begin{proof}
To verify this, choose local equations $f_i$ for the components
$D_i$. In a local holomorphic frame of $L$, the weight of $h^L$
has the form
\begin{equation}
\varphi
=
\sum_i(a_i-g_i)\log|f_i|^2+v,
\end{equation}
where $v$ is smooth. Fix a smooth Hermitian metric $h^K$ on
$K_B$, and equip
$K_B\otimes L=\mathcal O_B(A)$ with the induced metric
$h^A=h^K\otimes h^L$. Since $s_A$ is locally represented by
a local meromorphic function $\prod_i f_i^{a_i}$ 
(see \cite[(2.1.5)]{MaMarinescu2007}), we obtain
\begin{equation}
|s_A|_{h^A}^2 = b\prod_i|f_i|^{2g_i},
\end{equation}
where $b$ is a smooth positive function. The right-hand side is
locally bounded because $g_i\geq0$. Thus the local coefficients
of $s_A$ belong to $\mathcal I(h^L)$, proving Lemma \ref{lem:section}. 
\end{proof}

\subsection{Positivity and volume of Bott--Chern classes}\label{ss1.6}
Let $X$ be a connected compact complex manifold of dimension $n$, 
and we fix a smooth Hermitian metric $\Theta$ on it.

\begin{definition}\label{defn:nef}
A real $(1,1)$-Bott--Chern class is pseudo-effective if it
contains a closed positive current, and big if it contains a
K\"ahler current $T\geq c\Theta$ for some $c>0$. Note that 
a given holomorphic line bundle $L\to X$ is pseudo-effective (or big) 
if and only if its first Chern class 
$c_1(L)\in H_{\mathrm{BC}}^{1,1}(X,\mathbb R)$ is pseudo-effective 
(or big).

For a smooth representative $\omega$, the class is nef if for each
$\varepsilon>0$ there is a real smooth function $\varphi_\varepsilon$
such that
\(
 \omega+\frac{\sqrt{-1}}{2\pi}\partial\ddbar\varphi_\varepsilon
 >-\varepsilon\Theta.
\)
The pseudo-effective cone is closed; on a K\"ahler manifold, the nef
cone is the closure of the K\"ahler cone.
\end{definition}

\begin{definition}\label{def:log-poles}
A closed $(1,1)$-current $T$ on $X$ is said to have
\emph{logarithmic poles} if there exist a modification
$\mu\colon\widetilde{X}\to X$, an effective $\mathbb{R}$-divisor
$E$ on $\widetilde{X}$ and a smooth closed $(1,1)$-form $\beta$ on
$\widetilde{X}$ such that
\begin{equation}\label{eq:log-poles}
\mu^{\ast}T=[E]+\beta .
\end{equation}
\end{definition}

Write $E=\sum_j\lambda_j E_j$ in \eqref{eq:log-poles}. 
If $T=\ddc\varphi$ locally
on $X$, then \eqref{eq:log-poles} is equivalent to the following
local expression on $\widetilde X$:
\begin{equation}\label{eq:log-potential}
  \varphi\circ\mu
  =\sum_j\lambda_j\log|g_j|^2+g,
  \qquad g \in \mathscr{C}^\infty,\qquad \ddc g=\beta\, \text{ locally},
\end{equation}
where $g_j$ is a local holomorphic defining function of $E_j$ 
on \(\widetilde X\) and the sum runs
over the components meeting the coordinate neighborhood.
In particular, $T$ is smooth outside the proper analytic subset
$\mu(\operatorname{Exc}(\mu)\cup\operatorname{Supp}E)$ of $X$.

We recall a regularization theorem due to Demailly \cite{MR1158622} 
for the K\"{a}hler currents; see also \cite[Theorem~2.4]{Boucksom} 
and \cite[Theorem~2.3.10]{MaMarinescu2007}.

\begin{theorem}
\label{thm:dem-reg}
Let $T$ be a K\"ahler current on a compact complex manifold $X$.
Then $T=\lim_{m\to+\infty}T_{m}$ in weak topology of currents, 
where each $T_{m}$ is a K\"{a}hler current in the 
same cohomology class $\{T\}_\BC$, having
logarithmic poles with coefficients in $\frac{1}{m}\mathbb{Z}$. 
More precisely, there exist modifications 
$\mu_{m}\colon\widetilde{X}_{m}\to X$ such that
\begin{equation}\label{eq:dem-approx}
\mu_{m}^{\ast}T_{m}=[E_{m}]+\beta_{m},
\end{equation}
where $E_{m}$ is an effective $\mathbb{Q}$-divisor on
$\widetilde{X}_{m}$ with coefficients in $\frac{1}{m}\mathbb{Z}$ 
and $\beta_{m}$ is a smooth K\"{a}hler form. Moreover, we have 
$T_{m,\mathrm{ac}}\to T_{\mathrm{ac}}$ almost everywhere as 
$m\to +\infty$, where $T_{\ac}$, $T_{m,\mathrm{ac}}$ denote 
the absolutely continuous part of $T$, $T_m$ respectively.
\end{theorem}

Parallel to \eqref{eq:volume}, we recall another definition 
of the volume given by Boucksom \cite[Definition~1.3]{Boucksom}.
Let $\alpha$ be a pseudo-effective real Bott--Chern class
on a compact K\"{a}hler manifold $X$. For a closed positive current $T$ 
in the class $\alpha$, let $T_{\ac}$
be its absolutely continuous part. Then the wedge power
$(T_{\ac})^n$ is well defined almost everywhere, and we set
\begin{equation}\label{eq:volume2}
  \Vol_X(\alpha)
  \;=\;
  \sup_{T\in\alpha,\; T\ge 0}\;\int_X (T_{\ac})^n,
\end{equation}
and set $\Vol_X(\alpha)=0$ when $\alpha$ is not pseudo-effective. 
We use the same definition on compact complex manifolds 
of Fujiki class $\mathcal{C}$.

On a compact K\"ahler manifold $X$, the volume $\Vol_X(\alpha)$ defined
in \eqref{eq:volume2} agrees with the volume defined in \eqref{eq:volume}.
Suppose first that $\alpha$ is big. Let $T\in\alpha$ be 
a K\"{a}hler current
with logarithmic poles, and choose a log resolution
$\mu\colon\widetilde X\to X$ as in \eqref{eq:log-poles}, so that
$\mu^\ast T=\beta+[E]$, where $\beta$ is a smooth closed semipositive
$(1,1)$-form and $E$ is an effective $\R$-divisor. Away from the
exceptional locus and the support of $E$, the map $\mu$ identifies
$\beta$ with the smooth part of $T$. Since the omitted analytic sets
have Lebesgue measure zero, change of variables gives
\begin{equation}
  \int_{\widetilde X}\beta^n=\int_X (T_{\ac})^n.
\end{equation}
Thus every term in the supremum \eqref{eq:volume} also occurs in
\eqref{eq:volume2}. For the reverse inequality,
\cite[Lemma~4.4]{Boucksom} gives a sequence of K\"ahler currents
$T_j\in\alpha$ with analytic singularities (hence they have logarithmic
poles; see also Theorem \ref{thm:dem-reg}) such that
\begin{equation}
  \lim_{j\to\infty}\int_X (T_{j,\ac})^n=\Vol_X(\alpha).
\end{equation}
Resolving the logarithmic poles of each $T_j$ and applying the same
identity shows that the supremum in \eqref{eq:volume} is at least
$\Vol_X(\alpha)$. Therefore, these two definitions coincide for 
big classes.

If $\alpha$ is pseudo-effective but not big, its current volume
vanishes by \cite[Theorem~4.7]{Boucksom}. Its divisorial volume 
\eqref{eq:volume} is
also zero by convention, since $\alpha$ contains no K\"ahler current.
Both definitions assign zero to classes outside the pseudo-effective
cone. The two volumes therefore agree for every real $(1,1)$-Bott--Chern
class on $X$.

For manifolds of Fujiki class $\mathcal{C}$, the volume
\eqref{eq:volume2} is invariant under K\"ahler modifications, and
the agreement of the two definitions \eqref{eq:volume} and 
\eqref{eq:volume2} is transferred from a K\"ahler modification. 
More precisely, we have the following lemma.

\begin{lemma}\label{lm:s2fujiki}
Let $X$ be a compact complex manifold of Fujiki class 
$\mathcal{C}$, and let $\mu:Y\to X$ be a proper modification 
with a compact K\"ahler manifold $Y$. 
Then for any $\alpha\in H^{1,1}_\BC(X,\R)$, 
the volumes defined in \eqref{eq:volume2} satisfy
\begin{equation}
\Vol_Y(\mu^\ast \alpha)=\Vol_X(\alpha).
\end{equation}
Moreover, the volume of $\alpha$ defined in \eqref{eq:volume} 
is equal to the volume of $\alpha$ defined in \eqref{eq:volume2}.
\end{lemma}
\begin{proof}
First compare positive currents in $\alpha$ and $\mu^\ast \alpha$.
Positive currents in $\alpha$ can be pulled back to $\mu^\ast \alpha$ 
using their local plurisubharmonic potentials 
(see \cite[Ch. III, Proposition 1.19]{DemAG2012}). 
Conversely, let $u$ be a smooth representative of $\alpha$. Let
$S=\mu^\ast u+\ddc\psi\geq0$ be a current in $\mu^\ast\alpha$. 
Note that, since the proper modification $\mu$ is a generically finite map, 
the push-forward $\mu_\ast \psi$ of the potential is 
well defined as a current on $X$ 
(see \cite[Ch. III, Proposition 1.17]{DemAG2012}). Then 
$\mu_\ast S=u+\ddc(\mu_\ast \psi)\geq0$, since
$\mu_\ast \mu^\ast u=u$ and proper pushforward commutes with $\ddc$. Thus
$\alpha$ is pseudo-effective exactly when $\mu^\ast \alpha$ is.
On the isomorphism locus of the modification $\mu$, 
change of variables preserves the
absolutely continuous top mass in both directions. Since the omitted
analytic subsets have Lebesgue measure zero, taking the two suprema
therefore gives $\Vol_Y(\mu^\ast \alpha)=\Vol_X(\alpha)$; the equality
also holds for non-pseudo-effective classes by definition; 
see also \cite[Proposition 4.1]{Boucksom} and 
\cite[\S 2]{DemaillyRiemann}.

It remains to compare the two definitions of the volume on $X$. 
In this paragraph we write $\Vol_X(\alpha)$ for the volume 
\eqref{eq:volume2} and
$\Vol'_X(\alpha)$ for the volume \eqref{eq:volume}. If $\alpha$ is not big,
then $\Vol'_X(\alpha)=0$. If $\alpha$ is big, then, as in the comparison on
compact K\"ahler manifolds above, every term of the supremum
\eqref{eq:volume} occurs in \eqref{eq:volume2}. Hence
$\Vol'_X(\alpha)\le\Vol_X(\alpha)$ in both cases. 

For the reverse
inequality we may assume that $\Vol_X(\alpha)=\Vol_Y(\mu^\ast\alpha)>0$, so
that $\mu^\ast\alpha$ is big by \cite[Theorem~4.7]{Boucksom}. Let
$S=\mu^\ast u+\ddc\psi\in\mu^\ast\alpha$ be a K\"ahler current with
logarithmic poles, and let $\nu\colon\widetilde Y\to Y$ be a modification
with $\nu^\ast S=[E]+\beta$ as in \eqref{eq:log-poles}. Fix a K\"ahler form
$\theta_Y$ on $Y$ and a Hermitian form $\theta_X$ on $X$, and choose
$\varepsilon>0$ and $C>0$ with $S\ge\varepsilon\theta_Y$ and
$\mu^\ast\theta_X\le C\theta_Y$. Then
$\mu_\ast S=u+\ddc(\mu_\ast\psi)\ge(\varepsilon/C)\theta_X$ is a K\"ahler
current in $\alpha$. In particular, $\mu_\ast\psi$ coincides almost
everywhere with a quasi-plurisubharmonic function on $X$, which we still
denote by $\mu_\ast\psi$. Since $\mu$ is biholomorphic outside proper 
analytic subsets (hence of Lebesgue measure zero), 
$(\mu_\ast\psi)\circ\mu$ and $\psi$ are
two quasi-plurisubharmonic functions on $Y$ which coincide almost
everywhere. Since a quasi-plurisubharmonic function is determined by its
values almost everywhere, we get $(\mu_\ast\psi)\circ\mu=\psi$, that is,
$\mu^\ast(\mu_\ast S)=S$. Therefore
$(\mu\circ\nu)^\ast(\mu_\ast S)=[E]+\beta$, so $\mu_\ast S$ is a K\"ahler
current with logarithmic poles in $\alpha$, and its term in
\eqref{eq:volume} is $\int_{\widetilde Y}\beta^n$. Taking the supremum over
$S$ and using the agreement of the two definitions on the K\"ahler
manifold $Y$, we obtain
$\Vol'_X(\alpha)\ge\Vol_Y(\mu^\ast\alpha)=\Vol_X(\alpha)$.
The proof of Lemma \ref{lm:s2fujiki} is complete.
\end{proof}

\subsection{Signed Morse integrals of 
\texorpdfstring{$(1,1)$}{(1,1)}-forms}\label{ss1.7}
Let $X$ be a connected compact complex manifold of dimension $n$. 
Let $\Theta$ be a smooth Hermitian metric on $X$, for any smooth 
real $(1,1)$
form $\theta$, there exists an orthonormal basis 
$\{w^j\}_{j=1}^n$ of $T^{\ast (1,0)}X$ with respect to 
the Hermitian metric induced by $\Theta$ and real numbers 
$\lambda_1,\ldots, \lambda_n$ such that
\begin{equation}
\theta=\sqrt{-1}\sum_{j=1}^n \lambda_j w^j\wedge \overline{w}^j.
\end{equation}
These real numbers $\lambda_1,\ldots, \lambda_n$ are called 
the eigenvalues of $\theta$ with respect to the metric $\Theta$. 
The eigenvalues of $\theta$ certainly depend on the choices of 
Hermitian metrics, but the numbers of negative eigenvalues, 
strictly positive eigenvalues and zero eigenvalues are independent 
of the choice of $\Theta$.

For a smooth real $(1,1)$
form $\theta$ and $0\leq j\leq n$, let 
\begin{equation}\label{eq:1.41index}
X(\theta, j):=\{x\in X\,:\, \theta \text{ is nondegenerate at } 
x \text{ and has exactly } j \text{ negative eigenvalues}\},
\end{equation}
and put $X(\theta,\leq 1) =X(\theta, 0)\cup X(\theta, 1)$.
Set
\begin{equation}\label{eq:morse-integrals}
 I_{j,X}(\theta)=\int_{X(\theta,j)}(-1)^j\theta^n,\qquad
 F_X(\theta)=I_{0,X}(\theta)-I_{1, X}(\theta)
       =\int_{X(\theta,\leq 1)}\theta^n.
\end{equation}

The following lemma is elementary.
\begin{lemma}\label{lem:truncated-determinant}
For $0\leq j\leq n$, on the space of $n\times n$ Hermitian matrices,
the signature-truncated determinant
\begin{equation}\label{eq:truncated-determinant}
 \Phi_j(A)=
 \begin{cases}
 (-1)^j\det A,& A\text{ is nondegenerate of negative index }j,\\
 0,&\text{otherwise}
 \end{cases}
\end{equation}
is nonnegative and continuous. Consequently $I_{j,X}(\theta)$ 
and $F_X(\theta)$
are continuous functions in the real $(1,1)$-form $\theta$.
\end{lemma}

Finally, we recall the modification invariance of the 
Morse integrals, which was formulated in 
\cite[Proposition 2.1]{DemaillyConverse} for K\"{a}hler manifolds.
\begin{lemma}\label{lm:modinvariance}
Let $\mu\colon Y\to X$ be a proper modification of compact complex 
manifolds of dimension $n$, with $Y$ being K\"{a}hler. 
Let $u$ be a smooth closed real
$(1,1)$-form on $X$, and let $v=\mu^*u+\ddc\phi$ for some
$\phi\in \cC^\infty(Y,\mathbb R)$. Then there exist
$u_j=u+\ddc\psi_j$, with $\psi_j\in \cC^\infty(X,\mathbb R)$, 
such that, simultaneously for $q=0,1$,
\begin{equation}\label{eq:invariance}
  \lim_{j\to+\infty}\int_{X(u_j,\leq q)}u_j^n
  =\int_{Y(v,\leq q)}v^n.
\end{equation}
Consequently, for every $\alpha\in H^{1,1}_{\mathrm{BC}}(X,\mathbb R)$,
\begin{equation}
 \inf_{\substack{u\in\alpha \\ 
 u\mathrm{\,\,smooth\,}}}  \int_{X(u,0)}u^n
  =
 \inf_{\substack{v\in\mu^\ast \alpha \\ 
 v\mathrm{\,\,smooth\,}}}  \int_{Y(v,0)}v^n.
\end{equation}
\end{lemma}
\begin{proof}
If $X$ is K\"{a}hler, this lemma is implied by the proof of 
\cite[Proposition 2.1]{DemaillyConverse}, 
where the ideas can also be adapted to the general case. 
Note that by assumption, $X$ is of Fujiki class $\mathcal{C}$. 
We adapt the cutoff in 
\cite[proof of Proposition~2.1, (2.3)]{DemaillyConverse}
by choosing the logarithmic pole on $Y$. Let $S\subset X$ be a proper
analytic subset such that $\mu$ is biholomorphic over whose complement, 
and put $E=\mu^{-1}(S)$. Choose a quasi-psh function $\rho$ with 
logarithmic poles along $E$, smooth on $Y\setminus E$ (see
\cite[Lemma~2.1(i)]{DP04}). We may normalize $\phi\ge2$, 
and as in Demailly's
proof  \cite[\S 2]{DemaillyConverse}, the regularized maximum
$\Psi_j=\max_{\mathrm{reg}}(\phi+j^{-1}\rho,0)$ vanishes near $E$
and descends to a smooth function $\psi_j$ on $X$. Thus
$v_j=\mu^*u_j$ converges smoothly to $v$ off $E$. Convexity of the
regularized maximum gives $v_j\ge-C\omega$ for a fixed Kähler form
$\omega$ on $Y$ and a constant $C>0$ independent of $j$.

For $q=0,1$, set 
\begin{equation}
b_q(v_j)=\mathbf{1}_{Y(v_j,\leq q)}v_j^n\,,\quad\, a(v_j)=(v_j+2C\omega)^n.
\end{equation}
Since $|\lambda|\le\lambda+2C$ for every
$\lambda\ge-C$, we have $|b_q(v_j)|\le a(v_j)$. 
By Lemma \ref{lem:truncated-determinant}, both densities
converge almost everywhere to their counterparts for $v$ as $j\to+\infty$. 
Stokes' theorem on $Y$ gives
\begin{equation}\label{eq:equalvj}
\int_Y a(v_j)=\int_Y a(v).
\end{equation}
Finally, applying Fatou's lemma to both 
$a(v_j)+b_q(v_j)$ and
$a(v_j)-b_q(v_j)$ and using \eqref{eq:equalvj}, we obtain
\begin{equation}
 \int_Y b_q(v)
 \leq\liminf_{j\to+\infty}\int_Y b_q(v_j)
 \leq\limsup_{j\to+\infty}\int_Y b_q(v_j)
 \leq\int_Y b_q(v).
\end{equation}
The conclusion \eqref{eq:invariance} follows by
change of variables over $X\setminus S$. The rest is clear.
\end{proof}

\section{Heat kernel asymptotics and localized spectral comparison}
\label{sec:comparison}

The aim of this section is to compare the signed Morse integral of
one representative with the index-zero integral of another. 
This section contains the important analytic part of our approach 
to the main results, which mainly follows from the heat kernel 
methods developed in detail in the book of Ma and
Marinescu \cite[\S 1.6 and \S 3.2]{MaMarinescu2007} 
adapted to the convergent sequence of approximately holomorphic 
line bundles, see also \cite{CLMM23, LMMW2026a}.

The difficulty is that changing the metric can magnify the error terms
caused by $(0,2)$-components of the curvature forms of the line bundles. 
To deal with this, we introduce a support condition in  
Theorem~\ref{thm:support-comparison} (see Definition \ref{def:support}) 
for the manifolds so that we can concentrate these error terms near 
a divisor. Consequently, we can arrange that the two Hermitian metrics on 
a given line bundle agree
near that divisor,  so that we can compare their corresponding 
spectral spaces, and then pass back to the
signed Morse integrals. The detailed statement is
Theorem~\ref{thm:support-comparison}.

This section is organized as follows. In Section \ref{ss2.1LMMQ} 
we give the
definition of the support property and state the main result,
Theorem~\ref{thm:support-comparison}; in Section \ref{2.2LMMQ} we prove a
technical lemma allowing us to join any two cohomologous closed real
$(1,1)$-forms by a sequence of smooth functions that vanish near the
divisor prescribed by the support property; in Section \ref{ss2.3LMMQ} we
recall the Diophantine approximation of closed real $(1,1)$-forms by
integral ones and prove the existence of a convergent sequence of
smooth line bundles whose curvatures have small $(0,2)$-components
supported near the divisor prescribed by the support property; in
Section \ref{ss2.4LMMQ} we develop the heat kernel method to show that the
spectral counts of the Kodaira-like Laplacians associated with these
line bundles give the Morse integrals. 
Finally, in Section \ref{ss2.5LMMQ} we
present the proof of Theorem~\ref{thm:support-comparison}, based on our
constructions and on the heat kernel asymptotics under the support
property.

In this section, $(M,\omega)$ is a compact K\"ahler manifold of 
complex dimension $n$ equipped with a smooth K\"ahler metric 
$\omega$. Let $J$ be its complex structure, set
\begin{equation}
 g^{TM}(U,V)=\omega(U,JV)\,,\qquad \dd v_M=\omega^n/n!,
\end{equation}
then we obtain a $J$-invariant Riemannian metric $g^{TM}$ and 
the associated Riemannian volume form. 

Let $(L,h^L)$ be a smooth Hermitian line bundle on $M$ with unitary 
connection
$\nabla^L$. Let $R^L=(\nabla^L)^2$ be its curvature form, and 
$c_1(L,\nabla^L)=\frac{\sqrt{-1}}{2\pi}R^L$ be its first Chern form. 
In a local nonvanishing smooth frame $e$ of $L$, write
$\nabla^L=\dd+A$ with the $1$-form $A=A^{1,0}+A^{0,1}$. 
Unitarity of $\nabla^L$ gives
\begin{equation}
A^{1,0}=\partial\log |e|_{h^L}^2-\overline{A^{0,1}}.
\end{equation}
Consequently, if $h^{L \prime}=e^{-\phi}h^L$ for a real smooth 
function $\phi$, 
the connection $(\nabla^L)'=\nabla^L-\partial\phi$ is unitary 
with respect to $h^{L \prime}$ and has the same $(0,1)$-component
as $\nabla^L$. Then we have
\begin{equation}
 (R^L)'=R^L+\partial\db\phi,\qquad
 c_1(L, (\nabla^L)')=c_1(L,\nabla^L)+\ddc\phi.
\end{equation}

The metrics induced by $g^{TM}$ on forms and by $h^L$ on $L$ define 
the $L^2$-inner product on $\Omega^{0,q}(M,L)$ as follows,
\begin{equation}
 \langle s_1,s_2\rangle_{L^2}
 =\int_M \langle s_1(x),s_2(x)\rangle_{h^L, g^{TM}}\,\dd v_M(x),\qquad
 \|s_1\|^2_{L^2}=\langle s_1,s_1\rangle_{L^2}.
\end{equation}
Let the Hilbert space
$L^2_{0,q}(M,L)$ be the completion of $\Omega^{0,q}(M,L)$ in this
norm.

\subsection{The support property and a comparison theorem}\label{ss2.1LMMQ}
Let us start with a geometric condition:
\begin{definition}\label{def:support}
A compact K\"ahler manifold $M$ has the \emph{support property} along
an effective (integral) divisor $D$ if
\begin{equation}\label{eq:support}
 \im\bigl[H^2(M,\OO_M)\longrightarrow H^2(M\setminus\Supp D,
 \OO_{M\setminus\Supp D})\bigr]=0,
\end{equation}
where $\Supp D$ denotes the support of $D$. For the empty divisor $D$, 
this means $H^2(M,\OO_M)=0$.
\end{definition}

The goal of this section is the following comparison under the above 
hypothesis.
\begin{theorem}\label{thm:support-comparison}
If a compact K\"ahler manifold $M$ has the support property along a
proper effective (integral) divisor $D$, then for every 
two cohomologous smooth real closed $(1,1)$-forms $u,v$,
with $F_M(u)$, $I_{0,M}(v)$ defined in \eqref{eq:morse-integrals}, we have
\begin{equation}\label{eq:support-comparison}
 F_M(u)\leq I_{0,M}(v).
\end{equation}
\end{theorem}

The next lemma turns the support property into a statement
about differential forms, which is the first key step in our proof of
Theorem~\ref{thm:support-comparison}.

\begin{lemma}\label{lem:supported-representatives}
Suppose \eqref{eq:support} holds. For any given open neighbourhood $V$ 
of $\Supp D$ and every 
$\alpha\in H^{0,2}_{\ov{\partial}}(M,\C)\simeq H^2(M, \mathcal{O}_M)$, 
there is a smooth $\db$-closed $(0,2)$-form representing $\alpha$ 
whose support is contained in $V$.
\end{lemma}
\begin{proof}
Let $u\in \Omega^{0,2}(M,\C)$ represent $\alpha$ and put 
$U=M\setminus\Supp D$. By the assumption, the Dolbeault cohomology 
class of $u$ vanishes on $U$; hence there
exists a smooth $(0,1)$-form $v$ on $U$ with
$\db v=u|_U$. 

Now let  $V_0$ be an open neighbourhood of $\Supp D$
whose closure is contained in $V$, and we take a smooth function 
$\chi$ which
is zero near $\Supp D$ and one outside $V_0$. Then we extend $\chi v$ by
zero across $D$, which defines a global smooth $(0,1)$-form. 
Then $u-\db(\chi v)$ represents $\alpha$ and
vanishes outside $V_0$. Its support lies in $V$. If $D$ is empty,
$\alpha=0$ and the assertion is immediate.
\end{proof}

The rest of this section will be devoted to the full proof of 
Theorem \ref{thm:support-comparison}.

\subsection{Two cohomologous closed forms and 
convergent integrals}\label{2.2LMMQ}
Now let $u,v$ be two cohomologous smooth closed real $(1,1)$-forms on
$M$, then there exists $\psi\in \mathscr{C}^\infty(M,\R)$ with 
$v=u+\ddc \psi$. In the following lemma, we will modify 
the function $\psi$ to a sequence of smooth functions such that 
their supports are away from the effective divisor $D$ and 
the resulting $(1,1)$-forms approximate $v$. This type of
construction, in combination with 
Lemma \ref{lem:supported-representatives}, allows us to compare 
the spectral counts of the Kodaira-like Laplacians associated 
to $u$ and $v$, and eventually leads to the comparison result in 
Theorem \ref{thm:support-comparison}.

\begin{lemma}\label{lem:cutoff}
Let $u,v$ be cohomologous smooth closed real $(1,1)$ forms and 
let $D$ be a proper effective divisor. There is a constant $C>0$ 
and a family of smooth functions $\psi_\delta\geq0$,
for $\delta \in \,]0,1[\,$, which vanish on neighbourhoods of $\Supp D$, 
such that
\begin{equation}
 v_\delta=u+\ddc \psi_\delta\longrightarrow v
 \quad\hbox{in }\mathscr{C}^\infty_{\mathrm{loc}}(M\setminus\Supp D),
 \qquad v_\delta\geq-C\omega,
 \label{3.3delta}
\end{equation}
and as $\delta\to 0$, we have
\begin{equation}\label{eq:cutoff-integrals}
 I_{j,M}(v_\delta)\longrightarrow I_{j,M}(v)
 \quad(0\leq j\leq n).
\end{equation}
For $D=\emptyset$, one may take one fixed function $\psi$ with
$v=u+\ddc \psi$ and $\psi>0$.
\end{lemma}
\begin{proof}
Write $v=u+\ddc\psi$, and after adding a constant, we can always 
assume that $\psi>2$.
Since $D$ is assumed to be integral, we fix a smooth Hermitian metric  
$h^D$ on the associated holomorphic line bundle $\OO(D)$ 
and let $s_D$ be
its canonical section. Set $\rho=\log|s_D|_{h^D}^2$ on
$M\setminus\Supp D$. By the Poincar\'{e}--Lelong formula
\cite[Theorem 2.3.3]{MaMarinescu2007} and \eqref{eq:normalization}, we have
\begin{equation}
 \ddc\rho=-c_1(\OO(D),h^D)\qquad\text{on }M\setminus\Supp D,
\end{equation}
where $c_1(\OO(D),h^D)$ is the smooth normalized Chern curvature.
In particular, $\ddc\rho$ is bounded there.
Let $m:\R\to[0,\infty[\,$ be a smooth convex function, chosen so that
\begin{equation}
 m(t)=0\ \,\mathrm{\,for\,}\, t\leq-1;\qquad m(t)
 =t\ \,\mathrm{\,for\,}\, t\geq1;
 \qquad 0\leq m'\leq1,
\end{equation}
and for $\delta\in \,]0,1[\,$, we define 
\begin{equation}\label{eq:2.11delta}
\psi_\delta=m(\psi+\delta\rho),
\end{equation}
then it extends to global smooth nonnegative function on $M$, 
which is identically zero near $D$ since $\rho$ tends to $-\infty$ 
along $D$. Note that at a point $x$ away from $D$, 
$\psi(x)+\delta\rho(x)$ tends to $\psi(x)>2$ as $\delta\to 0$,  
which implies that for sufficiently small $\delta>0$,  
$\psi_\delta(x)=\psi(x)+\delta\rho(x)$.

Put $t_\delta=\psi+\delta\rho$. Then we have
\begin{equation}
 v_\delta:=u+\ddc \psi_\delta=(1-m'(t_\delta))u+m'(t_\delta)v
 +\delta m'(t_\delta)\ddc\rho
 +\frac{\sqrt{-1}}{2\pi}m''(t_\delta)\partial t_\delta\wedge\db t_\delta.
\end{equation}
Then by our definition of functions $m$ and $t_\delta$, we obtain 
exactly \eqref{3.3delta} for $\psi_\delta$ in \eqref{eq:2.11delta}, 
$\delta\in \,]0,1[\,$.

Let $C>0$ be the constant in \eqref{3.3delta}. 
Fix $j\in \{0,1,\cdots, n\}$, and choose $A>2C$ large enough that 
$v+A\omega$ is strictly positive. For $\delta\in \,]0,1[\,$, 
set (cf. \eqref{eq:1.41index})
\begin{equation}
 a_\delta=\frac{(v_\delta+A\omega)^n}{\dd v_M},\qquad
 a_0=\frac{(v+A\omega)^n}{\dd v_M},
 \qquad
 b_\delta=\frac{\mathbf1_{M(v_\delta,j)}(-1)^jv_\delta^n}{\dd v_M}.
\end{equation}
Define $b_0$ in the same way using $v$. Note that any eigenvalue
$\lambda(\delta)$ of $v_\delta$ with respect to $\omega$ satisfy 
$\lambda(\delta)\geq-C$, hence
$|\lambda(\delta)|\leq\lambda(\delta)+A$. Therefore
\begin{equation}\label{eq:det-domination}
 0\leq b_\delta\leq a_\delta.
\end{equation}

Now we can proceed as in the proof of Lemma \ref{lm:modinvariance}. 
By Lemma \ref{lem:truncated-determinant} and 
\eqref{3.3delta}, we get
$a_\delta\to a_0$ and $b_\delta\to b_0$ almost everywhere on $M$. 
Moreover, as $\omega$ is a closed form, 
by the Stokes' theorem, we get
\begin{equation}
\int_M a_\delta\,\dd v_M=\int_M a_0\,\dd v_M.
\end{equation}
At last, we apply Fatou's lemma to both $b_\delta$ and  
$a_\delta-b_\delta$, we obtain
\begin{equation}
 \int_M b_0\,\dd v_M
 \leq\liminf_{\delta\to0}\int_M b_\delta\,\dd v_M
 \leq\limsup_{\delta\to0}\int_M b_\delta\,\dd v_M
 \leq\int_M b_0\,\dd v_M,
\end{equation}
then \eqref{eq:cutoff-integrals} follows. 
The proof of Lemma \ref{lem:cutoff} is complete.
\end{proof}

\subsection{Diophantine approximation of real 
\texorpdfstring{$(1,1)$}{(1,1)}-Bott--Chern classes}\label{ss2.3LMMQ}

Now let $X$ be a compact complex manifold of dimension $n$. 
Let $\mathrm{Pic}(X)$ be the Picard group of $X$ consisting of 
the isomorphism classes of holomorphic line bundles on $X$. 
A class $\{u\}_{\BC}\in H^{1,1}_{\BC}(X,\R)$ is in the image of 
the first Chern class $c_1: \mathrm{Pic}(X)\to H^{1,1}_{\BC}(X,\R)$ 
if and only if it is integral (see \cite[\S 5.4]{MR0111056}), 
that is, its image under the canonical morphism 
$H^{1,1}_{\BC}(X,\R) \to H^2(X,\R)$ lies in the image of 
$H^2(X,\Z) \to H^2(X,\R)$. The real subspace $ \mathrm{NS}_\R(X)$ 
of $ H^{1,1}_{\BC}(X,\R)$ spanned by all the first Chern classes 
from  $\mathrm{Pic}(X)$ is called the N\'{e}ron-Severi space of $X$.

For a compact K\"{a}hler manifold $X$, if 
\(H^{0,2}_{\ov{\partial}}(X,\C)\simeq H^2(X,\mathcal{O}_X)=0\), 
then by Hodge decomposition,  $\mathrm{NS}_\R(X)=H^{1,1}_{\BC}(X,\R)$. 
In this special case, following the work on the general sequences 
of holomorphic line bundles \cite{laeng:tel-00002098, DemaillyRiemann}, 
the strong transcendental Morse inequality \eqref{eq:universal-volume}
holds on such $X$; see also \cite{Chiang:2024aa, LMMW2026a}. 
However, in general, $\mathrm{NS}_\R(X)$ may be smaller than 
$H^{1,1}_{\BC}(X,\R)$. A well-known example is a generic complex 
torus of dimension $n\geq 2$ (which is K\"{a}hler), 
for which $\mathrm{NS}_\R(X)=0$, 
whereas $\dim_\R H^{1,1}_{\BC}(X,\R) = n^2$; 
see \cite[Remark 3.11]{Birkenhake_1999}. 

We start with a Diophantine approximation theorem for any closed smooth 
real $(1,1)$-forms on compact K\"{a}hler manifolds, which is 
already well-known, see 
\cite[II. Th\'{e}or\`{e}me 1.3]{laeng:tel-00002098} 
and \cite[\S 1.1]{LMMW2026a}.

\begin{theorem}\label{thm:laeng} Let $X$ be a compact K\"{a}hler 
  manifold with $b_2(X):=\dim_\R H^2(X,\R)\geq 1$, and let $\Theta$ 
  be any smooth Hermitian metric on $X$ that is used to define 
  the $\mathscr{C}^k$-norms on the differential forms. 
  For any closed smooth real $(1,1)$-form $u$ on $X$, there exists 
  a sequence of closed smooth $2$-forms $\{u_p\}_{p\in\mathbb{N}}$ 
  on $X$ and a strictly increasing sequence 
  $\{A_p\to+\infty\}_{p\in\mathbb{N}}\subset \mathbb{N}$ such that 
\begin{equation}
    [u_p]\in H^2(X,\mathbb{Z}),
\end{equation}
and for each $k\in\mathbb{N}$, there exists $C_k>0$ such that 
for all $p$
\begin{equation}
    \|A_pu-u_p\|_{\mathscr{C}^k(X)}\leq C_k A_p^{-1/b_2(X)}.
    \label{eq:3.7conv}
\end{equation}  
\end{theorem}

For the later application, we also recall the construction of $u_p$ 
in the above theorem. We fix a K\"{a}hler metric $\omega$ on $X$, 
and {let $\Delta:=dd^\ast+d^\ast d$ denote the
Hodge--de~Rham Laplacian acting on $\Omega^\bullet(X,\C)$ defined
with respect to $\omega$ (see \cite[\S 1.4.3]{MaMarinescu2007}).} 
Let $\mathcal{H}^2(X,\R)$ (resp. $\mathcal{H}^2(X,\C)$) denote 
the real-valued (resp. complex-valued) harmonic $2$-forms on $X$, 
and let $H: H^{2}_{\mathrm{dR}}(X,\R)\to \mathcal{H}^2(X,\R)$ be 
the linear map that sends each class to its unique harmonic 
representative. Using the fact that $H^2(X,\mathbb Z)$ spans over 
$\mathbb{R}$ whole space $H^2(X,\R)\simeq H^{2}_{\mathrm{dR}}(X,\R)$, 
the classical Dirichlet's approximation theorem 
(see also \cite[II. \S 1.1]{laeng:tel-00002098}) implies that 
there exists a sequence of integral classes 
$\alpha_p\in H^2(X,\mathbb Z)$ and an increasing sequence of 
positive integers $\{A_p\to+\infty\}$ such that, with respect to 
any inner product on $H^2(X,\R)$, 
\begin{equation}
    \|A_p [u]-\alpha_p\| =O\left(A_p^{-1/b_2(X)}\right).
\end{equation} 
Then we can define for each $p$
\begin{equation}\label{eq:3.9harmonic}
u_p:=A_p u+H\left(\alpha_p-A_p[u]\right)\in\Omega^2(X,\R),
\end{equation}
which satisfies the estimate \eqref{eq:3.7conv}. 
Moreover, for each $u_p$, there exists a smooth Hermitian line bundle 
$(L_p,h_p)$ and a unitary connection $\nabla^{L_p}$ on it such that
\begin{equation}\label{eq:3.10bundle}
u_p=c_1(L_p,\nabla^{L_p}).
\end{equation}

Since $u$ is assumed to have bidegree $(1,1)$, according to different 
bidegrees, we write 
\begin{equation}
u_p=u^{(2,0)}_p+u^{(1,1)}_p+u^{(0,2)}_p,
\end{equation}
where $\ov{u^{(1,1)}_p}=u^{(1,1)}_p$ and $\ov{u^{(0,2)}_p}=u^{(2,0)}_p$. 
Then \eqref{eq:3.7conv} implies that
\begin{equation}
    \|A_pu-u^{(1,1)}_p\|_{\mathscr{C}^k(X)}\leq C_k A_p^{-1/b_2(X)}\,,
    \quad   \|u^{(0,2)}_p\|_{\mathscr{C}^k(X)}\leq C_k A_p^{-1/b_2(X)}\,.
    \label{eq:3.7conv-b}
\end{equation} 
Moreover, if $u_p$ is given by \eqref{eq:3.9harmonic}, 
then $u^{(0,2)}_p$ becomes harmonic, that is $\Delta u^{(0,2)}_p=0$.

\begin{remark} 
Note that if $b_2(X)=0$, then every closed smooth real $(1,1)$-form $u$ 
defines an integral class (trivial class), and then we can take $A_p=p$, 
$u_p=pu$ for $p\in\mathbb{N}^\ast$ so that the above estimates 
holds trivially.
\end{remark}

Now we combine Lemma \ref{lem:supported-representatives} 
with \eqref{eq:3.7conv-b} to control the supports of each 
$u^{(0,2)}_p$.
Let $(L,h^L)$ be a smooth Hermitian line bundle on $X$ with unitary 
connection
$\nabla^L$. We define 
\begin{equation}
\ov{\partial}^L=\nabla^{L,(0,1)}: \mathscr{C}^\infty(X,L)
\to\Omega^{0,1}(X,L),
\end{equation}
then we extend it by Leibniz's rule to the operator 
\begin{equation}
\ov{\partial}^L: \Omega^{0,\bullet}(X,L) 
\to\Omega^{0,\bullet+1}(X,L),
\end{equation}
that is, for $j=0,1,\ldots, n-1$ and for any 
$s\in\mathscr{C}^\infty(X,L)$, $\beta\in\Omega^{0,j}(X,\C)$, one has
\begin{equation}\label{eq:2.26Leibniz}
\ov{\partial}^L(\beta\otimes s)=(\ov{\partial}\beta)\otimes s
+ (-1)^j\beta\wedge \ov{\partial}^L s.
\end{equation}
We also denote 
$\ov{\partial}^L_j: \Omega^{0,j}(X,L) \to\Omega^{0,j+1}(X,L)$. 

Note that, unlike the case of Chern connections on holomorphic bundles, 
generally we have $(\ov{\partial}^L)^2\neq 0$. Indeed, 
if $R^{L}=(\nabla^{L})^2$ denotes the curvature form of 
$(L,\nabla^{L})$, then we have
\begin{equation}\label{eq:2.27a}
\db^{L}_{1}\db^{L}_{0}=R^{L,(0,2)}
\wedge :  \mathscr{C}^\infty(X,L)\to\Omega^{0,2}(X,L),
\end{equation}
here $R^{L,(0,2)}$ is the $(0,2)$-component of 
$R^L\in\Omega^2(X,\C)$.

\begin{proposition}\label{prop:connections}
Suppose that $X$ is a compact K\"{a}hler manifold $X$ of dimension 
$n$ and it has the support property \eqref{eq:support} along 
an effective divisor $D$, and let $V$ be an open
neighbourhood of $\Supp D$. Then for every smooth real closed 
$(1,1)$-form
$u$, there are positive integers $A_p\to\infty$ and Hermitian smooth
line bundles $(L_p,h_p)$ indexed by $p\in\mathbb N$, and unitary 
connections $\nabla^{L_p}$ on $L_p$ whose
first Chern forms $v_p:=c_1(L_p,\nabla^{L_p})$ 
satisfy $\Supp(v_p^{(0,2)})\subset V$, and as $p\to+\infty$,
\begin{equation}\label{eq:curvature-approx}
 v_p=A_p u+O(A_p^{-1/b_2(X)})\quad
 \hbox{in }\mathscr{C}^\infty\text{-topology}.
\end{equation}
Here $O(A_p^{-1/b_2(X)})$ in $\mathscr{C}^\infty$-topology means that, 
for each integer $\ell\geq0$, the $\mathscr{C}^\ell$-norm of the error 
term $O(A_p^{-1/b_2(X)})$  is
at most $C_{\ell,V,u}A_p^{-1/b_2(X)}$, for a constant $C_{\ell,V,u}>0$ 
independent of $p$.

Moreover, the operator
$\db^{L_p}_{1}\db^{L_p}_{0}
:  \mathscr{C}^\infty(X,L_p)\to\Omega^{0,2}(X,L_p)$ has order zero 
with support in $V$, and uniformly
bounded pointwise norm for all $p$.
\end{proposition}
\begin{proof}
We fix a K\"{a}hler metric $\omega$ on $X$ and we may assume 
that $b_2(X)>0$. For the form $u$, by Theorem \ref{thm:laeng}, 
we obtain a sequence of closed smooth $2$-forms 
$\{u_p\}_{p\in\mathbb{N}}$ on $X$ and a strictly increasing 
sequence $\{A_p\to+\infty\}_{p\in\mathbb{N}}\subset \mathbb{N}$ 
such that \eqref{eq:3.7conv} holds. Moreover, 
by the discussion after Theorem \ref{thm:laeng}, the real forms $u_p$ 
can be chosen to satisfy that there exists a smooth Hermitian 
line bundle $(L_p,h_p)$ with a unitary connection $\nabla^{L_p}_0$ 
such that
\begin{equation}
u_p=c_1(L_p,\nabla^{L_p}_0)
\end{equation}
and the component $u^{(0,2)}_p$ is harmonic, that is, it lies in 
$\mathcal{H}^2(X,\C)$.

Set $\eta_p:=A_p u-u_p$. Then $\eta_p^{(0,2)}=-u^{(0,2)}_p$ is 
harmonic form. Now we choose a basis $\xi_1,\ldots,\xi_b$ of 
harmonic $(0,2)$
forms, where $b=\dim H_{\ov{\partial}}^{0,2}(X,\C)$, then we write
\begin{equation} 
\eta_p^{(0,2)}=\sum_j a_{p,j}\xi_j\,, \,\quad a_{p,j}\in \C.
\end{equation}
By the estimate in \eqref{eq:3.7conv-b}, we have 
$a_{p,j}=O( A_p^{-1/b_2(X)})$ as $p$ grows.

By the support property assumption, we apply 
Lemma~\ref{lem:supported-representatives} to $\xi_j$, we obtain 
a smooth representative $w_j$ which has support inside $V$ and 
cohomologous to $\xi_j$. We fix smooth
$(0,1)$-forms $\beta_j$ such that $w_j-\xi_j=\db\beta_j$.  
Now we consider a new connection on $L_p$ defined as
\begin{equation}
\nabla^{L_p}:=\nabla^{L_p}_0+2\pi\sqrt{-1}
\left(\sum_{j} a_{p,j}\beta_j+\sum_j \ov{a}_{p,j}\ov{\beta}_j\right),
\end{equation}
then $\nabla^{L_p}$ is still a unitary connection of $(L_p,h_p)$. Set
\begin{equation}
v_p:=c_1(L_p,\nabla^{L_p}).
\end{equation}
Since the coefficient estimates $a_{p,j}=O( A_p^{-1/b_2(X)})$, 
the real forms $v_p$ satisfies \eqref{eq:curvature-approx}. 
A directly computation shows
\begin{equation}
v^{(0,2)}_p=u^{(0,2)}_p-\sum_j a_{p,j}\ov{\partial}\beta_j
=-\sum_{j}a_{p,j}w_j,
\end{equation}
hence  $\Supp(v_p^{(0,2)})\subset V$. 

Finally, consider the connection $\nabla^{L_p}$, then 
$\frac{\sqrt{-1}}{2\pi}\db^{L_p}_{1}\db^{L_p}_{0}=v^{(0,2)}_p\wedge$ 
on degree-zero sections, which is supported inside $V$ and has 
a uniform bound as $p\to+\infty$.
\end{proof}

\subsection{Kodaira-like Laplacians and 
heat kernel asymptotics}\label{ss2.4LMMQ}

Let $(X,\omega)$ be a compact K\"{a}hler manifold of dimension 
$n$, and we may assume that $b_2(X)=\dim H^2(X,\R)>0$ 
for this section.
Let $u$ be a closed real smooth $(1,1)$-form on $X$, and as in 
Theorem \ref{thm:laeng}, we also fix a sequence of the real smooth 
$2$-forms $u_p$ such that the approximation \eqref{eq:3.7conv} holds
and there exists a smooth Hermitian line bundle $(L_p,h_p)$ with 
a unitary connection $\nabla^{L_p}$ such that
\begin{equation}
u_p=c_1(L_p,\nabla^{L_p}).
\end{equation}
In the sequel, we work with the $L^2$-inner product 
$\langle\cdot,\cdot\rangle_{L^2(h_p)}$ on $\Omega^{0,\bullet}(X,L_p)$ 
and the Hilbert space $L^2_{0,\bullet}(X,L_p)$.

For each $p$, let 
$\db^{L_p,\ast}_{j}:\Omega^{0,j+1}(X,L_p)\rightarrow 
\Omega^{0,j}(X,L_p)$ be the formal adjoint of 
\begin{equation}
 \db^{L_p}_{j}:\Omega^{0,j}(X,L_p)\rightarrow \Omega^{0,j+1}(X,L_p).
\end{equation}
with respect to the $L^2$-inner products. On $\Omega^{0,j}(X,L_p)$, 
define the nonnegative quadratic form
\begin{equation}
 Q_{p,j}(s)=\|\db^{L_p}_{j}s\|_{L^2(h_p)}^2+
            \|\db^{L_p,\ast}_{j-1}s\|_{L^2(h_p)}^2.
\end{equation}
Associated with $ Q_{p,j}$, we obtain a Friedrichs realization
\cite[Propositions~C.1.5--C.1.6 and Definition~C.1.7]{MaMarinescu2007} of
\begin{equation}\label{eq:laplacian}
 \Box^{L_p}_j=\db^{L_p}_{j-1}\db^{L_p,\ast}_{j-1}
                      +\db^{L_p,\ast}_{j}\db^{L_p}_{j},
\end{equation}
which is still denoted by the same notation. Then 
$\Box^{L_p}_j$ is a nonnegative self-adjoint second-order elliptic 
operator with principal symbol $\frac{1}{2}\|\xi\|^2_{g^{TX}}$, 
it has a discrete spectrum and smooth eigensections; see
\cite[Theorem~D.1.3 and its proof]{MaMarinescu2007}. 
Set the Laplacian $\Box^{L_p}=\oplus_j \Box_j^{L_p}$.

To analyse the heat kernel asymptotics of $\Box^{L_p}$, we need 
at first to recall the Lichnerowicz formula for $\Box^{L_p}$, 
the detailed computations can be found in \cite[\S 1.4]{MaMarinescu2007}. 
Note that in \cite[\S 1.4]{MaMarinescu2007}, 
the Lichnerowicz formula was explained for holomorphic vector bundles, 
but the arguments can also apply to our setting. 
More precisely, as an analogue of \cite[(1.4.3)]{MaMarinescu2007}, 
we set the first-order differential operator 
\begin{equation}
D_p:=\sqrt{2}(\ov{\partial}^{L_p}+\ov{\partial}^{L_p,\ast}),
\end{equation}
Then by  \eqref{eq:2.27a}, we have
\begin{equation}\label{eq:2.39Lich}
D_p^2=2 \Box^{L_p}+ 2{R^{L_p,(0,2)}}
\wedge +2({R^{L_p,(0,2)}}
\wedge)^\ast. 
\end{equation}
Since $(X,\omega)$ is K\"{a}hler, then the Levi-Civita connection 
$\nabla^{TX}$ preserves the splitting $T_\C X=T^{1,0}X\oplus T^{0,1}X$,
and its restriction on $T^{1,0}X$ is the Chern connection 
$\nabla^{T^{1,0}X}$. Let $\nabla^{\Lambda^{0,\bullet}(T^{\ast}_\C X)}$ 
be the connection on $\Lambda^{0,\bullet}(T^{\ast}_\C X)$ 
induced by $\nabla^{T^{1,0}X}$ which preserves its $\Z$-grading.
Let $\nabla^{\Lambda^{0,\bullet}(T^{\ast}_\C X)\otimes L_p}$ be
the connection on $\Lambda^{0,\bullet}(T^{\ast}_\C X)\otimes L_p$ induced by 
$\nabla^{\Lambda^{0,\bullet}(T^{\ast}_\C X)}$ and $\nabla^{L_p}$.
Let  $R^{K_X^{-1}}$ be
the Chern curvature of the anticanonical bundle of $X$. 
Then, as in \cite[Lemma 1.4.4]{MaMarinescu2007} and by the unitarity 
of $\nabla^{L_p}$, 
for a local orthonormal frame $\{w_j\}_{j=1}^n$ of $T^{1,0}X$ with 
its dual frame $\{w^j\}_j$ of $T^{\ast (1,0)}X$, we have
\begin{equation}\label{eq:2.39Licha}
\ov{\partial}^{L_p}=\sum_j \ov{w}^j\wedge 
\nabla^{\Lambda^{0,\bullet}(T^{\ast}_\C X)\otimes L_p}_{\ov{w}_j}\,,
\quad\, \ov{\partial}^{L_p,\ast}=-\sum_j \iota_{\ov{w}_j} 
\nabla^{\Lambda^{0,\bullet}(T^{\ast}_\C X)\otimes L_p}_{w_j},
\end{equation}
where $\iota_\bullet$ denotes the contraction.
Thus $D_p$ is the Dirac operator on $\Omega^{0, \bullet}(X, L_p)$
associated with the Clifford connection 
$\nabla^{\Lambda^{0,\bullet}(T^{\ast}_\C X)}$ and $\nabla^{L_p}$.
Let $\Delta^{L_p}
=(\nabla^{\Lambda^{0,\bullet}(T^\ast_\C X)\otimes L_p})^\ast
\nabla^{\Lambda^{0,\bullet}(T^\ast_\C X)\otimes L_p}$ 
be the Bochner Laplacian
on $\Lambda^{0,\bullet}(T^\ast_\C  X)\otimes L_p$
which preserves its $\Z$-grading.
By \cite[Theorem 1.3.5]{MaMarinescu2007} and using that $\omega$ is 
K\"ahler as in \cite[Theorem 1.4.7]{MaMarinescu2007}, we get 
\begin{equation}\label{eq:2.39Lichb}
D_p^2= \Delta^{L_p} 
+\frac{1}{2} R^{L_p}(e_i,e_j) {c}(e_i){c}(e_j)
+ R^{K_X^{-1}}(w_i,\ov{w}_j)\ov{w}^j\wedge i_{\ov{w}_i} ,
\end{equation}
here $\{e_j\}_j$ is an orthonormal frame of $(TX, \omega)$,
and $c(\cdot)$ is the associated Clifford action. 
Now by \cite[(1.3.3)]{MaMarinescu2007}, \eqref{eq:2.39Lich}
and \eqref{eq:2.39Lichb},
we get the Lichnerowicz formula 
\begin{equation}\label{eq:2.39Lichc}
2\Box^{L_p}= \Delta^{L_p}
  - \sum_{j=1}^n R^{L_p}(w_j,\ov w_j)\,
+ \sum_{i,j=1}^n \Big(2R^{L_p}+R^{K_X^{-1}}\Big)(w_i,\ov w_j)
      \ov w^j\wedge\iota_{\ov w_i}.
\end{equation}

\begin{definition}\label{def:3.8R}
For a real $(1,1)$-form $u$, put $R_u=-2\pi\sqrt{-1}u$
and define $\dot R_u$ by
$R_u(U,\overline V)=\langle\dot R_u U,\overline V\rangle$
for $U,V\in T^{1,0}X$. In a local unitary frame $(w_j)_j$ of $T^{1,0}X$ 
with dual $(w^j)_j$, set
\begin{equation}\label{eq:3.16Paris}
R(u)=-\sum_{j,\ell}R_u(w_j,\overline w_\ell)
 \overline w^\ell\wedge\iota_{\overline w_j}.
\end{equation}
\end{definition}

For the tensor-powers of a given holomorphic line bundle, 
the heat kernel asymptotics for the Kodaira Laplacians was 
firstly proved by Bismut \cite{Bismut1987} using probability theory, 
a detailed proof using the analytic localization techniques inspired 
by Bismut--Lebeau \cite{MR1188532} was given in 
\cite[\S 1.6]{MaMarinescu2007}. 
It is the core of the heat kernel method to 
the holomorphic Morse inequalities, and also extends to 
the noncompact settings (cf. \cite[Chapter 3]{MaMarinescu2007} 
and \cite{Liu:2025aa}). The same method applies to the 
case of general sequence of holomorphic line bundles whose curvatures 
forms converges to a given form, see \cite{CLMM23, LMMW2026a}. 
Now we can extend this kind of result to our setting of 
convergent Hermitian line bundles which are not necessarily 
to be holomorphic. The key point is that the structure of 
the Laplacian operator $\Box^{L_p}$ is exactly the same as 
in \cite[\S 1.6]{MaMarinescu2007} and \cite{CLMM23, LMMW2026a}, 
so that the analytic localization techniques still apply, 
where the holomorphic structure of the line bundles is not needed. 
The following theorem extends \cite[Theorem 1.6.1]{MaMarinescu2007} 
and \cite[Theorem 0.1]{LMMW2026a} to our setup here.
\begin{theorem}\label{thm:3.9heat}
Let $(X,\omega)$ be a compact K\"{a}hler manifold of dimension 
$n$. Let $(L_p,h_p,\nabla^{L_p})_p$ be a sequence of smooth 
Hermitian line bundles with unitary connections such that 
$u_p:=c_1(L_p,\nabla^{L_p})$ satisfies the convergence 
\eqref{eq:3.7conv} with a sequence of positive integers 
$\{A_p\to+\infty\}$ and the limit $u\in \Omega^{1,1}(X,\R)$ 
a smooth closed form.  Then for $t>0$ and $k\in\mathbb N$, 
as $p\to+\infty$,
\begin{equation}\label{eq:heatkernelfunction}
\exp\left(-\frac{t}{A_p}\Box^{L_p}\right)(x,x)
=\frac{A_p^n}{(2\pi)^n}
 \frac{\det(\dot R_u)\exp(t R(u))}
      {\det(1-\exp(-t\dot R_u))}+o_{\mathscr{C}^k}(A_p^n),
\end{equation}
where the remainder is taken in the $\mathscr{C}^k$-norm on
$\oplus_j \mathrm{End}(\Lambda^{0,j}(T^{\ast}_\C X))$, uniformly for
$t$ in compact subsets of $\,]0,+\infty[\,$.
\end{theorem}
In \eqref{eq:heatkernelfunction},
an eigenvalue $\lambda=0$ of $\dot R_u$ contributes $t^{-1}$ to
$\det(\dot R_u)/\det(1-e^{-t\dot R_u})$.

Choose $0<r_0<\tfrac14\operatorname{inj}^X$ with $\operatorname{inj}^X$ 
the injective radius of $X$ and a finite
cover $\{B^X(x_i,4r_0)\}_{i=1}^{N_0}$ of $X$. We use the normal 
coordinates on $B^X(x_i,4r_0)$
\cite[\S1.2.1]{MaMarinescu2007}. We identify
$TX$, $L_p$, and $\Lambda^{0,\bullet}(T^\ast_\C X)$ with 
their fibers at $x_i$ by parallel transport with respect to 
$\nabla^{TX}$, $\nabla^{L_p}$, and
$\nabla^{\Lambda^{0,\bullet}(T^\ast_\C X)}$ along the curve 
$[0,1]\ni t\rightarrow tZ$. Write $\Gamma^{L_p}$, and
$\Gamma^{\Lambda^{0,\bullet}(T^\ast_\C X)}$ for the corresponding 
connection forms.
In these trivializations, $\nabla_V$ denotes ordinary differentiation 
in the direction $V$. Then 
\begin{equation}\label{eq:3.16parisa}
\nabla^{\Lambda^{0,\bullet}(T^\ast_\C X)\otimes L_p}_V
= \nabla_V + \Gamma^{L_p}(V)
+\Gamma^{\Lambda^{0,\bullet}(T^\ast_\C X)}(V).
\end{equation}

With a subordinate partition of unity 
$\{\varphi_i\}_i$ to $\{B^X(x_i,4r_0)\}_i$, the Sobolev norm
of \cite[(1.6.5), (A.3.1)]{MaMarinescu2007} is
	\begin{equation}
\|s\|^2_{\mathbf{H}^\ell(p)}:=\sum_{i=1}^{N_0}\sum_{k=0}^\ell
\sum_{i_1,\cdots,i_k=1}^{2n}\|\nabla_{e_{i_1}}\cdots 
\nabla_{e_{i_k}}(\varphi_i s )\|_{L^2}^2.
\label{eq:3.16paris}
	\end{equation}
Here $\{e_i\}_i$ is an orthonormal basis of $T_{x_i}X$.
Let $\bH^\ell_{{0,\bullet}}(X, L_p)$ be the completion of 
$\Omega^{0,\bullet}(X, L_p)$ in this norm.
For the radial vector field $\mR=\sum_jZ_je_j$,
Cartan's formula gives \cite[(1.2.32)]{MaMarinescu2007},
\begin{equation}\label{eq:3.18Paris}
\frac{\sqrt{-1}}{2\pi}L_\mR \Gamma^{L_p}
  =\iota_\mR c_1(L_p,\nabla^{L_p}).
\end{equation}
Thus, by \cite[(1.36)]{CLMM23}, 
\begin{equation}\label{eq-clmm-1.36}
    \Gamma^{L_p}_Z=\int_0^1 (L_\mR \Gamma^{L_p})_{tZ}dt
    =\int_0^1 (\iota_\mR R^{L_p})_{tZ}dt.
\end{equation}
As in the proof of Proposition \ref{prop:connections} and by 
\eqref{eq:3.7conv}, we have, in $\mathscr C^\infty$-topology
\begin{equation}
    \eta_p:=A_p u- c_1(L_p,\nabla^{L_p}) = O(A_p^{-1/b_2(X)}),
\label{eq3.8a}
\end{equation}
Set 
\begin{equation}
    \frac{\sqrt{-1}}{2\pi}\Gamma_Z:=\int_0^1 (\iota_\mR u)_{tZ}dt.
    \label{eq:3.21Paris}
\end{equation}
We have 
\begin{equation}\label{eq:radial-connection-error}
\Gamma^{L_p}_Z=A_p\Gamma_Z+2\pi\sqrt{-1} 
\int_0^1 (\iota_\mR \eta_p)_{tZ}dt 
\end{equation}
The estimate \eqref{eq3.8a}  and \eqref{eq:radial-connection-error} 
bound all connection coefficients by $O(A_p)$
in each fixed smooth norm. Hence, the elliptic argument of
\cite[Lemma 1.6.2]{MaMarinescu2007} and \cite[(1.41)]{CLMM23} gives 
the following
estimates with constants independent of $p$ 
(see also \cite[Lemma 2.2]{LMMW2026a}).
\begin{lemma}\label{lm:3.11paris}
For every $m\in\mathbb{N}$ there are constants $C_m>0$ such that,
for all $p\in\mathbb{N}$ with $A_p\geq1$,
\begin{equation}\label{eq_s_2m+2}
\|s\|_{\bH^{2m+2}(p)}\leq C_mA_p^{2m+2}
\sum_{\ell=0}^{m+1}A_p^{-2\ell}\|(\Box^{L_p})^\ell s\|_{L^2},
\qquad s\in\bH^{2m+2}_{0,\bullet}(X,L_p).
	\end{equation}
\end{lemma}

\begin{definition}
Let $\varrho\in\cC^\infty_0(\R,[0,1])$ be an even function such that 
$\varrho=1$ on
$[-r_0/2,r_0/2]$ and $\varrho=0$ outside $\,]-r_0,r_0[\,$,
{and for $u>0$, let $\widetilde{\bF}_u$ be the holomorphic function
on $\C$ such that}
\begin{equation}\label{eq-def-FGH}
\widetilde{\bF}_u(z^2)
=\frac{1}{\sqrt{2\pi}}\int_{-\infty}^{+\infty}{e^{i\sqrt{2}tz}}
e^{-\frac{t^2}{2}}\varrho(\sqrt{u}t)dt.
\end{equation}
\end{definition}

Let $\mathrm{dist}(x,y)$ be the Riemannian distance on $(X,g^{TX})$.
Combining the proof of  
\cite[Proposition 1.6.4 and Lemma 1.6.5]{MaMarinescu2007} and 
Lemma \ref{lm:3.11paris}, and using the finite propagation speed of 
the wave equation, we obtain:
\begin{proposition}\label{prop:3.13paris}
	For any $m\in\mathbb N$, $t_0>0$, and $r_0>0$, there exists $C>0$ 
  such that for any $x,x'\in X$, $A_p\geq 1$, and $t>t_0$,
	\begin{equation}
	\left| \exp(-\frac{t}{A_p}\Box^{L_p})(x,x')
  -\widetilde{\bF}_{\frac{t}{A_p}}
  \left(\frac{t}{A_p}\Box^{L_p}\right)(x,x') \right|_{\cC^m}
  \leq \frac{CA_p^{3m+8n+8}}{\exp({\frac{r_0^2 A_p}{16 t}})}.
    \label{eq:3.28ECNU}
	\end{equation}
Here, the $\cC^m$ norm is induced by $\nabla^{L_p}$, 
$\nabla^{\Lambda^{0,\bullet}(T^\ast_\C X)}$, $h_p$, and $g^{TX}$.
Moreover, for $x,x'\in X$, the integral kernel 
$\widetilde{\bF}_{\frac{t}{A_p}}\left(\frac{t}{A_p}
\Box^{L_p}\right)(x,x')$ only depends on the restriction of 
$\Box^{L_p}$ to $B^X(x,r_0)$ and is zero if $\mathrm{dist}(x,x')\geq r_0$.
\end{proposition}

\begin{proof}[Proof of Theorem \ref{thm:3.9heat}]
Now Proposition \ref{prop:3.13paris} already provides us the 
localization of heat kernel $\exp(-\frac{t}{A_p}\Box^{L_p})(x,x')$, 
next step we need to develop the local models of the Laplacians 
$\Box^{L_p}$. In \cite[\S 2]{CLMM23} and 
\cite[\S 2]{LMMW2026a},  for such a general sequence, 
if they are holomorphic, the uniform local holomorphic 
trivializations of $L_p$ have been constructed by solving locally 
$\ov{\partial}$-equations. The uniform local holomorphic 
trivializations of $L_p$ are necessary in the study of the 
Bergman kernel asymptotics as in \cite{CLMM23} and 
\cite[\S 3.1]{LMMW2026a}; however, for the heat kernel 
asymptotics only, a uniform local smooth trivialization of 
$L_p$ suffices to proceed as in \cite[\S 1.6.3, 1.6.4]{MaMarinescu2007}.

Now we work on a small ball $B^X(x_i,4r_0)$ where all the vector 
bundles are trivialized by the parallel transport explained 
after Theorem \ref{thm:3.9heat}. We only consider the Laplacians 
$\Box^{L_p}$ on the small ball $B^X(x_i,4 r_0)$ for each $p$, 
they act on $\Omega^{0,\bullet}(B^X(x_i,4r_0), L_{p,x_i})$. 
Now we fix for each $p$ a unit vector $e_p\in L_{p,x_i}$, 
so that we fix an isomorphism $L_{p,x_i}\simeq \C$. 
This way, the Laplacians all act on the same space 
$\Omega^{0,\bullet}(B^X(x_i,4r_0), \C)$. 

The local model is clear: consider $X_0:=T_{x_i}X\simeq \R^{2n}$ 
with standard coordinate $Z$, and the model Laplacian $\cL^0_{0}$ 
is constructed as in \cite[(1.6.28), the operator 
{$L^0_2$}]{MaMarinescu2007} and \cite[(2.38)]{LMMW2026a} 
using the $(1,1)$-form $u$, 
\begin{equation}\label{eq:limitmodel}
\begin{split}
	&\nabla_{0,\bullet}:=\nabla_\bullet+\frac{1}{2}R_{u,x_i}(Z,\bullet),\\
		&\cL^0_{0}:=-\frac{1}{2}\sum_{j=1}^{2n}(\nabla_{0,e_j})^2-R(u)_{x_i}
    -\frac{1}{2}\sum_{j=1}^n R_{u,x_i}(w_j,\ov{w}_j) .
\end{split}
\end{equation}

Then we just proceed exactly as in 
\cite[\S 1.6.3 - 1.6.5]{MaMarinescu2007}, using the coordinate rescalings 
on the Laplacians $\Box^{L_p}$ with the scale $1/\sqrt{A_p}$ 
centered $x_i$, to conclude the leading term of  the asymptotics 
of $\exp(-\frac{t}{A_p}\Box^{L_p})(x_i,x_i)$ is given by the 
heat kernel of $\cL^0_{0}$ at $Z=0$, that is $\exp(-t\cL^0_{0})(0,0)$, 
for any given $t>0$; see also 
\cite[\S 2.2.2, 2.2.3 and \S 2.3]{LMMW2026a}. 
Note that in \eqref{eq:radial-connection-error} 
the principal part
of $\Gamma^{L_p}_Z$ is the term $A_p\Gamma_Z$, defined by the
$(1,1)$-form $u$, whereas the contributions of $R^{L_p,(0,2)}$ and
$R^{L_p,(2,0)}$ are encoded in the $\eta_p$-term, which decays as
$O(A_p^{-1/b_2(X)})$ for large $p$. This and \eqref{eq:3.16parisa}
are the key points underlying
the first line of \eqref{eq:limitmodel}: after the coordinate rescaling,
only the principal part $A_p\Gamma_Z$ contributes to the limiting
connection, which is precisely the local model $\nabla_{0,\bullet}$.

Therefore 
Theorem \ref{thm:3.9heat} holds, extending the statements 
in \cite[Theorem 1.6.1]{MaMarinescu2007} and 
\cite[Theorem 0.1]{LMMW2026a}.
\end{proof}

For $t\geq0$ set
\begin{equation}\label{eq:2.50spectralcount}
 \mathcal{E}_{p,j}(t)=\mathbf1_{[0,t]}(\Box^{L_p}_j),\qquad
 N_{p,j}(t)=\dim_\C\mathrm{Range}\, \mathcal{E}_{p,j}(t),
\end{equation}
where $\mathcal{E}_{p,j}(t)$ is the orthogonal projection from 
$L^2_{0,j}(X,L_p)$ onto the span of eigensections with eigenvalue 
at most $t$, and $N_{p,j}(t)$ is the dimension of that space.

Let $a_j(x)$ be the eigenvalues of 
$\dot{R}_u(x)\in\mathrm{End}(T_x^{1,0}X)$, counted with multiplicity, 
and let $\ell=\ell(x)=\mathrm{rk}(\dot{R}_u(x))$. 
Relabel the eigenvalues, if necessary, so that
\begin{equation}
|a_1(x)|\geq\cdots\geq |a_\ell(x)|>0=a_{\ell+1}(x)=\cdots=a_n(x). 
\end{equation} 
For $I \subset \{1,\ldots,n \}$, set $
a_I(x)=\sum_{i\in I}a_i(x)$, $I^c=\{1,\ldots,n\}\setminus I$.
Let $H_+(t)$ be the Heaviside function such that $H_+(t)=0$
 for $t<0$; $H_+(t)=1$ for $t\geq 0$.
With the convention $t^0=1$, define
\begin{equation}
\nu_{u, x}(\lambda)=\frac{|a_1(x)\cdots a_\ell(x)|}{(2\pi)^n(n-\ell)!}
\sum_{\alpha=(\alpha_1,\ldots,\alpha_\ell)\in \mathbb{N}^\ell}
\left(t^{n-\ell}H_+(t)\right)|_{t=\lambda-\sum_{j=1}^\ell(\alpha_j
+\frac{1}{2})|a_j(x)|}.
\end{equation} 
Then we define
\begin{equation}
\begin{split}
&\nu_{u}^q(\lambda,x):=\sum_{|I|=q}\nu_{u, x}
\left(\lambda+\frac{1}{2}(a_{I^c}(x)-a_I(x))\right);\\
   & J^q(X,u,\lambda):=\int_X \nu_{u}^q(\lambda,x) dv_X(x).
\end{split}
\end{equation}

Combining Theorem \ref{thm:3.9heat} with the proof of 
\cite[Theorem 3.2.9]{MaMarinescu2007} gives the following theorem, 
which is an key ingredient in our proof of 
Theorem~\ref{thm:support-comparison}.
\begin{theorem}\label{thm:3.27Paris}
Under the same hypothesis in Theorem \ref{thm:3.9heat}, then for 
$0\leq j \leq n$, there exists a set $\cA^j\subset \R$ that is 
at most countable such that, for $\lambda\in \R_+\setminus \cA^j$, 
we have
	\begin{equation}
	\lim_{p\to+\infty} A_p^{-n}N_{p,j}\left(A_p\lambda\right)
  =J^j(X,u,\lambda),
	\end{equation}
    and
	\begin{equation}
	\lim_{\lambda\to 0^+}J^j(X,u,\lambda)=J^j(X,u,0)
  =\frac{1}{n!}\int_{X(u,j)}(-1)^j u^n=\frac{1}{n!}I_{j,X}(u).
	\label{eq:3.31spec}
	\end{equation}
\end{theorem}

Note that Theorem \ref{thm:3.27Paris} was already stated in 
\cite[Theorem~1.12]{DemaillyRiemann} followed by a very brief 
explanation. Our approach here is based on the heat kernel method 
developed in \cite[\S 1.6 and \S 3.2.2]{MaMarinescu2007} and 
\cite[\S 2 and \S 4.1]{LMMW2026a}.

\subsection{Comparison of spectral subspaces: proof of 
Theorem~\ref{thm:support-comparison}}\label{ss2.5LMMQ}

Now we are ready to give a proof of 
Theorem~\ref{thm:support-comparison} by combining all the analytic 
results developed in this subsection.

\begin{proof}[Proof of Theorem~\ref{thm:support-comparison}]
We write $X$ for $M$, as in Sections~\ref{ss2.3LMMQ}
and~\ref{ss2.4LMMQ}. By our assumption, $X$ has the support property
\eqref{eq:support} along the effective divisor $D$.

At first, we fix a sufficiently small $\delta>0$, and apply 
Lemma~\ref{lem:cutoff} to obtain a real smooth function 
$\psi_\delta\geq 0$ such that $\psi_\delta$ identically vanishes 
on a neighbourhood of $\Supp D$ and
\begin{equation}
v_\delta:=u+\ddc \psi_\delta\geq -C \omega.
\end{equation}

Now we choose an open
neighbourhood $V_\delta$ of $\Supp D$ with closure contained in 
the open set
where $\psi_\delta=0$. 

By Proposition~\ref{prop:connections} for the smooth form $u$ and 
the open neighbourhood $V_\delta$, we obtain a sequence of 
smooth Hermitian line bundles with unitary connections  
$(L_{\delta,p}, h_{\delta,p}, \nabla^{L_p,\delta})$ and 
a sequence of positive integers $\{A_p\to+\infty\}_p$ such that
$v_{\delta,p}:=c_1(L_{\delta,p},\nabla^{L_p,\delta})$ satisfy 
$\Supp(v_{\delta,p}^{(0,2)})\subset V_\delta$, and as $p\to+\infty$,
\begin{equation}\label{eq:curvature-approx-comparison}
 v_{\delta,p}=A_p u+O(A_p^{-1/b_2(X)})
 \quad\hbox{in }\mathscr{C}^\infty\text{-topology}.
\end{equation}

For the line bundle $(L_{\delta,p}, h_{\delta,p}, \nabla^{L_p,\delta})$
\begin{equation}
  \db^{L_p,\delta}=( \nabla^{L_p,\delta})^{0,1},\quad \mathcal 
  R_{\delta,p}=  \db^{L_p,\delta}_1  \db^{L_p,\delta}_0
  =(R^{L_{\delta,p}})^{(0,2)}\wedge,
\end{equation}
and let $\Box^{L_{\delta,p}}_j$ denote the Kodaira-like Laplacian 
defined in \eqref{eq:laplacian} for 
$(L_{\delta,p}, h_{\delta,p}, \nabla^{L_p,\delta})$
which acting on $(0,j)$-forms.

There exists $C_\delta>0$ such that for all $p$ and all 
$s\in \mathscr{C}^\infty(X,L_{\delta,p})$,
\begin{equation}
\|\mathcal R_{\delta,p }s\|_{h_{\delta,p},\omega} 
\leq C_\delta \|s\|_{h_{\delta,p}}
\label{eq:3.33Rpbound}
\end{equation}

For $\eps>0$, using the spectral projection in 
\eqref{eq:2.50spectralcount}, set
\begin{equation}
 K_{\delta,p}(\eps)=\ker\bigl( \mathcal{E}_{p,1}(A_p\eps)
 \db^{L_{\delta,p}}_0:\im\mathcal{E}_{p,0}(\tfrac 12 A_p\eps)
 \to\im \mathcal{E}_{p,1}(A_p\eps)\bigr).
\end{equation}
Then the rank identity implies
\begin{equation}\label{eq:dimension-kernel}
 \dim  K_{\delta,p}(\eps)\geq N_{p,0}(\tfrac 12 A_p\eps)
 -N_{p,1}(A_p\eps).
\end{equation}

For $s\in  K_{\delta,p}(\eps)$, the vector $\db^{L_{\delta,p}}_0s$ 
lies in the spectral subspace
of $\Box^{L_{\delta,p}}_1$ above $A_p\eps$. Using the quadratic 
form of $\Box^{L_{\delta,p}}_1$,
and then the degree-zero spectral bound, gives
\begin{equation}
\begin{split}
 A_p\eps \norm{\db^{L_{\delta,p}}_0 s}_{L^2(h_{\delta,p})}^2
 &\leq\langle \Box^{L_{\delta,p}}_1 \db^{L_{\delta,p}}_0 s,
 \db^{L_{\delta,p}}_0 s\rangle_{L^2(h_{\delta,p})}\\
 &=\norm{\Box^{L_{\delta,p}}_0 s}_{L^2(h_{\delta,p})}^2
 +\norm{\mathcal R_{\delta,p} s}_{L^2(h_{\delta,p})}^2\\
 &\leq \frac{A_p\eps}{2}
 \norm{\db^{L_{\delta,p}}_0 s}_{L^2(h_{\delta,p})}^2
 +\norm{\mathcal R_{\delta,p} s}_{L^2(h_{\delta,p})}^2.
 \label{eq:two-windows}
\end{split}
\end{equation}

Now, we change the Hermitian metric on $L_{\delta,p}$ to a new one 
$h'_{\delta,p}=e^{-A_p\psi_\delta}h_{\delta,p}$. Proceed as in 
the beginning part of Section \ref{sec:comparison}, 
let $\nabla^{L_{p},\delta,'}$ be the unitary connection of 
$(L_{\delta,p}, h^\prime_{\delta,p})$ whose $(0,1)$-component is the same 
as $\nabla^{L_p,\delta}$. Then we have
\begin{equation}
c_1(L_{\delta,p}, \nabla^{L_{p},\delta,'})=v_{\delta,p}
+A_p \ddc \psi_\delta,
\end{equation}
hence $\frac{1}{A_p}c_1(L_{\delta,p}, \nabla^{L_{p},\delta,'})
\to v_\delta=u+\ddc\psi_\delta$.
Let $\Box^{L_{\delta,p},\prime}$, $N'_{p,j}(\cdot)$ denote 
the Laplacians and spectral counting function with respect 
to the new metric $h'_{\delta,p}$. In particular, we have
\begin{equation}
(\db^{L_{\delta,p}}_0)^{\prime,\ast}
=e^{A_p\psi_\delta}(\db^{L_{\delta,p},\ast}_0)e^{-A_p\psi_\delta}
   =\db^{L_{\delta,p},\ast}_0+A_p(\db \psi_\delta\wedge)^\ast.
\end{equation}

Because $\psi_\delta\geq 0$, then  $h'_{\delta,p} \leq h_{\delta,p}$. 
Moreover,
$\psi_\delta=0$ on $\Supp \mathcal R_{\delta, p}$, the norms of 
$\mathcal R_{\delta,p} s$ for $h_{\delta,p}$ and $h'_{\delta,p}$
are identical. Therefore by \eqref{eq:3.33Rpbound} and  
\eqref{eq:two-windows}, we get for $s\in  K_{\delta,p}(\eps)$,
\begin{equation}\label{eq:new-rayleigh}
\begin{split}
 \norm{\db^{L_{\delta,p}}_0 s}_{L^2(h'_{\delta,p} )}^2
 & \leq  \norm{\db^{L_{\delta,p}}_0 s}_{L^2(h_{\delta,p} )}^2\\
 &\leq\frac{2}{A_p\eps}
 \norm{\mathcal R_{\delta,p} s}_{L^2(h_{\delta,p} )}^2
 =\frac{2}{A_p\eps}\norm{\mathcal R_{\delta,p} s}_{L^2(h'_{\delta,p} )}^2
 \leq\frac{2C_\delta^2}{A_p\eps}\norm{s}_{L^2(h'_{\delta,p} )}^2.
 \end{split}
\end{equation}

By the variational principle of 
$\Box^{L_{\delta,p},\prime}_0
=(\db^{L_{\delta,p}})^{\prime,\ast}_0 \db^{L_{\delta,p}}_0 $
\cite[Lemma~C.3.1]{MaMarinescu2007}, we obtain for fixed
$\delta,\eps>0$ and all sufficiently large $p$ such that  
$2C_\delta^2/(A_p\eps)\leq A_p\eps$
\begin{equation}\label{eq:count-comparison}
 N_{p,0}(A_p\eps/2)-N_{p,1}(A_p\eps)
 \leq\dim K_{\delta,p}(\eps)\leq N'_{p,0}(A_p\eps).
\end{equation}

Now, we choose $\eps$ such that both $\eps$ and $\eps/2$ are 
outside the union of their
countable exceptional sets described by Theorem \ref{thm:3.27Paris}. 
Dividing by $A_p^n$ and taking the limit as $p\to +\infty$ 
in \eqref{eq:count-comparison}, Theorem \ref{thm:3.27Paris} implies
\begin{equation}
 J^0(X,u,\eps/2)-J^1(X,u,\eps)\leq J^0(X,v_\delta,\eps).
\end{equation}
Then let $\eps\to 0^+$, Formula
\eqref{eq:3.31spec} gives
$F_X(u)=I_{0,X}(u)- I_{1,X}(u) \leq I_{0,X}(v_\delta)$. 
Finally let $\delta\to 0^+$ and
use \eqref{eq:cutoff-integrals} to conclude \eqref{eq:support-comparison}.

If $D$ is empty, $H^{0,2}_{\ov{\partial}}(X,\C)=0$ and the construction 
has $\mathcal R_{\delta,p}=0$.
Use the fixed positive potential of Lemma~\ref{lem:cutoff}, the same
argument applies. 
\end{proof}

\section{Projective bundle and support property}
\label{sec:projective-support}

Section~\ref{sec:comparison} applies when all classes in
$H^2(M,\OO_M)$ vanish off a divisor. Any given compact K\"{a}hler 
manifold $B$ need not
have this property, and in this section, we construct an auxiliary 
projective bundle $Y$ over any given $B$ that
does have this property, under certain geometric hypotheses that 
are the same in Theorem \ref{thm:geometric}.

The main result of this section is the following proposition. 
Note that for a holomorphic vector bundle $E\to B$,  
let $\PP_B(E)\to B$ denote the holomorphic bundle of complex 
$1$-dimensional subspaces in the fibres of $E$, and the fibrewise 
tautological line bundle on each fiber of $\PP_B(E)\to B$ defines 
naturally a holomorphic line bundle
$\mathcal{O}_{\PP_B(E)}(-1)\to \PP_B(E)$.

\begin{proposition}\label{prop:almost-top-support}
Let $B$ be a connected compact K\"ahler manifold of dimension
$d\geq2$. Suppose that either $c_1(K_B)=\{G\}_{\BC}$ in 
real Bott--Chern cohomology for an
effective $\mathbb R$-divisor $G$, or
$H^0(B,\Omega_B^{d-1})\ne0$.
Then there exists a holomorphic vector bundle $\mathcal{F} \to B$ 
and an effective divisor $D_Y$ on its projective bundle 
$Y:=\mathbb{P}_B(\mathcal{F})$ such that $Y$ has the support 
property \eqref{eq:support} along $D_Y$. Moreover, 
$Y$ is compact K\"ahler, 
and if $r: Y=\mathbb{P}_B(\mathcal{F})\to B$ denote 
the induced projective bundle map, its pullback induces an
isomorphism
\begin{equation}\label{eq:4.1prop-iso}
 r^\ast:H^2(B,\OO_B)\overset{\sim}{\longrightarrow}H^2(Y,\OO_Y).
\end{equation}
\end{proposition}

\begin{remark}\label{rk:4.1dim}
We will see from our constructive proof below that we may choose 
the complex manifold $Y$ such that, under the assumption 
$c_1(K_B)=\{G\}_\BC$, we have $\dim Y=2d\geq 4$; under the assumption 
$H^0(B,\Omega_B^{d-1})\ne0$, we have $\dim Y=3d-1\geq 5$.
\end{remark}

We need the following lemma before giving a proof of 
Proposition \ref{prop:almost-top-support}. Note that for 
any K\"ahler metric $\omega$ on $B$, using \eqref{eq:2.1sheaf}, 
it determines a cohomological class
\begin{equation}
 \gamma=[\omega]\in H^1(B,\Omega_B^1).
\end{equation}

\begin{lemma}\label{lem:4.2tau}
Under the same assumptions as in 
Proposition \ref{prop:almost-top-support}, there exist holomorphic 
vector bundles
$\mathcal V,\mathcal W$ on $B$, a nonzero section
$\tau\in H^0(B,\mathcal V)$, and a holomorphic bundle map
\begin{equation}
 \mu:T^\ast_h B\otimes\mathcal W\longrightarrow\mathcal V
\end{equation}
such that, for every $\eta\in H^2(B,\OO_B)$, there is a class
$\beta_\eta \in H^1(B,\mathcal W)$ satisfying
\begin{equation}\label{eq:canonical-support-factorization}
 \tau \eta=\mu(\gamma\cdot \beta_\eta)
\,\in\, H^2(B,\mathcal V).
\end{equation}
\end{lemma}
\begin{proof}
We fix a K\"{a}hler metric $\omega$ on $B$, and take 
$\gamma=[\omega]\in H^1(B,\Omega_B^1)$.
Let us start with a proof of the above claim under the assumption 
that $c_1(K_B)=\{G\}_\BC$ for an
effective $\mathbb R$-divisor $G$. We write
\begin{equation}
 G=\sum_i g_iD_i,\qquad g_i\geq0,
\end{equation}
and set
\begin{equation}
 A=\sum_i a_iD_i,\qquad a_i=\lceil g_i\rceil,
 \qquad L_A=\OO_B(A)\otimes K_B^{-1}.
\end{equation}
Let $s_A\in H^0(B,\mathcal{O}_B(A))$ be the canonical section of 
$\mathcal{O}_B(A)$. Then $c_1(L_A)=\{A-G\}_\BC$. 
As explained in Section \ref{ss:2.3singular}, we take 
a singular Hermitian metric $h^{L_A}$ on $L_A$ such that
\begin{equation}
c_1(L_A,h^{L_A})=[A-G]\geq0.
\end{equation}
By Lemma \ref{lem:section}, 
\begin{equation}
 s_A\in
 H^0(B,K_B\otimes L_A\otimes\mathcal I(h^{L_A})).
\end{equation}

Thus multiplication by $s_A$ defines a sheaf morphism
\begin{equation}
 \OO_B\longrightarrow K_B\otimes L_A\otimes\mathcal I(h^{L_A}),
\end{equation}
and hence, for every $\eta\in H^2(B,\OO_B)$, a class
\begin{equation}
 s_A\cdot \eta \in H^2(B,K_B\otimes L_A\otimes\mathcal I(h^{L_A})).
\end{equation}
Then we apply the hard Lefschetz theorem with multiplier ideals
\cite[Theorem~0.1, p.~690]{DPSHardLefschetz} in cohomological
degree two (note that the dimension of $B$ is assumed to be $d\geq 2$), 
there exists $b_\eta\in
 H^0(B,\Omega_B^{d-2}\otimes L_A\otimes\mathcal I(h^{L_A}))$ such that
\begin{equation}
 s_A\cdot\eta=\gamma^2\wedge b_\eta.
\end{equation}
Note that by the definition of 
$H^0(B,\Omega_B^{d-2}\otimes L_A\otimes\mathcal I(h^{L_A}))$, we have
\begin{equation}
\beta_\eta:=\gamma\wedge b_\eta\in H^1(B,\Omega_B^{d-1}\otimes L_A).
\end{equation}

In this case, we may take the holomorphic bundles 
\begin{equation}
 \mathcal V=K_B\otimes L_A=\OO_B(A),\qquad
 \mathcal W=\Lambda ^{d-1} (T^\ast_h B) \otimes L_A.
\end{equation}
Then, with the choices of the nonzero section 
$\tau=s_A\in H^0(B,\OO_B(A))$, the holomorphic bundle map $\mu$ 
given by exterior multiplication and $\beta_\eta=\gamma\wedge b_\eta$, 
we verify the lemma under the assumption $c_1(K_B)=\{G\}_\BC$. 
Note that the whole argument also applies if $G=0$.

Now we consider the second case . Let $\tau\in H^0(B,\mathcal V)$ 
be any nonzero section, which always exists by the assumption 
$H^0(B,\Omega_B^{d-1})\ne0$. We take
\begin{equation}
 \mathcal V=\Lambda ^{d-1} (T^\ast_h B) ,\qquad
 \mathcal W=\Lambda ^{d-2} (T^\ast_h B) ,
\end{equation}
with $\mu$ given by exterior multiplication. Then the ordinary hard 
Lefschetz (see \cite[Chapter 0, \S 7]{MR1288523}) gives an isomorphism
\begin{equation}
 \gamma\wedge:H^{d-1}(B,\C)
 \overset{\sim}{\longrightarrow}H^{d+1}(B,\C).
\end{equation}
Since $\gamma$ has complex bidegree $(1,1)$, the above isomorphism induces 
an isomorphism
\begin{equation}
 \gamma\wedge:H^1(B,\Omega_B^{d-2})
 \overset{\sim}{\longrightarrow}H^2(B,\Omega_B^{d-1}),
\end{equation}
that is $\gamma\wedge:H^1(B, \mathcal W)
 \overset{\sim}{\longrightarrow}H^2(B, \mathcal V)$. 
 Thus for any $\eta\in H^2(B,\OO_B)$,  there exists a unique
$\beta_\eta \in H^1(B,\mathcal W)$ such that 
\eqref{eq:canonical-support-factorization} holds. 
The proof of this lemma is now completed.
\end{proof}

\begin{proof}[Proof of Proposition \ref{prop:almost-top-support}]

We divide the proof into 4 steps.

\smallskip
\noindent\textbf{Step 1: an auxiliary vector bundle $E\to B$.} 
We fix a K\"{a}hler metric $\omega$ on $B$. Set the smooth vector bundle
\begin{equation}
 E:=T^\ast_h B\oplus\underline{\C}\to B
\end{equation}
and define its Dolbeault operator 
$\overline{\partial}^E:\mathscr{C}^\infty(B, E)\to \Omega^{0,1}(B, E)$ 
by the following formula
\begin{equation}\label{eq:canonical-support-dolbeault}
 \overline{\partial}^E(u,f)
 =\bigl( \overline{\partial} u+f\omega, \overline{\partial} f\bigr).
\end{equation}
Then we extend this operator by the Leibniz rule to 
$\overline{\partial}^E: \Omega^{0,\bullet}(B, E) 
\to \Omega^{0,\bullet+1}(B, E)$ (see \eqref{eq:2.26Leibniz}). 
The K\"{a}hlerness gives  
$\overline{\partial}\omega=0$, hence $(\overline{\partial}^E)^2=0$. 
Therefore, by Koszul--Malgrange theorem 
(see \cite[Theorem 2.1.53]{MR1079726}), 
$\overline{\partial}^E$ defines a holomorphic structure on $E$ 
so that it becomes a holomorphic vector bundle on $B$.

The projection $q(u,f)=f$ is a holomorphic morphism from 
$E=T^\ast_h B\oplus\underline{\C}$ to $\underline{\C}$ on $B$, 
so we obtain a short exact sequence of sheaves on $B$ as follows
\begin{equation}\label{eq:extension}
 0\longrightarrow\Omega_B^1\longrightarrow E
 \overset{q}{\longrightarrow}\OO_B\longrightarrow0.
\end{equation}
The induced connecting homomorphism $H^0(B,\OO_B)\to H^1(B,\Omega_B^1)$ 
sends $1$ to $\gamma=[\omega]$, since 
$\overline{\partial}^E(0,1)=(\omega,0)$.

\smallskip
\noindent\textbf{Step 2: definition of the projective bundle $Y$ 
and a divisor $D_Y$.}
Now let the holomorphic vector bundles $\mathcal V,\mathcal W$, 
a nonzero section
$\tau\in H^0(B,\mathcal V)$, and a holomorphic bundle map 
$\mu:T^\ast_h B\otimes\mathcal W\longrightarrow\mathcal V$ 
are given as in Lemma \ref{lem:4.2tau}.

The holomorphic section $\tau$ defines a holomorphic map, 
by taking the evaluation, of the bundles 
$\mathrm{ev}_\tau: \mathcal{V}^\ast \to\underline{\C}$, set
\begin{equation}\label{eq:kernel-bundle}
 \mathcal F_\tau=
 \ker\left(
 E\oplus\mathcal V^\ast
 \xrightarrow{\ q-\operatorname{ev}_\tau\ }\underline{\C}
 \right).
\end{equation}
Since $q$ is everywhere surjective, this kernel space $\mathcal F_\tau$ 
has a constant rank over $B$ and hence it becomes a holomorphic
vector bundle. The rank of $\mathcal F_\tau$ is
\begin{equation}
 \operatorname{rk}\mathcal F_\tau
 =d+\operatorname{rk}\mathcal V.
\end{equation}

Let  $Y: =\PP_B(\mathcal F_\tau)$ be the projective bundle of 
$\mathcal F_\tau\to B$, we write
\begin{equation}\label{eq:3.22rproj}
 r:Y \longrightarrow B,
\end{equation}
the natural projection. Its tautological line bundle has natural 
inclusions
\begin{equation}
 S:=\OO_{\PP_B(\mathcal F_\tau)}(-1)\hookrightarrow r^\ast\mathcal 
 F_\tau
 \hookrightarrow r^\ast E\oplus r^\ast\mathcal V^\ast.
\end{equation}
For each pair $(v_1,v_2)\in\mathcal F_\tau$, we have
$q(v_1)=v_2(\tau)$. Hence these two induced maps
$S\to\OO_Y$ agree and define a holomorphic section
\begin{equation}
 s\in H^0(Y,\OO_{\PP_B(\mathcal F_\tau)}(1)).
\end{equation}

At first, we claim that the section $s$ is not identically zero. 
Indeed, choose
$b\in B$ with $\tau(b)\ne0$ (since the section $\tau$ is 
not identically zero), and by \eqref{eq:extension}, we can choose
$v_1\in E_b$, $v_2\in\mathcal V_b^\ast$ such that
\begin{equation}
 q(v_1)=1,\qquad v_2(\tau(b))=1.
\end{equation}
Then $(v_1,v_2)\in(\mathcal F_\tau)_b$, and $s$ is nonzero
on the line spanned by this pair. Since $Y$ is connected, 
the zero divisor
\begin{equation}
 D_Y=(s=0)
\end{equation}
is a proper effective divisor. 

Now we put
\begin{equation}
 U=Y\setminus\Supp D_Y,\qquad p=r|_U.
\end{equation}
Note that for a point $b\in B$, if $\tau(b)=0$, then $s$ vanishes 
on the entire fibre over $b$,
so that fibre does not meet $U$. 

On $U$, the map $s:S|_U\to\OO_U$ is an isomorphism of holomorphic 
line bundles. The image of $1$ under its holomorphic inverse, 
followed by the tautological inclusion, gives a global holomorphic 
pair $(v,\lambda) \in H^0(U, S|_U)$ satisfying
\begin{equation}\label{eq:simultaneous-normalization}
 q(v)=1,\qquad \lambda(p^\ast\tau)=1.
\end{equation}

\smallskip
\noindent\textbf{Step 3: verification of a partial 
support property on $Y$.}
Let $\eta\in H^2(B,\OO_B)$ and choose a Dolbeault representative 
$u\in\Omega^{0,2}(B,\C)$
\begin{equation}
 \eta=[u]\in H^{0,2}_{\overline{\partial}}(B,\C)\simeq H^2(B,\OO_B),
  \quad \overline{\partial} u =0.
\end{equation}
Choose a $\ov\partial$-closed representative
\begin{equation}
\xi\in \Omega^{0,1}(B,\mathcal W)
\end{equation}
of the class $\beta_\eta$ in
\eqref{eq:canonical-support-factorization}.
The cohomological identity \eqref{eq:canonical-support-factorization} 
means that there exists $\psi\in \Omega^{0,1}(B,\mathcal V)$
such that
\begin{equation}\label{eq:canonical-support-representatives}
 \tau u=\omega \wedge \xi+\overline{\partial}\psi.
\end{equation}

Since $q(v)=1$, {we can write the holomorphic section $v$ from
\eqref{eq:simultaneous-normalization} as
$v=(v',1)\in p^\ast E=p^\ast (T^\ast_h B)\oplus \underline{\C}$
with $v'\in \Omega^{1,0}(U,\C)$.} 
By \eqref{eq:canonical-support-dolbeault}, we get an identity 
of differential forms on $U$,
\begin{equation}
{\ov\partial v'=-p^\ast\omega}
\end{equation}
Then
\begin{equation}
{\ov\partial\bigl(v'\wedge p^\ast\xi\bigr)
=-p^\ast\omega\wedge p^\ast\xi.}
\end{equation}
Consequently, pulling back \eqref{eq:canonical-support-representatives} 
gives an identity for differential forms on $U$,
\begin{equation}\label{eq:4.9pulltau}
 {p^\ast(\tau u)
 =\ov\partial\bigl(p^\ast\psi-v'\wedge p^\ast\xi\bigr).}
\end{equation}

Now we take the holomorphic section $\lambda$ of 
$p^\ast \mathcal{V}^\ast\to U$ in \eqref{eq:simultaneous-normalization}, 
then it defines a holomorphic vector bundle map 
$\lambda_{U}:p^\ast\mathcal V\to\OO_U$ on $U$.
Applying $\lambda_{U}$ to \eqref{eq:4.9pulltau} and using the condition 
$\lambda(p^\ast \tau)=1$ in \eqref{eq:simultaneous-normalization}, 
we obtain on the open subset $U$
\begin{equation}\label{eq:canonical-support-explicit-primitive}
 {p^\ast u
 =\ov\partial \left[
   \lambda_{U}\bigl(p^\ast\psi-v'\wedge p^\ast\xi\bigr)
 \right].}
\end{equation}
Hence $[p^\ast u]=0$ in $H^2(U,\OO_U)$. This is just a verification 
of the support property on $Y$ for the cohomological classes that 
obtained by the pullbacks from $H^2(B,\OO_B)$. 
To give the full support property on $Y$, we need the final step 
to prove the isomorphism \eqref{eq:4.1prop-iso}. 
The dimension formulas presented in Remark \ref{rk:4.1dim} 
follow from our definition of $Y$ and the construction of 
$\mathcal{V}$ from Lemma \ref{lem:4.2tau}.

\smallskip
\noindent\textbf{Step 4: isomorphism given by the pullback map.}
The fibres of $r: Y\to B$ in \eqref{eq:3.22rproj} 
are complex projective spaces of complex 
dimension $d+\mathrm{rk}\, \mathcal{V}-1\geq d\geq 2$, and for $m\geq 1$
\begin{equation}
 H^0(\mathbb{CP}^m,\OO_{\mathbb{CP}^m})=\C,\qquad
 H^j(\mathbb{CP}^m,\OO_{\mathbb{CP}^m})=0 \quad(j>0).
\end{equation}
Consequently, the direct images of $\mathcal{O}_Y$ by $r$ are
\begin{equation}
 r_\ast\OO_Y=\OO_B,\qquad R^jr_\ast\OO_Y=0 \quad (j>0).
\end{equation}
The Leray spectral sequence (see \cite[Chapter 4]{MR2449178} 
and \cite[Theorem 2.3.24]{MaMarinescu2007}) gives the isomorphism
\begin{equation}\label{eq:Lerayss}
 r^\ast:H^2(B,\OO_B)\overset{\sim}{\longrightarrow}H^2(Y,\OO_Y).
\end{equation}
Note that $R^jr_\ast\OO_Y=0$ for $j=1,2$ already guarantees 
\eqref{eq:Lerayss}.
Thus every class in $H^2(Y,\OO_Y)$ is a pullback from a class in 
$H^2(B,\OO_B)$ that is already shown
to be a zero class on $U$. This proves the support property 
\eqref{eq:support} for $Y$.

At last, it is clear that $Y$ is compact, we need to show that $Y$ 
is K\"ahler.
A smooth Hermitian metric on $\mathcal F_\tau$ induces a metric
on $\OO_{\PP_B(\mathcal F_\tau)}(1)$ whose curvature form $\theta$ 
restricts to a positive
Fubini--Study form on every fibre. Then for all sufficiently 
large constants $C$,
\begin{equation}
 \theta+C\,r^\ast \omega
\end{equation}
is a K\"ahler metric on $Y$. 
The proof of Proposition \ref{prop:almost-top-support} is complete.
\end{proof}

Now we explain how the comparison of Morse integrals such as 
\eqref{eq:universal-pair}  on the projective bundle 
$Y=\PP_{B}(\mathcal{F}_\tau)$ deduces the same type of comparison 
of Morse integrals on the base manifold $B$. Recall that 
the Morse integrals $I_{j,Y}(\cdot)$, $I_{j,B}(\cdot)$ are 
defined in \eqref{eq:morse-integrals}.

\begin{lemma}\label{lem:bundle-limit}
Let $\mathcal{F}$ be a holomorphic vector bundle of rank $\ell+1 \geq 2$ 
on a compact complex
manifold $B$ of complex dimension $d$, and let 
$r: Y=\PP_B(\mathcal{F})\to B$ denote the associated projective bundle. 
Then there exist a smooth closed real $(1,1)$-form $\theta$ 
on $Y$ which is positive on the fibres (that is, restricting 
to a K\"{a}hler metric on the fibres) and satisfies 
$r_\ast \theta^\ell=1$. Moreover, for
every smooth real $(1,1)$-form $u$ on $B$ and every $0\leq j\leq d$,
\begin{equation}\label{eq:bundle-limit}
 \lim_{t\to 0^+}
 \frac{I_{j,Y}(r^\ast u+t\theta)}{\binom{d+\ell}{\ell}t^\ell}=I_{j,B}(u).
\end{equation}
As a consequence, if the two-representative comparison 
\eqref{eq:universal-pair} holds for all real $(1,1)$-Bott--Chern 
classes on $Y$, then it holds for all such classes on $B$.
\end{lemma}
\begin{proof}

At first we fix a smooth Hermitian metric $h^{\mathcal{F}}$ on 
the vector bundle $\mathcal{F}\to B$. Then on $Y=\PP_B(\mathcal{F})$, 
we consider the induced Hermitian metric $h_{\mathrm{FS}}$ on 
the holomorphic line bundle $\mathcal{O}_{\PP_B(\mathcal{F})}(1)\to Y$. 
Take $\theta_{\mathrm{FS}}:=c_1(\mathcal{O}_{\PP_B(\mathcal{F})}(1),
h_{\mathrm{FS}})\in\Omega^{1,1}(Y,\R)$. 
Then the restriction of $\theta_{\mathrm{FS}}$ on each fiber 
of $Y_b:=r^{-1}(b)$, $b\in B$, is the Fubini-Study metric, and we have
\begin{equation}
r_\ast \theta_{\mathrm{FS}}^{\ell}=1.
\label{eq:4.13volume}
\end{equation}

Set $T_V^{1,0}Y:=\ker (\dd r: T^{1,0}Y\to T^{1,0}B)$ the 
holomorphic relative tangent bundle on $Y$, and define for each $y\in Y$,
\begin{equation}
T^{1,0}_{H,y} Y:=\{v\in T^{1,0}_yY\,:\,  
\theta_{\mathrm{FS}}(v, \ov{w})=0 \, 
\mathrm{\,for\, all\,} w\in T_V^{1,0}Y\}.
\end{equation}
Since $\theta_{\mathrm{FS}}$ is a real $(1,1)$-form and positive 
along the fibres of $r$, we conclude that $T^{1,0}_{H} Y$ is 
a smooth vector bundle on $Y$ which is smoothly isomorphic to 
the vector bundle $r^\ast T^{1,0}B$ on $Y$ and satisfies 
\begin{equation}\label{eq:4.13splitting}
T^{1,0}Y=T^{1,0}_{V} Y\oplus T^{1,0}_{H} Y.
\end{equation}
We will call $T^{1,0}_{H} Y$ the horizontal vector bundle induced by 
$\theta_{\mathrm{FS}}$.

With respect to the splitting \eqref{eq:4.13splitting}, 
we can write as in \cite[(2)]{MR1096593}
\begin{equation}
\theta_{\mathrm{FS}}=\theta_{\mathrm{FS},V}+\theta_{\mathrm{FS},H},
\end{equation}
where $\theta_{\mathrm{FS},V}$, $\theta_{\mathrm{FS},H}$ 
are pure vertical, horizontal components of $\theta_{\mathrm{FS}}$ 
respectively. Note that there is no mixed component of 
$\theta_{\mathrm{FS}}$.

With respect to the above splittings, for $t>0$, we can write 
\begin{equation}
r^\ast u+t\theta_{\mathrm{FS}}=r^\ast u+t\theta_{\mathrm{FS},H} 
+ t\theta_{\mathrm{FS},V}.
\end{equation}
The horizontal and vertical dimensions now give
\begin{equation}
 (r^\ast u+t\theta_{\mathrm{FS}})^{d+\ell}
 =\binom{d+\ell}{\ell}t^\ell
   (r^\ast u+t\theta_{\mathrm{FS},H})^d
   \wedge \theta_{\mathrm{FS},V}^\ell.
\label{eq:4.16binom}
\end{equation}

Since $t\theta_{\mathrm{FS},V}$ is positive along the vertical 
directions, the negative index of
$r^\ast u+t\theta_{\mathrm{FS}}$ is therefore the negative index 
of its horizontal component $r^\ast u+t\theta_{\mathrm{FS},H}$. 
Then we have for $t>0$,
\begin{equation}
\frac{I_{j,Y}(r^\ast u+t \theta_{\mathrm{FS}})}{t^\ell
}= I_{j,Y}(r^\ast u+t\theta_{\mathrm{FS},H}+\theta_{\mathrm{FS},V}).
\end{equation}
Using continuity of \eqref{eq:truncated-determinant} 
in Lemma \ref{lem:truncated-determinant} and \eqref{eq:4.13volume}, 
\eqref{eq:4.16binom}, we obtain the limit
\begin{equation}
\lim_{t\to 0^+} I_{j,Y}(r^\ast u+t\theta_{\mathrm{FS},H}
+\theta_{\mathrm{FS},V})=I_{j,Y}(r^\ast u+\theta_{\mathrm{FS},V})
=\binom{d+\ell}{\ell}I_{j,B}(u).
\end{equation}
Then \eqref{eq:bundle-limit} follows with $\theta=\theta_{\mathrm{FS}}$.

If $u,v$ represent the same class on $B$, then
$r^\ast u+t\theta_{\mathrm{FS}}$ and $r^\ast v+t\theta_{\mathrm{FS}}$ 
represent the same class on $Y$.
Then the two-representative comparison \eqref{eq:universal-pair} 
on $Y$ induces the corresponding assertion on $B$ 
via \eqref{eq:bundle-limit}.
\end{proof}

To conclude this section, we give another lemma regarding the transfer 
of the Morse integrals through the generically finite maps. 
A holomorphic map $f: Z \to Y$ between two compact complex manifolds 
is called a generically finite map of generic degree 
$k=\deg (f)\geq 1$ if it is a finite
covering away from proper analytic sets of degree $k$. 
If $f$ is a modification, then it is a generically finite map 
of generic degree one.

\begin{lemma}\label{lem:finite-descent}
Let $f:Z\to Y$ be a proper surjective generically finite holomorphic
map between compact complex manifolds, of generic degree $\deg (f)$.
For every smooth real $(1,1)$-form $u$ on $Y$ and every 
$0\leq j\leq\dim Y$,
\begin{equation}\label{eq:degree-integrals}
 I_{j,Z}(f^\ast u)=\deg\,(f)\,I_{j,Y}(u).
\end{equation}
As a consequence, if the two-representative comparison 
\eqref{eq:universal-pair} holds for all real
$(1,1)$-Bott--Chern classes on $Z$, then it holds for all such 
classes on $Y$.
\end{lemma}
\begin{proof}
Set $n=\dim Z=\dim Y$. Let $A\subset Y$ be the subset consisting of 
the critical 
values of $f$ and the proper analytic subset over which $f$ is not finite. 
Then $A$ is a proper analytic subset of $Y$ and $f^{-1}(A)$ is a
proper analytic subset of $Z$, so both have Lebesgue measure zero.
Then the map 
\begin{equation}\label{eq:fopen}
f: Z\setminus f^{-1}(A)\to Y\setminus A
\end{equation}
is a finite unramified covering of topological degree $\deg\,(f)$, 
that is, every fibre over $Y\setminus A$ consists of exactly  
$\deg\,(f)$ points, and $f$ is a local biholomorphism there.

Given a  smooth real $(1,1)$-form $u$ on $Y$, then for any 
$y\in Y\setminus A$ 
and $z\in f^{-1}(y)$, the numbers of negative and positive eigenvalues of 
the smooth real $(1,1)$-form $f^\ast u$ at
 $z\in Z\setminus f^{-1}(A)$ are the 
same as the corresponding numbers of $u$ at $y$. 
Therefore, the induced map 
$f: Z(f^\ast u,j)\setminus f^{-1}(A)\to Y(u,j)\setminus A$ 
is again a finite unramified covering of topological degree $\deg\,(f)$. 
Therefore, by local change of variables, we have
\begin{equation}
\begin{split}
\int_{Z(f^\ast u,j)}(-1)^j (f^\ast u)^n &=
\int_{Z(f^\ast u,j)\setminus f^{-1}(A)}(-1)^j (f^\ast u)^n \\
&= \deg\,(f)\int_{Y(u,j)\setminus A}(-1)^j u^n =
\deg\,(f)\int_{Y(u,j)}(-1)^j u^n,
\end{split}
\end{equation}
Then \eqref{eq:degree-integrals} follows, and the last statement is a 
consequence of  \eqref{eq:degree-integrals}. 
The proof of Lemma \ref{lem:finite-descent} is complete.
\end{proof}

\section{Rationally connected fibration and comparison 
of Morse integrals}\label{sec:rational-quotient}

In this section, we aim to prove the first part of 
Theorem~\ref{thm:geometric} under the assumptions of MRC quotient, 
and the full proof needs an extra comparison of 
the index-zero Morse integrals of smooth $(1,1)$-forms with 
the volume function, which will be discussed in the next section.

This section is organized as follows. In Section \ref{ss4.1LMMQ} 
we prove an isomorphism of cohomology groups for a fibration 
whose very general fibres carry no holomorphic one- or two-forms; 
in Section \ref{ss4.2LMMQ} we prove the first part of 
Theorem~\ref{thm:geometric}, under the assumptions
imposed on the maximal rationally connected quotient.

\subsection{Holomorphic two-forms along a fibration}\label{ss4.1LMMQ}

Recall that a property holds at a \emph{very general point} if 
it holds outside a countable union of proper closed analytic subsets. 

\begin{lemma}\label{lem:forms-descent}
Let $f:Z\to B$ be a proper surjective holomorphic map of compact
K\"ahler manifolds, and assume $Z$ to be connected. 
Suppose the smooth very general
fibres of $f$ are connected and carry no nonzero holomorphic
one-forms or two-forms. Then pullback is an isomorphism
\begin{equation}\label{eq:forms-descent}
 f^{\ast}\colon H^{2}(B,\mathcal{O}_B)
 \overset{\sim}{\longrightarrow}H^{2}(Z,\mathcal{O}_Z).
\end{equation}
\end{lemma}

\begin{proof}
By \eqref{eq:1.5dec26}, for any compact K\"{a}hler manifold $X$,
\begin{equation}
H^{2}(X,\mathcal{O}_X)\cong\overline{H^{0}(X,\Omega_X^{2})}.
\end{equation}
Therefore it suffices to show
that the pullback gives an isomorphism
\begin{equation}
f^{\ast} : H^{0}(B,\Omega_B^{2})\xrightarrow{\sim}
H^{0}(Z,\Omega_Z^{2}).
\end{equation}
It is clear that the above map $f^{\ast}$ is injective, 
so we need to prove the surjectivity.

Let $B^{\circ}\subset B$ be the open dense subset of regular values 
of $f$, over which $f$ is a submersion with smooth 
and connected compact fibres; in particular, the fibres are 
compact K\"{a}hler and mutually diffeomorphic
locally over $B^{\circ}$. By Grauert's direct image theorem 
(\cite[Theorem 10.4.6]{MR755331}, see also 
\cite[Theorem 11.1.4]{MR4696610} and \cite{Shen:2025aa}),
$f_\ast\Omega_{Z/B}^{p}$ is coherent on $B^{\circ}$, 
{and the dimension functions $h^{p,q}:B^{\circ}\to \mathbb{Z}$ with
$h^{p,q}(b):=\dim H^q(Z_b, \Omega^p_{Z_b})$ for $b\in B^{\circ}$
are upper semicontinuous by Grauert's semicontinuity theorem
(see \cite[Chapter III, Theorem 4.12(i)]{MR463470}). Note that, by the local fibration
structure of $f$ on $B^{\circ}$, the dimension function
$B^{\circ}\ni b\mapsto \dim H^k(Z_b, \C)$ is locally constant for
every $k$. Each fibre $Z_b$ ($b\in B^{\circ}$) is K\"{a}hler, so the Hodge
decomposition gives $\dim H^k(Z_b,\C)=\sum_{p+q=k}h^{p,q}(b)$.
Since this sum is locally constant and each of its terms is upper
semicontinuous, we conclude that each $h^{p,q}$, and in particular
$h^{p,0}$, is locally constant on $B^{\circ}$.}

By our assumption, the very general fibres of $f$ are connected 
and carry no nonzero holomorphic $1$-forms or $2$-forms, 
since each connected component of $B^\circ$ meets such very 
general points, we conclude that for $b\in B^\circ$,$Z_b$ is 
connected and $h^{1,0}(b)=h^{2,0}(b)=0$, that is, 
$H^{0}(Z_b,\Omega_{Z_b}^{1})=0$,
$H^{0}(Z_b,\Omega_{Z_b}^{2})=0$. In the sequel, we set 
$U:=f^{-1}(B^\circ)\subset Z$, and we still denote $f:U\to B^\circ$ 
the induced holomorphic submersion.

Now we consider the following short exact sequence of sheaves over 
$U=f^{-1}(B^{\circ})$,
\begin{equation}
 0\longrightarrow f^\ast\Omega_B^{1}\longrightarrow\Omega_Z^{1}
 \longrightarrow\Omega_{Z/B}^{1}\longrightarrow0,
\end{equation}
with $\Omega_{Z/B}^{1}$ locally free of rank
$\ell=\dim Z-\dim B$. Taking the filtration
$\Omega_Z^{2}=F^{0}\supset F^{1}\supset F^{2}\supset0$, where
$F^{1}=f^\ast\Omega_B^{1}\wedge\Omega_Z^{1}$, and 
$F^{2}=f^\ast\Omega_B^{2}$, we obtain the associated graded spaces
\begin{equation}
 \Omega_{Z/B}^{2},\qquad
 f^\ast\Omega_B^{1}\otimes\Omega_{Z/B}^{1},\qquad
 f^\ast\Omega_B^{2}.
\end{equation}

Fix $\sigma\in H^{0}(Z,\Omega_Z^{2})$ and let
$\bar\sigma\in H^{0}(U,\Omega_{Z/B}^{2})$ be its
image after $F^1$-quotient. The fibrewise restriction of $\bar\sigma$ 
on $Z_b$ for $b\in B^\circ$ defines an element in  
$H^{0}(Z_b,\Omega_{Z_b}^{2})=0$. As a consequence, we obtain 
$\sigma|_U\in H^0(U, F^1)$. Similarly, taking the quotient of 
$\sigma$ by $F^2$ and using $H^{0}(Z_b,\Omega_{Z_b}^{1})=0$, 
we finally conclude 
$\sigma|_U \in H^0(U,f^\ast\Omega_B^{2})$.

Set $d=\dim B$. Over a small connected open chart  
$V\subset B^{\circ}$ with coordinates $z_1,\dots,z_d$, we write
\begin{equation}
 \sigma=\sum_{i<j}a_{ij}\,f^\ast (dz_i\wedge dz_j)
 \quad\text{on }f^{-1}(V),
\end{equation}
where $a_{ij}$ are holomorphic functions. Since each fibre
$Z_b$ is compact and connected,  $a_{ij}$ are constant along fibres, 
this local property extends to all points in $B^\circ$. 
Therefore, there exists a unique 
$\sigma_0\in H^{0}(B^{\circ},\Omega_B^{2})$ such that
$\sigma|_U=f^\ast\sigma_0$.

To complete the proof of surjectivity, we need to extend $\sigma_0$ 
to the whole manifold $B$. Set $\ell:=\dim Z -\dim B$ and
let $\omega$ be any smooth K\"{a}hler 
metric on $Z$. Since $f$ is proper,  then $f_\ast(\omega^{\ell})$ 
defines a current on $B$ of bidegree $(0,0)$. Using the fact 
$\dd\,f_\ast(\omega^{\ell})=f_\ast \dd(\omega^{\ell})=0$, 
there exists a constant $c>0$ such that 
$f_\ast \omega^\ell \equiv c$ on whole $B$. Note that by 
Hodge decomposition, the K\"{a}hlerness of $Z$ implies that 
every holomorphic forms on $Z$ are
$\dd$-closed (see \cite[Corollary 1.4.13]{MaMarinescu2007}), 
so $\sigma\wedge\omega^{\ell}$ is $d$-closed form on $Z$. Now set
\begin{equation}\label{eq:pushforward-current}
 T:=c^{-1}f_\ast\bigl(\sigma\wedge\omega^{\ell}\bigr),
\end{equation}
then it is a closed $(2,0)$-current on $B$.
Then the elliptic regularity for $\ov{\partial}$ operator 
on $(2,0)$-forms makes $T$ a holomorphic form on whole $B$.
Hence $T\in H^{0}(B,\Omega_B^{2})$. Moreover, for $b\in B^{\circ}$,
\begin{equation}
 T(b)=c^{-1}\int_{Z_b}\sigma\wedge\omega^{\ell}
    =c^{-1}\int_{Z_b}f^\ast\sigma_0\wedge\omega^{\ell}
    =c^{-1}\sigma_0(b)\int_{Z_b}\omega^{\ell}
    =\sigma_0(b),
\end{equation}
so $T|_{B^{\circ}}=\sigma_0$, and consequently $f^\ast T=\sigma$ 
everywhere on $Z$ by the identity
principle. This proves exactly the surjectivity of 
$f^{\ast} : H^{0}(B,\Omega_B^{2})\xrightarrow{\sim}
H^{0}(Z,\Omega_Z^{2})$, thus concludes this lemma.
\end{proof}

\subsection{The comparison of Morse integrals via 
MRC quotients}\label{ss4.2LMMQ}

In this subsection, we combine together 
Theorems \ref{thm:MRC-manifold}, \ref{thm:support-comparison}, 
Proposition \ref{prop:almost-top-support} and  
Lemma \ref{lem:forms-descent} to obtain an intermediate result 
on comparison of Morse integrals  \eqref{eq:universal-pair}.‡

We start with a technical lemma and a result without using MRC quotients.

\begin{lemma}\label{lm:connectedsupport}
Let $f : Z\to B$ be a surjective holomorphic map between connected
compact K\"{a}hler manifolds, and assume $B$ to be projective. 
Suppose that, for
every regular value $b\in B$, the fibre $Z_b=f^{-1}(b)$ 
satisfies
\begin{equation}
  H^0(Z_b,\Omega_{Z_b}^2)=0.
\end{equation}
Then there exists an effective (integral) divisor $D'$ on $Z$ such that $Z$ 
has the support property \eqref{eq:support} along $D'$.
\end{lemma}
\begin{proof}
For regular point $b\in B$, the fibre $Z_b$ is a compact K\"{a}hler 
manifold and our assumption, together with the Hodge symmetry, gives
\begin{equation}
  \dim H^2(Z_b,\mathcal{O}_{Z_b})=\dim H^0(Z_b, \Omega_{Z_b}^2)=0.
\end{equation}
If $B$ is a point, we can take $D'=0$, the conclusion holds trivially. 
Now we always assume $\dim B>0$.


By Grauert's direct image theorem, 
$\mathcal G_q:=R^q f_\ast \mathcal O_Z$
is coherent for every $q\geq 0$.
Since $f$ is a proper submersion over the open set $B^\circ$ 
of regular values and $H^2(Z_b,\mathcal{O}_{Z_b})=0$ for every 
$b\in B^\circ$, Grauert's base change theorem
(see \cite[Chapter III, Theorem 4.12(ii)]{MR463470}) implies
$\mathcal G_2=0$ on $B^\circ$. Thus
$S=\Supp \mathcal{G}_2 $ is a proper analytic subset
of $B$.

By Chow's theorem, $S$ is algebraic. Now we choose a hypersurface 
section $A$ of sufficiently high degree on $B$ whose 
support contains $S$, then set
\begin{equation}
  U=B\setminus\Supp A ,\qquad
  D'=f^\ast A,\qquad
  V=f^{-1}(U)=Z\setminus\Supp D'.
\end{equation}
Since $Z$ is connected and $f$ is surjective, $D'$ is an effective
Cartier divisor. The open set $U$ is affine 
(cf. \cite[Proof of Theorem 1.23]{MR2449178}), 
hence Stein (cf. \cite[Ch. I, Proposition 6.20(b)]{DemAG2012}).
By Cartan's
Theorem~B \cite[Ch.~IX, Corollary~4.11]{DemAG2012}, the Leray spectral
sequence for $f|_V\colon V\to U$ therefore gives
\begin{equation}
 H^2(V,\mathcal O_V)
  \simeq H^0\!\left(U,\mathcal G_2|_U\right)=0,
\end{equation}
which concludes Lemma \ref{lm:connectedsupport}.
\end{proof}

\begin{proposition}\label{prop:fibration-transfer}
Let $f:Z \to B$ be a surjective holomorphic map between
connected compact K\"ahler manifolds. We also assume that the 
smooth very general
fibres of $f$ are connected and carry no nonzero holomorphic
one-forms or two-forms. Set $n:=\dim Z$ and
$d:=\dim B$. If at least 
one of the following holds:
\begin{enumerate}
\item $B$ is projective;
\item $c_1(K_B)=\{G\}_\BC$ in $H^{1,1}_{\BC}(B,\R)$ for 
an effective $\mathbb R$-divisor $G$;
\item $d\geq2$ and $H^0(B,\Omega_B^{d-1})\ne0$,
\end{enumerate}
then for each $\alpha\in H^{1,1}_{\BC}(Z,\R)$ and every two smooth closed
real $(1,1)$ forms $u,v$ representing $\alpha$,
\begin{equation}\label{eq:universal-pair-5.3}
 \int_{Z(u,\leq1)}u^n\leq\int_{Z(v,0)}v^n.
\end{equation}
\end{proposition}
\begin{proof}
By the proof of Lemma~\ref{lem:forms-descent}, our assumption 
on the very general fibres of $f$ gives $H^0(Z_b,\Omega^2_{Z_b})=0$ 
for every regular value $b$ of $f$. Hence, in case (1), 
Lemma~\ref{lm:connectedsupport} applies,
and then by Theorem~\ref{thm:support-comparison} we obtain the comparison
\eqref{eq:universal-pair-5.3}. This includes the case $\dim B\leq 1$,
since a point or a compact Riemann surface is projective.

Now we assume that $\dim B\geq 2$ and at least one of 
Conditions (2) and (3) holds.
By Proposition~\ref{prop:almost-top-support}, 
we obtain a holomorphic vector bundle $\mathcal{F}\to B$ of 
rank $\geq 2$ such that it defines a projective bundle 
$r:Y=\PP_{B}(\mathcal{F})\to B$ together with an effective divisor 
$D_Y$ which satisfies the support property \eqref{eq:support}. Moreover, 
$Y$ is K\"{a}hler and $r^\ast: H^2(B,\OO_B)\to H^2(Y,\OO_Y)$ 
is an isomorphism. 

Pull the bundle $r:Y\to B$ back by $f$ to obtain 
$W:=f^\ast Y=Z\times_B Y$, we obtain the following commutative diagram
\begin{equation}
 \begin{CD}
 W @>{\widetilde{f}}>> Y\\
 @V{\widetilde{r}}VV @VV{r}V\\
 Z @>{f}>> B.
 \end{CD}
\end{equation}
Note that $W$ is a compact
K\"ahler manifold, and $\widetilde{r}$ is also a projective bundle. 
Since $W$ is connected and $\widetilde f$ is surjective,
$D_W=\widetilde{f}^\ast D_Y$ is an effective divisor on $W$.
The fibre of $\widetilde f$ over $y\in Y$ is the fibre of $f$
over $r(y)$, the point $y$ is a regular value of $\widetilde f$
if and only if $r(y)$ is a regular value of $f$, and the preimage
under $r$ of a proper analytic subset of $B$ is a proper analytic
subset of $Y$. Hence, by our assumption on the fibres of $f$,
the map $\widetilde{f}:W\to Y$ satisfies the hypotheses of
Lemma~\ref{lem:forms-descent}, so that we have the isomorphism
$\widetilde{f}^\ast:H^2(Y,\OO_Y)\to H^2(W,\OO_W)$.
Consequently, $W$ has the support property \eqref{eq:support}
along the divisor $D_W$: every class in $H^2(W,\OO_W)$ is of
the form $\widetilde f^\ast\eta$ with $\eta\in H^2(Y,\OO_Y)$,
the restriction of $\eta$ to $Y\setminus\Supp D_Y$ vanishes
by the support property of $(Y,D_Y)$, and $\widetilde f$ maps
$W\setminus\Supp D_W$ into $Y\setminus\Supp D_Y$. 
Therefore, Theorem~\ref{thm:support-comparison} applies on $W$, 
that is, the Morse integral comparison \eqref{eq:universal-pair-5.3}
holds for all classes on $W$.

Finally we apply Lemma~\ref{lem:bundle-limit} to the projective bundle
$\widetilde{r}:W\to Z$, which gives exactly 
\eqref{eq:universal-pair-5.3} for all classes on $Z$.
\end{proof}

Now we consider an arbitrary compact K\"{a}hler manifold $X$ and apply 
Theorem \ref{thm:MRC-manifold} to it, then we obtain
\begin{equation}\label{eq:mrc-diagram}
 \mu:\widetilde{X}\longrightarrow X,\qquad f:\widetilde{X}
 \longrightarrow B,
\end{equation}
where $\widetilde{X}$ and $B$ are compact K\"ahler manifolds, 
$\mu$ is a proper
modification, and the very general fibre of $f$ is rationally
connected. The base $B$ is non-uniruled and may be a point. 
For non-uniruled $X$ we can take $\widetilde{X}=X=B$ with 
the identity maps.

\begin{proposition}\label{prop:quotient-comparison}
Let $X$ be a compact K\"{a}hler manifold and let the manifolds and 
maps in \eqref{eq:mrc-diagram} be the MRC quotient configuration 
as in Theorem  \ref{thm:MRC-manifold}. Put $d=\dim B$. 
Suppose at least one of
the following holds:
\begin{enumerate}
\item $B$ is projective; 
\item $c_1(K_B)=\{G\}_\BC$ in $H^{1,1}_{\BC}(B,\R)$ for 
an effective $\mathbb R$-divisor $G$;
\item $d\geq2$ and $H^0(B,\Omega_B^{d-1})\ne0$.
\end{enumerate}
Then \eqref{eq:universal-pair} holds for every
$\alpha\in H^{1,1}_{\BC}(X,\R)$ and every two smooth closed real
$(1,1)$-forms $u,v$ representing $\alpha$.
\end{proposition}

\begin{proof}
Note that a rational connected compact K\"{a}hler manifold 
is projective (see \cite[\S 3]{MR610537} and \cite[\S 2]{HoringMRC}). 
Then by \cite[Prop.~2.9(2)]{MR2182887} (see also
\cite[Cor.~IV.3.8]{MR1440180}), {a rationally connected projective 
manifold $F$ satisfies
$H^{0}(F,(\Omega^{1}_{F})^{\otimes m})=0$ for every $m\ge1$}; in
particular it carries no holomorphic forms of positive degree.

Thus the very general fibres of $f:\widetilde{X}\to B$, which are
rationally connected by Theorem~\ref{thm:MRC-manifold}, are connected and
carry no nonzero holomorphic one-forms or two-forms, so that
Proposition~\ref{prop:fibration-transfer} gives
the desired Morse integral comparison on $\widetilde{X}$ 
in each of the three cases. 

For any given representatives $u,v\in\alpha\in H^{1,1}_{\BC}(X,\R)$, 
we obtain two cohomologous real smooth $(1,1)$-forms 
$\mu^\ast u,\mu^\ast v$ on $\widetilde{X}$. 
Note that from Theorem \ref{thm:MRC-manifold},
$\mu: \widetilde{X}\to X$ is a proper modification, 
hence a proper surjective generically finite holomorphic map of degree $1$. 
Now from the Morse integral comparison on $\widetilde{X}$ and 
Lemma~\ref{lem:finite-descent}, we obtain \eqref{eq:universal-pair}  
for $u$, $v$ on $X$.
\end{proof}

\begin{corollary}\label{cor:small-base}
If the maximal rationally connected quotient of a compact K\"ahler
manifold $X$ has dimension at most three, then
\eqref{eq:universal-pair} holds.
\end{corollary}

\begin{proof}
We still consider the MRC quotient configuration 
in \eqref{eq:mrc-diagram} for a given $X$, and put
$d=\dim B$. If $H^2(B,\OO_B)=0$, then $B$ is projective by
Lemma \ref{lm:kodaira}, so that Condition (1) of
Proposition \ref{prop:quotient-comparison} applies.
This includes the case $d=0,1$.
Otherwise, $H^2(B,\OO_B)\ne0$ and $d=2$ or $3$.

For $d=2$, a nonzero class in $H^{2}(B,\mathcal{O}_B)$ is conjugate to 
a holomorphic canonical form,
whose zero divisor represents $c_1(K_B)$, giving Condition~(2). For $d=3$, such a class is conjugate to a nonzero holomorphic
two-form, giving Condition~(3).
Thus Proposition~\ref{prop:quotient-comparison} applies in every case. 
The proof of Corollary \ref{cor:small-base} is complete.
\end{proof}

\section{The index-zero Morse integrals and a proof of
 Theorem \ref{thm:geometric}}
\label{sec:volume}

The main result of this section is Proposition \ref{input:zero}, 
which compares the Morse integral \eqref{eq:morse-integrals} with 
the volume function \eqref{eq:volume}.

In \cite[\S~3]{DemaillyConverse}, Demailly explained the index-zero 
bound from the orthogonality of divisorial Zariski decomposition; see also
\cite[p.~992]{KolodziejTosatti}. In fact, the orthogonality of 
divisorial Zariski decomposition has been proved as a consequence 
of the weak version of the transcendental Morse inequality established 
by Tosatti \cite[Theorem 1.1 and Corollary 1.2]{Tosatti}; 
thus it should be possible to obtain Proposition \ref{input:zero} 
below through Demailly's argument. We instead solve 
a scalar trace equation to estimate the index-zero
infimum using Gauduchon metrics (Lemma~\ref{lem:gauduchon-trace}).
In dimension at least two, when this infimum is positive, 
we apply a lemma of Tosatti
\cite[Proposition~2.3]{Tosatti} (Lemma~\ref{lem:gauduchon-separation})
to construct a closed positive current in the given class such that
the integral of the top exterior power of its absolutely continuous
part is at least this infimum. The formula for the volume in terms
of positive currents then gives the desired bound.

This section is organized as follows. In Section \ref{ss5.1LMMQ}, 
we present a scalar trace equation; 
in Section \ref{ss5.2LMMQ}, we prove Proposition \ref{input:zero} 
and then Theorems \ref{thm:geometric}, \ref{thm:projective-intro} 
and Corollary \ref{cor:equalityconjecture}.

{Throughout this section, $X$ is a compact K\"ahler manifold of
dimension $n\geq1$. We fix a smooth closed real $(1,1)$-form $u$
on $X$ and set}
\begin{equation}\label{eq:5.1last}
 \mathfrak m_X(\{u\}_{\BC})=\inf_{f\in 
 \mathscr{C}^\infty(X,\R)}I_{0,X}(u+\ddc f).
\end{equation}
This is always finite and nonnegative. Recall that the volume 
$\Vol_X(\alpha)$ is defined in \eqref{eq:volume}, which, 
on a compact K\"ahler manifold, identifies with 
the definition \eqref{eq:volume2}.

\subsection{A scalar trace equation}\label{ss5.1LMMQ}
A smooth Hermitian metric $\gamma$ on $X$ is Gauduchon if
$\ddc(\gamma^{n-1})=0$. This condition ensures that integration
against $\gamma^{n-1}$ does not change when a representative is
altered by $\ddc$ of a function. It does not require $\gamma$ to be
K\"ahler. For a smooth real $(1,1)$-form $v$, define 
its trace $\operatorname{tr}_\gamma v\in \mathscr{C}^\infty(X,\R)$ 
by the formula
\begin{equation}
 v\wedge\gamma^{n-1}
 =\frac{\operatorname{tr}_\gamma v}{n}\gamma^n.
\end{equation}

\begin{lemma}\label{lem:gauduchon-trace}
Let $\gamma$ be a Gauduchon metric on $X$, and set
\begin{equation}
 A_\gamma=\int_X u\wedge\gamma^{n-1},\qquad
 V_\gamma=\int_X\gamma^n.
\end{equation}
Then there exists a smooth real function $f_\gamma$ such that
$v_\gamma=u+\ddc f_\gamma$ satisfies
\begin{equation}
\operatorname{tr}_\gamma v_\gamma=\frac{nA_\gamma}{V_\gamma}.
\end{equation}
Moreover, if $A_\gamma\leq0$, then $ \mathfrak m_X(\{u\}_{\BC})
=I_{0,X}(v_\gamma)=0$; if $A_\gamma>0$, then
\begin{equation}\label{eq:gauduchon-trace-bound}
 \mathfrak m_X(\{u\}_{\BC})\leq I_{0,X}(v_\gamma)
 \leq\frac{A_\gamma^n}{V_\gamma^{n-1}}.
\end{equation}
\end{lemma}

\begin{proof}

Let the real scalar elliptic operator $L_\gamma$ on 
$\mathscr{C}^\infty(X,\R)$ be defined as
\begin{equation}\label{eq:5.7Lgamma}
L_\gamma f=\operatorname{tr}_\gamma\ddc f.
\end{equation}
The principal symbol is that of a positive multiple of 
the scalar Laplacian. Note that, if $\gamma$ is K\"{a}hler, 
then $L_\gamma$ is exactly a multiple of the Beltrami-Laplace operator 
induced by the metric $\gamma$; otherwise, they are differed 
by a first-order differential operator.

From \eqref{eq:5.7Lgamma}, in any local coordinate, 
the differential operator $L_\gamma$ has no constant ($0$-th order) term, 
thus by the maximum principle \cite[\S 6.4]{MR2597943}, the kernel of 
$L_\gamma$ consists of the constant functions. Now for 
$f,g\in\mathscr{C}^\infty(X,\C)$, 
by the Stokes' theorem and the condition $\ddc (\gamma^{n-1})=0$, we have
\begin{equation}
\int_X (L_\gamma f)\ov{g}\gamma^n=n\int_X (\ddc f)\ov{g}\gamma^{n-1}
=n\int_X f (\ddc \ov{g}\wedge \gamma^{n-1}
+\dd \ov{g}\wedge\dd^c  \gamma^{n-1}
-\dd^c \ov{g}\wedge \dd  \gamma^{n-1}).
\end{equation}
Thus the formal adjoint of $L_\gamma$ is $L^\ast_\gamma=L_\gamma
+ \text{\,first\,order\,term}$, 
again without the constant term on any local coordinate chart. 
Then $\ker L^\ast_\gamma$ also consists of constant functions. 
In particular,
\begin{equation}
\label{eq:gauduchon}
 \int_X L_\gamma f\,\gamma^n
 =n\int_X\ddc f\wedge\gamma^{n-1}=0.
\end{equation}

As a consequence, by the Fredholm
alternative, the equation
$L_\gamma f=g$ is solvable precisely when $g$ has zero
$\gamma^n$-mean value. In particular, we can solve
\begin{equation}
 L_\gamma f_\gamma
 =\frac{nA_\gamma}{V_\gamma}-\operatorname{tr}_\gamma u.
\end{equation}
If $A_\gamma\leq0$, the resulting form has no positive-definite point.
Otherwise, on its positive locus the arithmetic--geometric mean
inequality gives
\begin{equation}
 v_\gamma^n\leq
 \left(\frac{\operatorname{tr}_\gamma v_\gamma}{n}\right)^n\gamma^n
 =\left(\frac{A_\gamma}{V_\gamma}\right)^n\gamma^n.
\end{equation}
Then integrations on both sides proves \eqref{eq:gauduchon-trace-bound}. 
\end{proof}

We recall a technical lemma \cite[Proposition~2.3]{Tosatti} 
by Tosatti via the Hahn-Banach theorem.

\begin{lemma}\label{lem:gauduchon-separation}
Let $X$ be a compact K\"{a}hler manifold. Assume $n\geq2$, 
and let $\nu$ be a smooth volume form on $X$ and let $u$ be 
a smooth closed real $(1,1)$-form on $X$. Suppose that for 
every Gauduchon metric
$\gamma$ there is a positive real $(1,1)$-current $\xi_\gamma$ such that
\begin{equation}
 (\xi_{\gamma,\ac})^n\geq\nu\quad\text{almost everywhere},\qquad
 \int_X\xi_\gamma\wedge\gamma^{n-1}
 \leq\int_X u\wedge\gamma^{n-1}.
\end{equation}
Then there is a closed positive current $R=u+\ddc h$ with
$(R_{\ac})^n\geq\nu$ almost everywhere.
\end{lemma}

\subsection{The index-zero infimum and proof of 
Theorems \ref{thm:geometric}, \ref{thm:projective-intro} 
and Corollary \ref{cor:equalityconjecture}}\label{ss5.2LMMQ}

\begin{proposition}
\label{input:zero}
Let $X$ be a compact K\"ahler manifold of dimension $n$.
For every real $(1,1)$-Bott--Chern class $\alpha\in H^{1,1}_\BC(X,\R)$,
\begin{equation}\label{eq:zero-infimum}
 \inf_{v\in\alpha,\ v\,\mathrm{ smooth}} I_{0,X}(v)\leq\Vol_X(\alpha).
\end{equation}
\end{proposition}

Note that the reverse inequality \eqref{eq:zero-sup-intro} has been 
given by Demailly in \cite[(3.2)]{DemaillyRiemann}, then, 
in combination with Proposition \ref{input:zero} and the modification 
invariance in Lemmas \ref{lm:s2fujiki}, \ref{lm:modinvariance} 
and \ref{lem:finite-descent}, we obtain 
Corollary \ref{cor:equalityconjecture}.

\begin{proof}[Proof of Proposition~\ref{input:zero}]
Choose a smooth representative $u\in\alpha$ and put
$\mathfrak m=\mathfrak m_X(\alpha)$. First suppose $n\geq2$.
If $\mathfrak m=0$, \eqref{eq:zero-infimum} holds trivially. Suppose
$\mathfrak m>0$, and we fix any Gauduchon metric $\gamma$ on $X$. 
Then Lemma~\ref{lem:gauduchon-trace} gives
\begin{equation}\label{eq:5.12Agamma}
 A_\gamma>0,\qquad
 A_\gamma\geq \mathfrak m^{1/n}V_\gamma^{(n-1)/n}.
\end{equation}
Fix a smooth volume form $\mu_0$ on $X$ with $\int_X\mu_0=1$,
and define the smooth positive, generally non-closed form
\begin{equation}  \label{eq:5.14Agamma}
 \xi_\gamma=\mathfrak m^{1/n}
 \left(\frac{\mu_0}{\gamma^n}\right)^{1/n}\gamma.
\end{equation}
Then $\xi_\gamma^n=\mathfrak m\mu_0$. The H\"older's inequality 
and \eqref{eq:5.12Agamma} imply
\begin{equation}
 \int_X\xi_\gamma\wedge\gamma^{n-1}
 =\mathfrak m^{1/n}
 \int_X\left(\frac{\mu_0}{\gamma^n}\right)^{1/n}\gamma^n
 \leq \mathfrak m^{1/n}\left(\int_X\mu_0\right)^{1/n}
                   V_\gamma^{(n-1)/n}
 \leq A_\gamma.
\end{equation}
By Lemma~\ref{lem:gauduchon-separation} with 
$\nu=\mathfrak m\mu_0$ and $\xi_\gamma$ in \eqref{eq:5.14Agamma},
we get a closed positive current $R\in\alpha$ with
$(R_{\ac})^n\geq \mathfrak m\mu_0$. In particular, $\alpha$ is 
pseudo-effective by Definition \ref{defn:nef}. 
By the current formula
for volume \eqref{eq:volume2},
\begin{equation}
 \Vol_X(\alpha)\geq\int_X(R_{\ac})^n\geq\mathfrak m\int_X\mu_0
 =\mathfrak m.
\end{equation}

If $n=1$, set $A=\int_X u$ and choose a smooth volume 
form $\mu_0$ of total mass one. Let $f$ be a solution of the scalar 
Poisson equation $u+\ddc f=A \mu_0$, then from \eqref{eq:morse-integrals} 
and \eqref{eq:5.1last}, we get
\begin{equation}
\mathfrak{m}\leq I_{0,X}(u+\ddc f)=\max\{A,0\}.
\end{equation}
But from \eqref{eq:volume2}, we know $\Vol_X(\alpha)\geq \int_X A\mu_0=A$,
 therefore $\max\{A,0\}\leq\Vol_X(\alpha)$. 
 The proof of Proposition~\ref{input:zero} is complete.
\end{proof}

\begin{proof}[Proof of Theorem~\ref{thm:projective-intro}]
If $X$ is projective, take $Z=X$ and let $D$ be a very ample divisor.
Then $U=X\setminus\Supp D$ is Stein
\cite[Theorem~B.3.4]{MaMarinescu2007}, 
\cite[Ch.~I, Proposition~6.20(b)]{DemAG2012}, so $H^2(U,\OO_U)=0$ by
Cartan's Theorem~B \cite[Ch.~IX, Corollary~4.11]{DemAG2012}.
Thus $Z$ has the support property \eqref{eq:support}. 
In the general case, by our assumption in 
Theorem~\ref{thm:projective-intro}, we can apply
Lemma~\ref{lm:connectedsupport} to get this property on $Z$.
Theorem~\ref{thm:support-comparison} gives \eqref{eq:universal-pair} on $Z$,
and taking the infimum in $v$ and applying Proposition~\ref{input:zero}
gives \eqref{eq:universal-volume} on $Z$. 
By \cite[Theorem~4.7]{Boucksom}, positive volume implies bigness 
on $Z$.
The conclusions can be applied to $X$ as follows. Let $\mu:Z\to X$ be the
modification. The comparison \eqref{eq:universal-pair} on $X$ follows from
Lemma~\ref{lem:finite-descent}, and \eqref{eq:universal-volume} on $X$
follows from Lemmas~\ref{lem:finite-descent} and~\ref{lm:s2fujiki}.
If $\int_{X(u,\leq1)}u^n>0$, then
$\int_{Z(\mu^\ast u,\leq1)}(\mu^\ast u)^n>0$ by
Lemma~\ref{lem:finite-descent}, hence $\mu^\ast\alpha$ is big, and the
push-forward of a K\"ahler current in $\mu^\ast\alpha$ is a K\"ahler
current in $\alpha$, as in the last paragraph of the proof of
Theorem~\ref{thm:fujiki} in Section~\ref{ss:7.3invariance}.
\end{proof}

\begin{proof}[Proof of Theorem~\ref{thm:geometric}]
Case~(1) follows from Theorem~\ref{thm:projective-intro}. 
The comparison \eqref{eq:universal-pair} 
in cases~(2) and~(3) is from 
Proposition~\ref{prop:quotient-comparison}, and 
Corollary~\ref{cor:small-base} gives it for $d\leq3$. Then for a fixed 
$u\in\alpha$, the comparison \eqref{eq:universal-pair}  
holds for every smooth
$v\in\alpha$. By Proposition~\ref{input:zero} and taking the infimum over
 $v$ in \eqref{eq:universal-pair}, we get \eqref{eq:universal-volume}. 

If $F_X(u)=I_{0,X}(u)-I_{1,X}(u)>0$, then
$\Vol_X(\alpha)>0$, and the compact K\"ahler volume criterion
\cite[Theorem~4.7, p.~1057]{Boucksom} implies that $\alpha$ is big.
\end{proof}

\begin{proof}[Proof of Corollary \ref{cor:equalityconjecture}]
If $X$ is K\"{a}hler, \eqref{eq:zero-equal-intro} follows from 
\eqref{eq:zero-sup-intro} and
Proposition \ref{input:zero}. If $X$ is of Fujiki class $\mathcal{C}$, 
we take a (proper) K\"{a}hler modification $\mu: Y\to X$, then 
by Lemmas \ref{lm:s2fujiki},
~\ref{lm:modinvariance} and \ref{lem:finite-descent}, we still 
get \eqref{eq:zero-equal-intro}. The proof is complete.
\end{proof}

Note that the proofs of Theorems~\ref{thm:geometric}, 
\ref{thm:projective-intro} and of Corollary \ref{cor:equalityconjecture} 
do not depend 
on any results on the log abundance or logarithmic subadditivity 
announced in \cite{Sep26} and \cite{Oct6}.

\section{Proof of Theorem~\ref{thm:universal} and extension 
to Fujiki class \texorpdfstring{$\mathcal{C}$}{C}}
\label{sec:nonvanishing}
In this section, we give a proof of Theorem~\ref{thm:universal} 
and its extension to the manifolds of Fujiki class $\mathcal{C}$ 
as a consequence of Theorem~\ref{thm:geometric} in combination 
with Hypothesis~(NV). We also explain how 
this hypothesis follows from the results on the log abundance 
or logarithmic subadditivity announced in \cite{Sep26} 
and \cite{Oct6}.

To obtain Theorem~\ref{thm:universal} for arbitrary compact 
K\"{a}hler manifolds, we need only
canonical nonvanishing for the smooth compact K\"ahler MRC base, 
which is given in 
Lemma~\ref{lem:canonical-nonvanishing} under 
Assumption~\ref{thm:OpenAI}.
Its proof is the only place in the argument where 
the results announced in
\cite{Sep26,Oct6} are invoked. Another ingredient is 
Ou's result \cite[Theorem~1.1]{Ou} (see Theorem \ref{thm:Ou-2025}).

This section is organized as follows. In Section \ref{ss6.1LMMQ} we recall
Boucksom's divisorial Zariski decomposition for pseudo-effective
classes on K\"ahler manifolds; in Section \ref{ss6.2LMMQ} we recall the main
results announced in the OpenAI preprints 
\cite{Sep26,Oct6} and explain
the approach to Theorem~\ref{thm:universal} together with Ou's result
\cite[Theorem~1.1]{Ou}; in Section \ref{ss:7.3invariance} we give 
a proof of Theorem~\ref{thm:fujiki}.

\subsection{Boucksom's Zariski divisorial decomposition}\label{ss6.1LMMQ}
Let $(B,\omega_B)$ be a connected compact K\"{a}hler manifold 
of dimension $d$, and let $\mathcal{E}(B)\subset H^{1,1}_{\BC}(B,\R)$ 
denote the pseudo-effective cone of $B$.

We recall the definition of minimal multiplicities 
\cite[Definition~3.1]{Bou04}.
\begin{definition}
For $\alpha\in\mathcal{E}(B)$ and for a prime divisor $D$, set
\begin{equation}
 {\nu(\alpha,D):=\lim_{\eps\to 0^+}\,\inf \{\nu_D(T)\,:\,
  T\in\alpha,\, T\geq -\eps \omega_B\}}
\end{equation}
the generic minimal
multiplicity of $\alpha$ along $D$, where $T$ ranges over 
all real closed currents and $\nu_D(T)$ denotes the generic 
Lelong number of $T$ along $D$.
\end{definition}

We recall the divisorial Zariski decomposition 
\cite[Definition~3.7]{Bou04}.
\begin{definition}\label{def:BoucksomDec}
For $\alpha\in\mathcal{E}(B)$, the \emph{negative part} is the current
$N(\alpha):=\sum_{D}\nu(\alpha,D)\,[D]$ and 
the \emph{Zariski projection} is
$Z(\alpha):=\alpha-\{N(\alpha)\}_\BC\in H^{1,1}_{\BC}(B,\mathbb R)$. 
The identity
\begin{equation}
 \alpha=Z(\alpha)+\{N(\alpha)\}_\BC
\end{equation}
is the \emph{divisorial Zariski decomposition} of $\alpha$. 
\end{definition}

The following properties are due to 
Boucksom 
{\cite[Proposition~3.8, Theorem~3.12 and Proposition~3.20]{Bou04}}.
\begin{theorem}
For every pseudo-effective class $\alpha\in\mathcal{E}(B)$:
\begin{enumerate}
\item $N(\alpha)$ is a finite sum.
\item $Z(\alpha)$ is big if and only if $\alpha$ is big.
\item $\operatorname{Vol}_B(\alpha)=\operatorname{Vol}_B(Z(\alpha))$.
\end{enumerate}
\end{theorem}

Note that in general, $\sum_{D}\nu(\alpha,D)\, D$ 
which models the current $N(\alpha)$ is an effective $\R$-divisor, 
we will denote this $\R$-divisor by the same notation $N(\alpha)$.

\subsection{Good divisorial decomposition and
canonical nonvanishing}\label{ss6.2LMMQ}

Let $X$ be a connected compact K\"{a}hler manifold of dimension 
$n$, for two holomorphic line bundles $L$, $L'$ on $X$, 
we write $L\sim_\Q L'$ if there exists a positive integer $m$ 
such that $L^{\otimes m}$ and $(L')^{\otimes m}$ are isomorphic 
as holomorphic line bundles. This equivalence extends 
to $\Q$-divisors: if $D$ is an integral divisor, we have 
$\mathcal{O}(mD)=\mathcal{O}(D)^{\otimes m}$, and if $D$ 
is $\Q$-divisor, let $N\in\mathbb{N}^\ast$ be such that $N D$ 
has integer coefficients, then consider equivalence relation 
for the line bundle  $\mathcal{O}(N D)$. For a $\Q$-divisor $D$,
we call $\mathcal{O}(D)\in \mathrm{Pic}_{\Q}(X)$ a rational line.
We will adapt the notation $D_1+D_2$ two $\Q$-divisors or rational 
lines.

A holomorphic line bundle $L$ is called semiample if some positive 
power $L^{\otimes m}$, $m\ge1$, is globally generated (basepoint-free): 
for every $x\in X$ there is a section $s\in H^0(X,L^{\otimes m})$ 
with $s(x)\ne0$. This notion also extends to rational lines. 
A divisor $D=\sum_i b_i D_i$ on $X$ is a rational simple normal 
crossing (SNC) boundary if $b_i\in [0,1]\cap\Q$, and each 
component $D_i$ is a connected smooth complex hypersurface 
such that all the components meet transversally.

\begin{definition}\label{def:good}
A connected compact K\"{a}hler manifold $X$ is said to have the
 {\em good divisorial decomposition property} if, for any given 
 rational SNC boundary $S$ with $J:=K_X+S$ being pseudo-effective, 
 there exists a smooth compact K\"{a}hler modification 
 $\mu: \widetilde{X}_S\to X$ and rational lines $P$ and $R$ 
 with $P$ being semiample such that
\begin{equation}
\mu^\ast J\sim_\Q P+R,
\end{equation}
and $R=N(\mu^\ast J)\geq 0$ is the negative part of $\mu^\ast J$ 
in Boucksom's Zariski divisorial decomposition in 
Definition \ref{def:BoucksomDec}.
\end{definition}

The following statement is announced in OpenAI's 
recent preprints \cite{Sep26, Oct6}; 
from it we deduce Hypothesis~(NV). It is a direct consequence 
of \cite[Assumption~1.1, Theorem~2.13]{Oct6} in combination 
with \cite[Corollary~6.2]{Sep26}.

\begin{assumption}\label{thm:OpenAI}\normalcolor
Any connected compact K\"ahler manifold has the good divisorial 
decomposition property.
\end{assumption}

\begin{remark}
In the definition of the good divisorial decomposition property, 
the negative part $N(\mu^\ast J)$ is required to be rational, 
which is not guaranteed automatically by 
Definition \ref{def:BoucksomDec}, 
we refer to \cite[Definition 2.1]{Oct6} for more details.
\end{remark}

\begin{lemma}
\label{lem:canonical-nonvanishing}
Suppose that Assumption~\ref{thm:OpenAI} holds.
Let $B$ be a connected compact K\"ahler manifold whose canonical
bundle $K_B$ is pseudo-effective. Then there is
$m\in \mathbb{N}^\ast$ such that
\begin{equation}
 H^0(B,K_B^{\otimes m})\ne0.
\end{equation}
\end{lemma}
\begin{proof}
Since $K_B$ is assumed to be pseudo-effective, then 
by Definition \ref{def:good} and Assumption \ref{thm:OpenAI}, we obtain a smooth compact K\"ahler modification
$\sigma:\widetilde B\to B$ and a decomposition
\begin{equation}\label{eq:canonical-rational-input}
 \sigma^\ast K_B\sim_{\Q}P+R,
 \qquad P\text{ semiample},\quad R\geq0,
\end{equation}
where $P$ is a rational holomorphic line bundle and $R$ is an
effective rational divisor. 

Choose a positive integer $m$ clearing the denominators and such
that the line bundle $H=mP$ is globally generated. With $D=mR$, we
obtain an actual holomorphic line-bundle isomorphism
\begin{equation}\label{eq:canonical-external-input}
 (\sigma^\ast K_B)^{\otimes m}\simeq H\otimes\OO_{\widetilde B}(D),
 \qquad D\geq0.
\end{equation}
Choose a nonzero section of $H$ and multiply it by the canonical
section of $\OO_{\widetilde B}(D)$. The product is a nonzero
section of $(\sigma^\ast K_B)^{\otimes m}$. Since $B$ is 
smooth and $\sigma$ is a modification, 
$\sigma_\ast \OO_{\widetilde B}=\OO_B$. The projection formula 
(see \cite[\S~2, p.~127, immediately after (2.1)]{DemaillyConverse}) 
therefore gives
\begin{equation}
 H^0(B,K_B^{\otimes m})\simeq 
 H^0(\widetilde B,(\sigma^\ast K_B)^{\otimes m})\neq 0.
\end{equation}
The proof of Lemma \ref{lem:canonical-nonvanishing} is complete.
\end{proof}

\begin{proposition}\label{prop:canonical-effectivity}
Suppose that Assumption~\ref{thm:OpenAI} holds.
Let $B$ be a non-uniruled compact K\"ahler manifold. There is an
effective rational divisor $G$ such that
\begin{equation}
 c_1(K_B)=\{G\}_\BC\quad\text{in }H^{1,1}_{\BC}(B,\R).
\end{equation}
In particular, Hypothesis~(NV) holds.
\end{proposition}
\begin{proof}
If $B$ is a point, take $G=0$. Otherwise, Ou's result
(\cite[Theorem~1.1]{Ou}, see Theorem \ref{thm:Ou-2025}) 
implies that $K_B$ is pseudo-effective. By
Lemma~\ref{lem:canonical-nonvanishing}, there exists
$m\in\mathbb{N}^\ast$ such that $H^0(B,K_B^{\otimes m})\neq 0$. 
Then we can take a nonzero section $s\in H^0(B,K_B^{\otimes m})$ 
and set  $G=m^{-1}\operatorname{div}(s)$. Then $G$ is effective and
$c_1(K_B)=\{G\}_{\BC}$ in real Bott--Chern cohomology.
\end{proof}

\begin{remark}\label{rem:NV-BDPP}
Hypothesis~(NV) is equivalent to the compact K\"ahler case of
\cite[Conjecture~0.1]{BDPP}, that is, to the statement that a
connected compact K\"ahler manifold $B$ is uniruled if and only if
$\kappa(B)=-\infty$. Since uniruled manifolds have Kodaira dimension
$-\infty$, this conjecture amounts to $\kappa(B)\geq 0$ for every
non-uniruled connected compact K\"ahler manifold $B$.
Hypothesis~(NV) is implied by \cite[Conjecture~0.1]{BDPP}.
Indeed, for a non-uniruled compact K\"ahler manifold $B$, 
the conjecture implies
$\kappa(B)\geq 0$, hence a nonzero section $s\in H^0(B,K_B^{\otimes m})$
for some integer $m\geq 1$, and $G=m^{-1}\operatorname{div}(s)$ is an
effective $\mathbb{Q}$-divisor with $c_1(K_B)=\{G\}_{\BC}$ by the
Poincar\'e--Lelong formula.
Conversely, assume Hypothesis~(NV) and let $B$ be a non-uniruled
connected compact K\"ahler manifold. Since the classes involved are
rational, we may assume that the divisor $G$ given by the hypothesis
is a $\Q$-divisor. Then $\kappa(B)\geq 0$ by Campana, Koziarz and
P\u{a}un \cite[Theorem~0.1]{CKP12} if $B$ is projective, and by Wang
\cite[Theorem~D]{WangJ21} in general, so that
\cite[Conjecture~0.1]{BDPP} holds.
\end{remark}

\begin{proof}[Proof of Theorem~\ref{thm:universal}]
Take the MRC diagram \eqref{eq:mrc-diagram}. Its smooth compact
K\"ahler base is non-uniruled. Hypothesis~(NV)
therefore supplies condition~(2) of Theorem~\ref{thm:geometric}.
That theorem gives the comparison, the volume bound and the bigness
conclusion in every dimension.
\end{proof}

\subsection{Fujiki class \texorpdfstring{$\mathcal{C}$}{C}: 
Proof of Theorem~\ref{thm:fujiki}}\label{ss:7.3invariance}
\begin{proof}[Proof of Theorem~\ref{thm:fujiki}]
Let $u,v\in\alpha$ be the prescribed smooth representatives on $X$.
Choose a proper modification $\mu:Y\to X$ with a compact K\"ahler 
manifold $Y$. Then by Lemma \ref{lm:s2fujiki}, 
for any $\alpha\in H^{1,1}_\BC(X,\R)$, we have
\begin{equation}
\Vol_Y(\mu^\ast \alpha)=\Vol_X(\alpha).
\end{equation}
Next, the signed Morse integrals are preserved by 
Lemma~\ref{lem:finite-descent},
since a proper modification has degree one.
Applying Theorem~\ref{thm:universal} to $\mu^\ast u,\mu^\ast v$, 
we obtain both inequalities on $X$. 

Finally, suppose $F_X(u)>0$. Fix a K\"{a}hler form $\theta_Y$ on $Y$. 
By Theorem \ref{thm:universal} for the compact K\"{a}hler manifold $Y$, 
we know that there exists $S\in\mu^\ast \alpha$ and $\varepsilon>0$ 
such that $S\geq\varepsilon\theta_Y$.
For a Hermitian form $\theta_X$ on $X$, choose $C>0$ with
$\mu^\ast \theta_X\leq C\theta_Y$. Then
$\mu_\ast S\geq(\varepsilon/C)\theta_X$, so $\alpha$ contains 
a K\"{a}hler current. The proof is complete.
\end{proof}

\makeatletter
\@setaddresses
\let\@setaddresses\relax
\makeatother

\end{document}